\documentclass[10pt,letterpaper]{amsart}
\numberwithin{equation}{section}
\numberwithin{figure}{section}

\usepackage{amssymb}
\usepackage{mathtools}
\usepackage[headings]{fullpage}
\usepackage{amsmath}
\usepackage{mathrsfs}

\usepackage[dvipsnames]{xcolor}
\usepackage[numbers,square]{natbib}
\usepackage{hyperref}
\hypersetup{
    colorlinks=true,
    linkcolor=blue, 
    urlcolor=red,
    citecolor=Green
    }
\usepackage{enumitem}
\usepackage{tikz}
\usepackage{tikz-cd}
\usetikzlibrary{arrows.meta,positioning}
\definecolor{processblue}{cmyk}{0.96,0,0,0} 
 
\makeatletter
\def\theenumi{\@alph\c@enumi}
\makeatother

\theoremstyle{plain}

\newtheorem{lemma}[equation]{Lemma}
\newtheorem{corollary}[equation]{Corollary}
\newtheorem{proposition}[equation]{Proposition}
\newtheorem{maintheorem}[equation]{Theorem}

\theoremstyle{definition}

\newtheorem{remark}[equation]{Remark}

\newtheorem{example}[equation]{Example}

\newtheorem{definition}[equation]{Definition}

\newtheorem{notation}[equation]{Notation}

\newtheorem{discussion}[equation]{Discussion}

\newtheorem{observation}[equation]{Observation}

\newtheorem{construction}[equation]{Construction}

\DeclareMathOperator{\ev}{ev}
\newcommand{\evSchub}{\ev_{\mathrm{Schub}}}
\newcommand{\evIm}{\ev_{\mathrm{Im}}}
\newcommand{\parBox}{\operatorname{par}_{\mathrm{box}}^{\mathsf{sgn}}}
\newcommand{\evImBox}{\ev_{\mathrm{Im},\mathrm{box}}^{\mathsf{sgn}}}
\newcommand{\affineEvIm}{\widehat{\ev}_{\mathrm{Im},Q}}
\newcommand{\invAffineDerivative}{(D\affineEvIm)^{-1}}
\newcommand{\invAffineNorm}{\bigl\|\invAffineDerivative\bigr\|_{\infty\to\infty}}
\newcommand{\innerImageQ}{\operatorname{Image}^{\mathrm{inner}}_Q}
\newcommand{\outerImageQ}{\operatorname{Image}^{\mathrm{outer}}_Q}

\usepackage[T1]{fontenc}
\usepackage{lmodern}
\newcommand{\Fl}{\operatorname{Fl}}
\newcommand{\GL}{\mathrm{GL}}

\newcommand{\cP}{\#\mathrm P}
\newcommand{\BPcP}{\mathrm{BP}\mathbin{\cdot}\#\mathrm P}

\newcommand{\dist}{\operatorname{dist}}
\newcommand{\distIdSq}{\dist_{I}^{\,2}}
\newcommand{\hatDistIdSq}{\operatorname{d\smash[t]{\widehat{\mathrm{ist}}}}_{I}^{\,2}}
\newcommand{\norm}[1]{\left\lVert#1\right\rVert}

\newcommand{\ProblemName}[1]{\textnormal{\textsc{#1}}}
\newcommand{\Schubert}{\ProblemName{Schubert}}
\newcommand{\SchubertThreshold}{\ProblemName{SchubertThreshold}}
\newcommand{\SchubertVanishing}{\ProblemName{SchubertVanishing}}
\newcommand{\SchubertNonvanishing}{\ProblemName{SchubertNonvanishing}}
\newcommand{\SchubertOdd}{\ProblemName{SchubertOdd}}
\newcommand{\Hard}{\ProblemName{Hard}}
\newcommand{\SpaceComplete}{\ProblemName{SpaceComplete}}
\newcommand{\TableBitOne}{\ProblemName{TableBitOne}}

\hypersetup{pdftitle={A Schubert Sandwich: \#P-Hardness and Conditional Completeness},pdfauthor={Reuven Hodges, Hanzhang Yin}}
\title{A Schubert Sandwich: $\#\mathrm P$-Hardness and Conditional Completeness}

\author{Reuven Hodges}
\address{Department of Mathematics, University of Kansas, Lawrence, KS, 66045, USA}
\email{rmhodges@ku.edu}
\author{Hanzhang Yin}
\address{Department of Mathematics, University of Kansas, Lawrence, KS, 66045, USA}
\email{hanyin@ku.edu}

\date{}
\begin{document}
\begin{abstract}
We give a polynomial-time metric reduction from $\#\mathrm{SAT}$ to $\Schubert$, the problem of computing type~A Schubert structure constants. Given a $3$-CNF formula $F$ and a positive integer $s$ in unary, we construct explicit permutations $u,v,w$ such that $u^{-1}w$ has exactly one nontrivial cycle and $c^w_{u,v}\equiv\#\mathrm{SAT}(F)\pmod{2^s}$. We use this reduction to show that deciding whether a Schubert coefficient is odd is $\oplus\mathrm P$-complete under polynomial-time many-one reductions. For arbitrary permutation triples, a randomized counting argument places $\Schubert$ in $\BPcP$ using two polynomial-time predicates with a common witness format. Their counts bound the coefficient from below and above, respectively, for every seed, and the expected gap is at most $2^{-s}$ for a unary parameter $s\ge1$. Compressing the seeds on which the bounds disagree gives $\Schubert\in\#\mathrm P^{\mathrm{NP}}$, so $\Schubert\notin\#\mathrm P$ would imply $\mathrm P\ne\mathrm{NP}$.
Zimand's circuit hardness hypothesis asserts that some language decidable in deterministic time $2^{O(k)}$ requires exponential-size circuits at every sufficiently large input length $k$, even with gates for a fixed $\mathrm{PSPACE}$-complete language. Under either Zimand's hypothesis or Korten and Santhanam's strong hardness hypothesis $\mathsf{SH}(\mathrm{NP},1)$, we prove that $\Schubert$ belongs to $\cP$. Together with the metric reduction above, this gives conditional $\cP$-completeness under polynomial-time metric reductions.
\end{abstract}

\maketitle

\section{Introduction}

The Littlewood--Richardson coefficients govern multiplication in the Schubert basis of the cohomology of a Grassmannian. In 1934, Littlewood and Richardson proposed a beautifully simple rule for computing them~\cite{LR34}. The rule begins by filling the boxes of a skew Young diagram with prescribed entries. Each filling that satisfies the row, column, and reading-word conditions is a \emph{Littlewood--Richardson tableau} and contributes one to the coefficient~\cite{BKT04}.

Passing from the Grassmannian to the full flag variety, we can again multiply two Schubert classes and expand their product in the Schubert basis. The resulting structure constants count points in generic intersections, so geometry explains their nonnegativity. Stanley asked for a combinatorial explanation of this nonnegativity~\cite[Problem~11]{S00}, a longstanding open problem in Schubert calculus~\cite{K23}. What might take the place of a Littlewood--Richardson tableau for three arbitrary permutations? One feature of the Littlewood--Richardson rule suggests the precise computational question. Given a filling, we can check in polynomial time whether it is a Littlewood--Richardson tableau of the required shape and content. Is there an analogous test for three permutations, one for which the number of accepted polynomial-length witnesses is exactly the corresponding Schubert structure constant? In the language of complexity theory, this asks whether the Schubert counting problem belongs to $\cP$~\cite{P24}.

\subsection{The Schubert counting problem}\label{sec:schubert-counting-problem}
Schubert calculus, the study of how Schubert classes multiply, is a cornerstone of enumerative geometry~\cite{V06} and has shaped both algebraic combinatorics~\cite{BS98,KM05} and representation theory~\cite{K98,KT99}. Let $\Fl(n)$ be the variety of complete flags in $\mathbb C^n$. For $a\in S_n$, let $X_a$ and $X^a$ be the closures of the orbits of the permutation flag under the invertible upper and lower triangular matrices, respectively, where the $j$th subspace of that flag is $\operatorname{span}(e_{a(1)},\ldots,e_{a(j)})$. Write $X_a^\circ$ and $X^a_\circ$ for their respective open Schubert cells. Then $\dim X_a=\operatorname{codim}X^a=\ell(a)$, the number of inversions of $a$. The classes $\sigma_a=[X^a]$ form a $\mathbb Z$-basis of $H^*(\Fl(n),\mathbb Z)$. The \emph{Schubert structure constants} $c^w_{u,v}$ are defined by the product
\[
  \sigma_u\sigma_v=\sum_{w\in S_n}c^w_{u,v}\,\sigma_w.
\]
Borel's presentation identifies this cohomology ring with $\mathbb Z[x_1,\ldots,x_n]/(e_1,\ldots,e_n)$, where $e_i$ is the $i$th elementary symmetric polynomial~\cite{B53}. For each permutation $w$, the Schubert polynomial $\mathfrak S_w$ of Lascoux and Sch\"utzenberger represents $\sigma_w$ in this presentation for every $n$ with $w\in S_n$~\cite{LS82}. Thus $c^w_{u,v}$ is the coefficient of $\mathfrak S_w$ in the Schubert polynomial expansion of $\mathfrak S_u\mathfrak S_v$.

The Schubert class $\sigma_a$ has cohomological degree $2\ell(a)$, so $c^w_{u,v}$ can be nonzero only if $\ell(w)=\ell(u)+\ell(v)$. We call a triple $(u,v;w)$ satisfying this equality \emph{balanced}. If $w_0$ is the longest permutation in $S_n$, then $\sigma_{w_0w}$ is dual to $\sigma_w$ for the intersection pairing~\cite[Proposition~1.3.6(i)]{B05}. Thus for a balanced triple, $c^w_{u,v}$ counts the points in the intersection of general translates of $X^u$, $X^v$, and $X^{w_0w}$.

Given a permutation triple $\mathbf w=(u,v;w)$ in explicit one-line notation, $\Schubert$ returns $c^w_{u,v}$ in binary. We call $\mathbf w$ a \emph{Monk input} if $v$ is a product of pairwise nonadjacent simple reflections $s_k=(k,k+1)$. We call $\mathbf w$ a \emph{single-cycle Pieri input} if $v$ is a product of factors $s_{k-1}s_k$ whose indices $k$ differ pairwise by at least three, and $u^{-1}w$ has exactly one nontrivial cycle, of length $\ell(w)-\ell(u)+1$. We use the binary Turing model with the encoding of Section~\ref{sec:uniformity}. A function belongs to $\cP$ if, on each input of length $m$, its value counts the strings in $\{0,1\}^{p_{\mathrm{wit}}(m)}$ accepted by a polynomial-time predicate, for some fixed polynomial $p_{\mathrm{wit}}$.

Positive combinatorial rules are known for several families of Schubert coefficients, including Monk and Pieri products~\cite{M59,S96}, products on two- and three-step flag varieties~\cite{BKPT16,B15,KZ26a}, products indexed by permutations with separated descents~\cite{H23,KZ26b}, and products of inverse Grassmannian classes~\cite{W13,PW24}. For arbitrary triples, Adve, Robichaux, and Yong discussed whether $\Schubert$ belongs to $\cP$ and asked whether deciding $c^w_{u,v}=0$ is $\mathrm{NP}$-hard~\cite[\S4]{ARY19}. Pak later conjectured that $\Schubert\notin\cP$~\cite[Conjecture~10.1]{P24}. An argument of Morales gives $\Schubert\in\mathrm{GapP}$~\cite[Proposition~10.2]{P24}, where $\mathrm{GapP}$ consists of differences of two $\cP$ functions. See also~\cite[Theorem~1.4]{PR25a}. Pak and Robichaux give an explicit signed puzzle count~\cite{PR26a}.

\subsection{Exact counting and parity}
A natural related question is whether computing a Schubert coefficient from three permutations given in one-line notation is $\cP$-hard. Littlewood--Richardson coefficients occur as Schubert coefficients for Grassmannian permutations, and Narayanan proved that computing them is $\cP$-complete when the parts of the indexing partitions are given in binary~\cite{N06}. For a partition triple of total bit length $L$, the corresponding Grassmannian permutations can require $2^{\Omega(L)}$ bits in one-line notation, so this identification does not give a polynomial-time reduction to $\Schubert$. Adve, Robichaux, and Yong proved that computing a monomial coefficient of a Schubert polynomial is $\cP$-complete when the permutation is given by its code~\cite{ARY21}. These monomial coefficients are themselves Schubert structure constants~\cite[Corollary~9.10]{LRS06}, but the code can be exponentially shorter than the one-line notation.

Pak and Panova conjectured $\cP$-hardness for Littlewood--Richardson coefficients even when the partitions are given in unary~\cite[Conjecture~8.1]{PP17}, which would imply $\cP$-hardness for $\Schubert$. Pak stated the conjecture for $\Schubert$ explicitly in his survey~\cite[\S13.4(10)]{P24}, and it appears as Conjecture~1.2 of Pak and Robichaux~\cite{PR25b}. As we finalized this manuscript, Panova posted a preprint~\cite{P26} establishing the unary analogue of Narayanan's theorem for Littlewood--Richardson coefficients. This gives $\cP$-hardness for $\Schubert$ under polynomial-time Turing reductions even for Grassmannian permutations.

By a different method, we show that $\Schubert$ is $\cP$-hard under polynomial-time metric reductions.
Such a reduction computes a single query in polynomial time and recovers the desired value in polynomial time from the original input and the exact answer.
For a Boolean formula $F$ on $N$ variables, $\#\mathrm{SAT}(F)$ counts its satisfying assignments in $\{0,1\}^N$. A formula in conjunctive normal form (CNF) is a conjunction of clauses, each a disjunction of literals (at most three per clause in $3$-CNF). Computing $\#\mathrm{SAT}(F)$ for $3$-CNF formulas $F$ is $\cP$-complete under polynomial-time parsimonious reductions~\cite[(1.3.3) and (1.3.6)]{W93}.

\begin{maintheorem}\label{thm:low-bits}
Given $x=(F,1^s)$, where $F$ is a $3$-CNF formula and $s\ge 1$, one can construct in deterministic polynomial time a single-cycle Pieri input $\mathbf w=(u,v;w)$ such that
\[
 c^w_{u,v}\equiv \#\mathrm{SAT}(F)\pmod{2^s}.
\]
The function $\#\mathrm{SAT}$ on $3$-CNF formulas admits a polynomial-time metric reduction to $\Schubert$ using a single exact query on a single-cycle Pieri input.
\end{maintheorem}

Our metric reduction recovers the number of satisfying assignments from a single exact query. Given a formula $F$ on $N$ variables, take $s=N+1$ and query the resulting coefficient $c^w_{u,v}$. Since $0\le\#\mathrm{SAT}(F)\le 2^N<2^{N+1}$, the least nonnegative residue of $c^w_{u,v}$ modulo $2^{N+1}$ is exactly $\#\mathrm{SAT}(F)$. A parsimonious reduction from $\#\mathrm{SAT}$ to $\Schubert$ would induce a many-one reduction from $\mathrm{SAT}$ to $\SchubertNonvanishing$, the decision problem that asks whether $\Schubert(\mathbf w)\ne 0$. Pak and Robichaux proved that the complementary problem $\SchubertVanishing$ lies in $\mathrm{coRP}$~\cite{PR26b}. Thus $\SchubertNonvanishing$ lies in $\mathrm{RP}$, and such a reduction would force $\mathrm{NP}=\mathrm{RP}$.

We first construct a graph with prescribed indegrees in which each satisfying assignment of $F$ gives one orientation, and the remaining orientations with those indegrees contribute a multiple of $2^s$. We preserve this count modulo $2^s$ by passing to allocations of labeled jobs to ordered sites, where each job must be assigned within a prescribed interval and each site must receive exactly two jobs. We then represent each job by a transposition so that the two jobs assigned to each site specify one step of the two-box Pieri rule; the resulting single-cycle Pieri coefficient counts the allocations exactly.

A decision problem belongs to $\oplus\mathrm P$ if, for some $g\in\cP$, $g(x)$ is odd exactly when $x$ is a yes-instance. Since parsimonious reductions preserve parity, deciding whether a $3$-CNF formula has an odd number of satisfying assignments is $\oplus\mathrm P$-complete. Taking $s=1$ in Theorem~\ref{thm:low-bits} gives a polynomial-time many-one reduction from this problem to $\SchubertOdd$, which asks whether $c^w_{u,v}$ is odd on input $\mathbf w=(u,v;w)$.

\begin{corollary}\label{cor:schubert-odd}
$\SchubertOdd$ is $\oplus\mathrm P$-complete under polynomial-time many-one reductions, even when restricted to single-cycle Pieri inputs.
\end{corollary}

Membership of $\SchubertOdd$ in $\oplus\mathrm P$ follows from the $\mathrm{GapP}$ upper bound of Pak and Robichaux~\cite[Theorem~1.4]{PR25a}, since the sum and difference of two witness counts have the same parity. Whether a triple is a single-cycle Pieri input can also be checked in polynomial time.

Unless $\mathrm P=\oplus\mathrm P$, Corollary~\ref{cor:schubert-odd} rules out a polynomial-time parsimonious reduction from $\Schubert$ to the permanent of an integer matrix. Indeed, $\operatorname{per}(M)\equiv\det(M)\pmod 2$, so such a reduction would let us decide $\SchubertOdd$ in polynomial time by computing a determinant.

Theorem~\ref{thm:low-bits} shows that even the parity of a Schubert coefficient can encode the parity of $\#\mathrm{SAT}$. On Monk inputs, we can ask a different question. Here Monk's rule gives a positive combinatorial formula for the coefficient as a count of paths in Bruhat order. Each path is specified by a polynomial-length sequence of transpositions that can be checked in polynomial time, so the restriction of $\Schubert$ to Monk inputs belongs to $\cP$. Our reduction from the zero-one permanent shows that counting these paths is already $\cP$-complete under polynomial-time metric reductions.

\begin{maintheorem}\label{thm:hardness}
The zero-one permanent admits a polynomial-time metric reduction to $\Schubert$ using a single exact query on a Monk input. Under these reductions, $\Schubert$ is $\cP$-hard, and its restriction to Monk inputs is $\cP$-complete.
\end{maintheorem}

The Monk case thus shows that $\cP$-completeness is compatible with a positive combinatorial rule. For arbitrary triples, the question remains whether $c^w_{u,v}$ counts objects that can be verified in polynomial time.

For the permanent, we apply the same allocation construction to a $3$-CNF formula whose satisfying assignments encode the perfect matchings of the input matrix. Replacing each of the $S$ sites by two labeled columns gives a matrix with consecutive ones in each row and $2^S$ perfect matchings per allocation. These matchings are in bijection with the paths counted by Monk's rule for a single coefficient. Combining our interval-matrix lemma with Liu and Meng's result on monotone bipartite graphs~\cite[Theorem~1.1(i)]{LM26} would give $\cP$-hardness on Monk inputs under polynomial-time \emph{Turing} reductions; our construction gives a polynomial-time \emph{metric} reduction using a single exact query.

\subsection{Randomized exact counting and the sandwich}
We use $\BPcP$ in the following function sense. A nonnegative integer-valued function $f$ belongs to $\BPcP$ if there are $g\in\#\mathrm P$ and a polynomial $q$ such that, for every input $x$, a uniform $R\in\{0,1\}^{q(|x|)}$ satisfies $g(x,R)=f(x)$ with probability at least $2/3$.

\begin{maintheorem}[A common-witness $\BPcP$ sandwich]\label{thm:sandwich}
For a Schubert input $\mathbf w=(u,v;w)$ and an integer $s\ge1$, write $x=(\mathbf w,1^s)$ for the corresponding binary input. There are two $\mathrm{FP}$-computable length functions $\ell_{\mathrm{seed}},\ell_{\mathrm{wit}}\colon\{0,1\}^*\to\mathbb Z_{\ge0}$ and two deterministic polynomial-time predicates $\operatorname{ACC}_{\mathrm{low}},\operatorname{ACC}_{\mathrm{up}}\colon(\{0,1\}^*)^3\to\{0,1\}$ with the following properties for every such $x$. Both lengths are bounded by polynomials in $|x|$.

For each seed $R\in\{0,1\}^{\ell_{\mathrm{seed}}(x)}$, define the sets of binary witnesses by
\[
\begin{aligned}
 \mathcal L_{\mathrm{bin}}(x,R)
 &=\bigl\{W\in\{0,1\}^{\ell_{\mathrm{wit}}(x)}:
          \operatorname{ACC}_{\mathrm{low}}(x,R,W)=1\bigr\},\\
 \mathcal U_{\mathrm{bin}}(x,R)
 &=\bigl\{W\in\{0,1\}^{\ell_{\mathrm{wit}}(x)}:
          \operatorname{ACC}_{\mathrm{up}}(x,R,W)=1\bigr\}.
\end{aligned}
\]
For every such seed $R$, these sets satisfy
\begin{equation}\label{eq:intro-sandwich}
 \mathcal L_{\mathrm{bin}}(x,R)\subseteq\mathcal U_{\mathrm{bin}}(x,R),\qquad
 |\mathcal L_{\mathrm{bin}}(x,R)|\le\Schubert(\mathbf w)\le|\mathcal U_{\mathrm{bin}}(x,R)|.
\end{equation}
For a uniformly chosen seed $R$,
\begin{equation}\label{eq:intro-gap}
 \mathbb E_R\bigl[|\mathcal U_{\mathrm{bin}}(x,R)\setminus\mathcal L_{\mathrm{bin}}(x,R)|\bigr]\le2^{-s}.
\end{equation}
Consequently, both cardinalities equal $\Schubert(\mathbf w)$ simultaneously with probability at least $1-2^{-s}$. In particular, $\Schubert\in\BPcP$.
\end{maintheorem}

For a balanced triple $(u,v;w)$, we fix one Schubert variety; for general translates of the other two, the intersection consists of $c^w_{u,v}$ points. A seed $R$ chooses the two translates by specifying a point on a finite grid in their coordinates. We subdivide the parameter space for the intersection points into cubes and approximate the equations on each cube by affine equations. The lower test counts a solution when it can certify one in the cube's interior. The upper test allows solutions on cube faces and admits multiple witnesses for a cube when the approximation cannot certify that it contains at most one solution. These counts bound $c^w_{u,v}$ for general translates. Since the lower acceptance conditions are open in the translate coordinates and the upper ones are closed, the bounds extend to every grid point. Now suppose a witness $W$ is accepted only by the upper test. Its cube restricts each coordinate of the grid point to a short interval, and once all but one coordinate are specified, a linear inequality confines the remaining coordinate to a still shorter interval. On a sufficiently fine grid, these restrictions let us describe the pair $(R,W)$ in $s$ fewer bits than $R$ alone. The expected gap is the number of such pairs divided by the number of seeds, so it is at most $2^{-s}$.

Taking $s=m+1$ and applying a union bound gives a single seed for which both counts are exact on every Schubert input of length $m$. As Remark~\ref{rem:schubert-advice} observes, this seed serves as polynomial-length advice, giving $\Schubert\in\#\mathrm P/\mathrm{poly}$ unconditionally.

\begin{maintheorem}[Exact counting with one $\mathrm{NP}$ query]\label{cor:oracle-counting}
We have $\Schubert\in\#\mathrm P^{\mathrm{NP}}$, with at most one $\mathrm{NP}$ query per nondeterministic branch. In particular, if $\Schubert\notin\#\mathrm P$, then $\mathrm P\ne\mathrm{NP}$.
\end{maintheorem}

Take $s=1$. If the two counts differ at a seed $R$, there is a witness $W$ that the upper test accepts at $R$ and the lower test rejects. The sandwich proof encodes each such pair $(R,W)$ by a binary string one bit shorter than $R$, from which both $R$ and $W$ can be recovered. There are only half as many strings of that length as there are seeds, so some seed occurs in no decoded pair. At every such seed the two tests agree on every witness, and their common count is $c^w_{u,v}$. To select one such seed, we adapt the range-avoidance construction of Chen, Hirahara, Li, and Ren~\cite{CHLR26}. The resulting search has a unique correct record of polynomial length. Every incorrect record admits a refutation checkable in polynomial time, so a single $\mathrm{NP}$ query can determine whether a proposed record is correct. Pairing the correct record with each lower witness at the selected seed gives exactly $c^w_{u,v}$ accepted pairs.

The decision problem $\SchubertThreshold$ takes as input a pair $y=(\mathbf w,k)$, where $\mathbf w=(u,v;w)$ is a $\Schubert$ input and $k$ is a positive integer given in binary. It outputs \textsc{yes} if and only if $c^w_{u,v}\ge k$.

\begin{corollary}\label{cor:threshold}
For every fixed polynomial $f$, the restriction of $\SchubertThreshold$ to inputs satisfying $k\le f(|y|)$ belongs to $\mathrm{NP}$.
\end{corollary}

\subsection{Conditional membership}\label{sec:conditional-intro}

Our final result places $\Schubert$ in $\cP$ under either of two hardness hypotheses. Under each hypothesis we choose the translates deterministically from the rank alone so that the witness count is exact for every balanced triple of that rank.

We use the circuit hardness hypothesis of Zimand~\cite[Section~2.5, Assumption~H1]{Z11} in the following form. Some language in $\mathrm E=\mathrm{DTIME}(2^{O(k)})$ requires exponential-size Boolean circuits at every sufficiently large input length $k$, even when the circuits may use membership gates for a fixed $\mathrm{PSPACE}$-complete language. We state the bound precisely in Section~\ref{sec:conditional-witness}.

This circuit lower bound belongs to a family of hardness assumptions that require an exponential lower bound for circuits with successively more powerful gates. The classical assumption of Impagliazzo and Wigderson~\cite{IW97} asserts that some language in $\mathrm E$ requires exponential-size ordinary Boolean circuits. Klivans and van Melkebeek~\cite{KvM02} studied the corresponding assumption for circuits that may also use $\mathrm{SAT}$ gates. Such a gate decides whether there exists a Boolean assignment satisfying its input formula. Allowing arbitrary alternation of existential and universal quantifiers gives a $\mathrm{PSPACE}$-complete problem: deciding the truth of a fully quantified Boolean formula. The circuit lower bound we use asserts that some language in $\mathrm E$ still requires exponential-size circuits when membership gates for this problem are allowed. Since $\mathrm{SAT}$ queries are special cases of quantified Boolean queries and the oracle gates may be omitted altogether, each assumption implies the preceding ones. In particular, Zimand's hypothesis implies the hypothesis of Impagliazzo and Wigderson and hence, by their theorem, $\mathrm P=\mathrm{BPP}$; this hypothesis also implies $\mathrm{PSPACE}\ne\mathrm{EXP}$. Every language in $\mathrm{PSPACE}$ reduces in polynomial time to the fixed complete language and therefore has polynomial-size circuits with those gates, whereas the hard language belongs to $\mathrm E\subseteq\mathrm{EXP}$. Vinodchandran and Zimand~\cite[Theorem~3.1]{VZ15} used this hypothesis to obtain near-optimal compression of strings from $\mathrm{PSPACE}/\mathrm{poly}$ sets. Other applications include constructing polynomial-size families of binary linear codes, most attaining the Gilbert--Varshamov bound~\cite{CSW06}, and reducing verifier randomness in public-coin interactive oracle proofs~\cite{ABCY22}.

An alternative assumption is Korten and Santhanam's strong hardness hypothesis $\mathsf{SH}(\mathrm{NP},1)$~\cite[Hypothesis~1]{KS25}. In the case we use, we prescribe a polynomial time bound $T(L)$. The hypothesis then gives a sequence of $L$-bit strings $f_L$ such that a deterministic algorithm can construct $f_L$ in time $T(L)$, yet any machine limited to time $T(L)^\epsilon$ can produce $f_L$ at only finitely many lengths, even with an $\mathrm{NP}$ oracle and $L^\epsilon$ bits of advice, where $0<\epsilon<1$ is independent of the chosen time bound. The authors are not aware of an implication in either direction between Zimand's circuit hardness hypothesis and $\mathsf{SH}(\mathrm{NP},1)$.

\begin{maintheorem}\label{thm:conditional-zimand}
Under either Zimand's circuit hardness hypothesis or Korten and Santhanam's $\mathsf{SH}(\mathrm{NP},1)$, $\Schubert\in\cP$. Consequently, $\Schubert$ is $\cP$-complete under polynomial-time metric reductions and admits a deterministic polynomial-time parsimonious reduction to $\#\mathrm{SAT}$.
\end{maintheorem}

As in the sandwich construction, we fix one Schubert variety and translate the other two by unitary matrices. For a balanced triple $(u,v;w)$ and a general pair of matrices, the fiber of the evaluation map of Section~\ref{sec:compact} is in bijection with the $c^w_{u,v}$ intersection points. For each sufficiently large $n$, we seek a single pair, with local real coordinates $t$, giving the correct count for every balanced triple of rank $n$. It suffices to choose $\tau>0$ so that, for every such triple, $t$ lies at infinity-norm distance greater than $\tau$ from the images of the parameter-space boundary and of the interior points where the differential has least singular value at most $\tau$. The fiber cardinality is then locally constant at $t$, hence equal to the generic count. Each intersection point has a unique witness consisting of a shift of the cubical subdivision and a cube in that shift.

We encode the same $L$-bit truth table of the language in Zimand's circuit lower bound in each coordinate $t_i$, spacing the bits farther apart as $i$ increases. Suppose separation fails for one balanced triple. With an initial segment of the table fixed, Milnor's component bound~\cite{M64} and D'Acunto--Kurdyka's geodesic-diameter bound~\cite{DK06} control the total length of the possible intervals for one coordinate. At suitable stages the interval containing that coordinate is so short that an approximation to its left endpoint determines a block of subsequent bits. Renegar's quantifier elimination~\cite{R92a,R92c} and Neff's root approximation~\cite{N94} let us specify this endpoint approximation by a polynomial index and a root index. Bounding how often two coordinates compete yields a short description of the table by such pairs, individual bits, and the triple's geometric data. From this description we can recover any bit from its address in space polynomial in $n+\log L$, giving a circuit of size polynomial in $n+\log L$ with gates for a $\mathrm{PSPACE}$-complete language. Choosing $L$ polynomial in $n$ of sufficiently large degree puts this size below Zimand's lower bound $L^\delta$ on $\log L$-bit inputs, for a fixed $\delta>0$. This proves separation for every balanced triple of rank $n$. Since the language lies in $\mathrm E$, we can compute all $L$ bits in $L^{O(1)}$ time and hence construct $t$ in polynomial time.

We write primarily for readers familiar with Schubert calculus, so we introduce the necessary definitions as they arise and explain the complexity-theoretic arguments in detail, particularly how we construct the reductions and bound running time and workspace.

Section~\ref{sec:hardness} reduces $\#\mathrm{SAT}$ to $\Schubert$ on single-cycle Pieri inputs (Theorem~\ref{thm:low-bits}) and the zero-one permanent to $\Schubert$ on Monk inputs (Theorem~\ref{thm:hardness}). Section~\ref{sec:compact} realizes the coefficient of a balanced triple as the cardinality of a generic fiber of the Schubert evaluation map. Section~\ref{sec:witness-sets} constructs the lower and upper witness sets, and Section~\ref{sec:discrepancy} bounds their expected discrepancy. Section~\ref{sec:uniformity} proves the randomized sandwich theorem (Theorem~\ref{thm:sandwich}) and the threshold bound (Corollary~\ref{cor:threshold}). Section~\ref{sec:one-np} uses the discrepancy encoding to count exactly with one $\mathrm{NP}$ query per nondeterministic branch (Theorem~\ref{cor:oracle-counting}). Finally, Section~\ref{sec:conditional-sat} proves conditional membership in $\cP$ (Theorem~\ref{thm:conditional-zimand}) by constructing a point at which the geometric count is exact. Appendix~\ref{app:conditional-shnp} gives the construction under $\mathsf{SH}(\mathrm{NP},1)$.

\section{Hardness and parity of Schubert coefficients}\label{sec:hardness}
We prove that $\Schubert$ is $\cP$-hard by giving a polynomial-time metric reduction from $\#\mathrm{SAT}$ to $\Schubert$ on single-cycle Pieri inputs that preserves the parity of the count. A second polynomial-time metric reduction, from the zero-one permanent to $\Schubert$ on Monk inputs, establishes $\cP$-completeness on that restriction.

Both reductions pass through the problem of counting interval allocations. There are $J$ labeled jobs and $S$ sites numbered from $1$ to $S$. For each job $j$, the allowed sites form an interval $I_j$ of consecutive sites in $\{1,\ldots,S\}$. Each site $p$ has a prescribed capacity $c_p$. An \emph{allocation} is a function $\alpha\colon\{1,\ldots,J\}\to\{1,\ldots,S\}$ such that $\alpha(j)\in I_j$ for every job $j$ and $\lvert\alpha^{-1}(p)\rvert=c_p$ for every site $p$. In particular, when $c_p=2$, the jobs assigned to site $p$ form an unordered pair.

Given a $3$-CNF formula $F$ and a positive integer $s$, we construct an instance with capacity two at every site whose number of allocations is congruent to $\#\mathrm{SAT}(F)$ modulo $2^s$. We then realize the number of allocations exactly as a Schubert coefficient on a single-cycle Pieri input. For the reduction from the zero-one permanent, we apply the same construction to a formula whose satisfying assignments are in bijection with the perfect matchings of the input matrix. We now label the two places at each site. Each allocation gives $2^S$ assignments to the labeled places, one for each choice of how to order the pair at every site. We realize the total number of these assignments as a Schubert coefficient on a Monk input, so dividing that coefficient by $2^S$ recovers the allocation count.

\subsection{From satisfying assignments to interval allocations}\label{sec:sat-allocations}
Given a $3$-CNF formula $F$ and a positive integer $s$, we construct an undirected graph and prescribe an indegree at each vertex so that the number of orientations with those indegrees is congruent to $\#\mathrm{SAT}(F)$ modulo $2^s$.

We first rewrite each clause of $F$ as a system of \emph{exactly-one constraints}. For literals $L_1,\ldots,L_r$, write $E(L_1,\ldots,L_r)$ for the condition that exactly one of the listed literals is true. Regarding false and true as $0$ and $1$, respectively, this is the equation $L_1+\cdots+L_r=1$. In particular, $E(L)$ requires $L$ to be true.

To express an AND gate with input literals $X,Y$ and output variable $Z$, introduce three fresh Boolean variables $P,Q,R$ and impose
\[
 E(\neg X,Z,P),\qquad E(\neg Y,Z,Q),\qquad E(P,Q,R).
\]
The first two equations give $Z+P=X$ and $Z+Q=Y$. If either input is zero, these equations force $Z=0$. If both inputs are one, setting $Z=0$ would force $P=Q=1$, contrary to the third equation. Thus $Z=X\land Y$, and the three equations determine $P,Q,R$ uniquely.

To form a disjunction $L_1\lor L_2$, apply the gate to $\neg L_1,\neg L_2$ and use the literal $\neg Z$ as its output. For a three-literal clause, apply this construction twice, first forming the disjunction of the first two literals and then its disjunction with the third. Require the final output of each clause to be true and impose all the resulting constraints together. An empty clause can instead be encoded by contradictory unary constraints. Keep all listed variables, including unused ones. If $F$ is the empty conjunction, adjoin a fresh variable forced to be true by a unary constraint. Once the original variables are fixed, every gate determines its auxiliary variables uniquely. Thus each satisfying assignment of $F$ extends to exactly one solution of the system, and each unsatisfying assignment extends to none. The construction has linear size.

\begin{construction}[The constraint multigraph]\label{con:constraint-multigraph}
Given a $3$-CNF formula $F$ and a positive integer $s$, we construct the \emph{constraint multigraph} $\mathsf{CST}_{F,s}$ with a prescribed indegree at each vertex. Apply the preceding conversion to $F$ and write the resulting constraints as $E(L_{h,1},\ldots,L_{h,r_h})$, where $L_{h,t}$ is the literal in position $t$ of constraint $h$.

Fix a variable $X$. List in lexicographic order all positions $(h,t)$ at which $L_{h,t}=X$ or $L_{h,t}=\neg X$. For the $i$th position on this list, create two vertices $A_{X,i}$ and $B_{X,i}$. Do this for every variable, including those introduced in the conversion to exactly-one constraints. For an original variable $X$ with no occurrences, create a single pair $A_{X,1},B_{X,1}$.

For each $X$ and $i$, join $A_{X,i}$ to $B_{X,i}$ by a path of $s$ segments, each consisting of two labeled parallel edges, using new internal vertices for each path. Also join $A_{X,i}$ to $B_{X,i+1}$ by a single edge, reading $i$ cyclically among the pairs for $X$.

For constraint $h$, create vertices $C_h$ and $D_h$. Suppose $(h,t)$ is the $i$th occurrence of $X$. If $L_{h,t}=X$, join $A_{X,i}$ to $C_h$ and $B_{X,i}$ to $D_h$. If $L_{h,t}=\neg X$, join $A_{X,i}$ to $D_h$ and $B_{X,i}$ to $C_h$. For an unused variable $X$, join $A_{X,1}$ and $B_{X,1}$ to a common new vertex. Each $A_{X,i}$ and $B_{X,i}$ now has degree four.

Prescribe indegree two at each $A_{X,i}$, each $B_{X,i}$, and every internal vertex of a doubled-edge path. For each constraint $h$, prescribe indegrees $1$ and $r_h-1$ at $C_h$ and $D_h$, respectively. For each unused variable $X$, prescribe indegree one at the new vertex joined to $A_{X,1}$ and $B_{X,1}$.
\end{construction}

\begin{example}\label{ex:constraint-multigraph}
Take $F=(X\lor Y)$ and $s=2$. Since $X\lor Y=\neg(\neg X\land\neg Y)$, we use the AND gate with inputs $\neg X,\neg Y$ and require its output $Z$ to be false. The four constraints, in order, are
\[
 \underset{h=1}{E(X,Z,P)},\qquad
 \underset{h=2}{E(Y,Z,Q)},\qquad
 \underset{h=3}{E(P,Q,R)},\qquad
 \underset{h=4}{E(\neg Z)}.
\]
When $X=Y=1$, for instance, both literals of the original clause are true, and the constraints have the unique solution $(Z,P,Q,R)=(0,0,0,1)$. When $X=Y=0$, the gate forces $Z=1$, which violates $E(\neg Z)$.

Figure~\ref{fig:constraint-multigraph} shows $\mathsf{CST}_{F,2}$. The third occurrence of $Z$ is the literal $\neg Z$ in constraint $4$. It gives the pair $A_{Z,3},B_{Z,3}$, with $A_{Z,3}$ joined to $D_4$ and $B_{Z,3}$ to $C_4$. The graph has $24{,}446{,}875$ orientations with the prescribed indegrees; reducing this count modulo $4$ gives $3$, the number of satisfying assignments of $X\lor Y$.
\end{example}

\begin{figure}[!htb]
\centering
\begin{tikzpicture}[
  x=1cm,y=1cm,font=\footnotesize,
  endpoint/.style={draw=black!55,fill=white,rounded corners=1pt,
    inner xsep=2.2pt,inner ysep=1.2pt,line width=.35pt},
  constraint vertex/.style={circle,draw=black,fill=black!5,
    inner sep=1.6pt,line width=.55pt},
  middle/.style={circle,fill=black,inner sep=0pt,minimum size=3.2pt},
  doubled/.style={draw=black,line width=.48pt},
  cyclic/.style={draw=black,dash pattern=on 2.3pt off 1.5pt,line width=.48pt},
  attachment/.style={draw=blue!32!black,line width=.53pt,
    preaction={draw=white,line width=2.5pt}},
  clause/.style={inner sep=1.3pt,fill=white}
]
\newcommand{\occurrencepath}[5]{%
  \node[endpoint] (A#1#2) at #3 {$A_{#1,#2}$};
  \node[middle]   (M#1#2) at #4 {};
  \node[endpoint] (B#1#2) at #5 {$B_{#1,#2}$};
  \draw[doubled] (A#1#2) to[bend left=25] (M#1#2)
                          to[bend left=25] (B#1#2);
  \draw[doubled] (A#1#2) to[bend right=25] (M#1#2)
                          to[bend right=25] (B#1#2);
}
\occurrencepath{X}{1}{(-6.30,.47)}{(-7.45,1.21)}{(-6.30,1.95)}
\occurrencepath{Y}{1}{(6.30,1.95)}{(7.45,1.21)}{(6.30,.47)}
\occurrencepath{Z}{1}{(-1.55,.47)}{(-1.55,1.21)}{(-1.55,1.95)}
\occurrencepath{Z}{2}{(1.55,1.95)}{(1.55,1.21)}{(1.55,.47)}
\occurrencepath{Z}{3}{(-.76,2.89)}{(0,2.89)}{(.76,2.89)}
\occurrencepath{P}{1}{(-4.24,-2.45)}{(-4.24,-1.70)}{(-4.24,-.95)}
\occurrencepath{P}{2}{(-2.05,-.95)}{(-2.05,-1.70)}{(-2.05,-2.45)}
\occurrencepath{Q}{1}{(4.24,-2.45)}{(4.24,-1.70)}{(4.24,-.95)}
\occurrencepath{Q}{2}{(2.05,-.95)}{(2.05,-1.70)}{(2.05,-2.45)}
\occurrencepath{R}{1}{(-.68,-3.80)}{(0,-4.63)}{(.68,-3.80)}

\foreach \from/\dest in {AX1/BX1,AY1/BY1,AR1/BR1,
    AZ1/BZ2,AZ2/BZ3,AZ3/BZ1,AP1/BP2,AP2/BP1,AQ1/BQ2,AQ2/BQ1}
  \draw[cyclic] (\from) -- (\dest);

\foreach \h/\cx/\cy/\dx/\dy in {
    1/-4.65/.47/-4.65/1.95, 2/4.65/1.95/4.65/.47,
    3/0/-.95/0/-2.45, 4/.76/3.92/-.76/3.92} {
  \node[constraint vertex] (C\h) at (\cx,\cy) {$C_{\h}$};
  \node[constraint vertex] (D\h) at (\dx,\dy) {$D_{\h}$};
}
\node[clause] at (-4.65,2.45) {$E(X,Z,P)$};
\node[clause] at (4.65,2.45) {$E(Y,Z,Q)$};
\node[clause] at (0,-.45) {$E(P,Q,R)$};
\node[clause] at (0,4.42) {$E(\neg Z)$};

\draw[attachment] (C1) -- (AX1)  (C1) -- (AZ1);
\draw[attachment] (D1) -- (BX1)  (D1) -- (BZ1);
\draw[attachment] (C1) .. controls (-5.43,-.50) and (-5.40,-2.45) .. (AP1);
\draw[attachment] (D1) .. controls (-3.45,1.32) and (-4.24,-.24) .. (BP1);

\draw[attachment] (C2) -- (AY1)  (C2) -- (AZ2);
\draw[attachment] (D2) -- (BY1)  (D2) -- (BZ2);
\draw[attachment] (C2) .. controls (6.05,.85) and (5.82,-2.45) .. (AQ1);
\draw[attachment] (D2) .. controls (5.00,-.12) and (4.96,-.95) .. (BQ1);

\draw[attachment] (C3) -- (AP2)  (C3) -- (AQ2);
\draw[attachment] (D3) -- (BP2)  (D3) -- (BQ2);
\draw[attachment] (C3) .. controls (-.86,-1.67) and (-.68,-2.98) .. (AR1);
\draw[attachment] (D3) .. controls (.46,-2.82) and (.68,-3.17) .. (BR1);

\draw[attachment] (D4) -- (AZ3)  (C4) -- (BZ3);
\end{tikzpicture}
\caption{The constraint multigraph $\mathsf{CST}_{F,2}$ for $F=(X\lor Y)$.
Each black dot is the internal vertex of a doubled-edge path. Dashed edges
join $A_{X,i}$ to $B_{X,i+1}$ cyclically for each variable $X$.
The prescribed indegree is one at each $C_h$, zero at $D_4$, and two elsewhere.}
\label{fig:constraint-multigraph}
\end{figure}

\begin{lemma}\label{lem:sat-orientations}
Given a $3$-CNF formula $F$ and $s\ge1$ in unary, one can construct in deterministic polynomial time a simple bipartite graph $G$ and a prescribed indegree $b_v$ for each vertex $v$ such that the number of orientations with these indegrees is congruent to $\#\mathrm{SAT}(F)$ modulo $2^s$. The $b_v$ sum to the number of edges, and both $b_v$ and $\deg_G(v)-b_v$ lie in $\{0,1,2\}$ for every $v$.
\end{lemma}
\begin{proof}
We first count the orientations of $\mathsf{CST}_{F,s}$ with the prescribed indegrees. Choose an orientation for every edge outside the doubled-edge paths, respecting the prescribed indegrees at the constraint vertices and at the vertices added for unused variables. We count the ways to complete this choice. On the path from $A_{X,i}$ to $B_{X,i}$, call an edge \emph{forward} if it points toward $B_{X,i}$ along the path. Suppose $j$ of the two edges already oriented at $A_{X,i}$ point into $A_{X,i}$. To give $A_{X,i}$ indegree two, exactly $j$ edges must point forward at the first step. The same number must point forward at every step. Indeed, for three consecutive vertices $a,b,c$ in that order, if $j$ edges point from $a$ to $b$, then $2-j$ must point from $c$ to $b$, leaving $j$ pointing from $b$ to $c$. If this gives the wrong indegree at $B_{X,i}$ for any path, there is no completion. Otherwise, a path with $j=0$ or $j=2$ has a unique orientation. On a path with $j=1$, we choose which of the two labeled edges points forward at each of the $s$ steps, giving $2^s$ choices. These choices are independent across paths, so if $k$ paths require $j=1$, the initial choice has $(2^s)^k$ completions.

It remains to count the orientations in which every doubled-edge path points entirely toward one endpoint, since all other initial choices contribute zero modulo $2^s$. If the path for $(X,i)$ points toward $A_{X,i}$, the two edges at $A_{X,i}$ outside the path both point out, and the two at $B_{X,i}$ both point in. If the path points toward $B_{X,i}$, the orientations of these four edges are reversed. Thus orienting the edge from $A_{X,i}$ to $B_{X,i+1}$ forces both adjacent paths to point toward their $A$-vertices, while the opposite orientation forces both to point toward their $B$-vertices. Following the cyclic edges around $X$, we conclude that either all its paths point toward their $A$-vertices or all point toward their $B$-vertices.

We now give a bijection between the satisfying assignments of $F$ and the orientations with the prescribed indegrees in which every doubled-edge path points entirely toward one endpoint. Given such an orientation, set $X$ to true if its paths point toward their $A$-vertices and to false if they point toward their $B$-vertices. Consider the $i$th occurrence of $X$, at position $t$ of constraint $h$. If $L_{h,t}=X$, the edge joining $A_{X,i}$ to $C_h$ points into $C_h$ exactly when $X$ is true. If $L_{h,t}=\neg X$, the edge joining $B_{X,i}$ to $C_h$ points into $C_h$ exactly when $X$ is false. Thus the indegree of $C_h$ is the number of true literals in constraint $h$. Since this indegree is one for every $h$, the assignment satisfies the exactly-one system. Restricting it to the original variables gives a satisfying assignment of $F$.

Conversely, take a satisfying assignment of $F$ and extend it uniquely to a solution of the exactly-one system. For each variable $X$, orient its paths toward their $A$-vertices if $X$ is true and toward their $B$-vertices if $X$ is false. The prescribed indegree two at each endpoint then forces the orientation of every edge outside the paths. These requirements agree at the two ends of each cyclic edge because both ends belong to the same variable. Each true literal contributes one incoming edge at $C_h$, and each false literal contributes one at $D_h$, giving the prescribed indegrees $1$ and $r_h-1$. For an unused variable, either truth value gives indegree one at the common neighbor of its two vertices. Reading the truth values from the paths recovers the assignment, and those truth values determine the orientation uniquely. This proves the bijection.

The bijection accounts for exactly the orientations in which every doubled-edge path points entirely toward one endpoint. To count the remaining orientations, sum over the initial choices of orientations for the edges outside the paths. Each initial choice that admits a completion and forces one forward edge at every step on $k\ge1$ paths has $(2^s)^k$ completions. Every remaining orientation is counted exactly once in this sum, since it determines its initial choice by restriction to the edges outside the paths. The sum is therefore divisible by $2^s$. Adding it to the $\#\mathrm{SAT}(F)$ orientations counted by the bijection gives the required congruence.

It remains to turn $\mathsf{CST}_{F,s}$ into a simple bipartite graph while preserving its number of orientations with the prescribed indegrees. Replace each edge $e$ with endpoints $u,v$ by a path $u\text{--}m_e\text{--}v$, using a distinct new vertex $m_e$ for each edge. The resulting graph $G$ is simple, since even parallel edges now pass through distinct new vertices. It is bipartite, since every edge joins an old vertex to a new one. Keep the prescribed indegrees at the old vertices and prescribe indegree one at each $m_e$. The two edges at $m_e$ must then form either $u\to m_e\to v$ or $u\leftarrow m_e\leftarrow v$. These are precisely the two orientations of $e$, with the same contribution to the indegrees at $u$ and $v$. Thus subdivision preserves the count exactly.

At every vertex other than $C_h,D_h$, the prescribed indegree is half the degree and is at most two. At $C_h$ and $D_h$, the prescribed indegrees are $1$ and $r_h-1$, and the corresponding outdegrees are $r_h-1$ and $1$. These are at most two since $1\le r_h\le3$. The prescribed indegrees at $C_h,D_h$ sum to $r_h$, half their combined degree. Summing over all vertices gives $\sum_v b_v=\tfrac12\sum_v\deg_G(v)=|E(G)|$. Finally, each doubled-edge path has $s$ steps, so the construction takes polynomial time because $s$ is given in unary.
\end{proof}

Brightwell and Winkler~\cite{BW05} encode truth assignments by orientations of parallel edges, using divisibility by a prime to eliminate the contribution of orientations in which those edges disagree. Huang and Lu~\cite{HL16} use the same doubled-edge path for interpolation in their reduction for counting Eulerian orientations. Here a path with one forward edge in each of its $s$ segments contributes a factor of $2^s$, giving the required congruence while keeping the prescribed indegrees and outdegrees at most two.

To pass from orientations to allocations, we put the vertices in order and give the job for each edge an interval determined by its endpoints. We add jobs whose allowed intervals all begin at the first site. Their role is to make the contribution from every indegree vector other than the prescribed one divisible by $2^s$.

\begin{lemma}\label{lem:sat-allocations}
Given a simple bipartite graph $G$ and prescribed indegrees $b=(b_v)_v$ satisfying the sum and degree bounds of Lemma~\ref{lem:sat-orientations}, and $s\ge1$ in unary, one can construct in polynomial time an interval allocation instance $\mathcal A_{G,b,s}$ in which each site has capacity one or two. Its number of allocations is congruent modulo $2^s$ to the number of orientations of $G$ with indegree vector $b$. One can also construct in polynomial time an instance $\overline{\mathcal A}_{G,b,s}$ on the same sites, all of capacity two, whose allocations are in bijection with those of $\mathcal A_{G,b,s}$.
\end{lemma}
\begin{proof}
Choose a bipartition $V(G)=V_1\sqcup V_2$. If $\sum_{v\in V_1}b_v$ is odd, adjoin two new vertices $x$ and $y$, placing $x$ in $V_1$ and $y$ in $V_2$, and add the edge $\{x,y\}$. Prescribe $b_x=1$ and $b_y=0$. The new edge must be oriented from $y$ to $x$, so every orientation of the original graph with the prescribed indegrees extends uniquely over this edge. Thus the number of such orientations is preserved, and the sum of the prescribed indegrees over $V_1$ increases by one, making it even. Denote the resulting graph by $G$ and number its vertices from $1$ to $|V(G)|$ so that every vertex of $V_1$ precedes every vertex of $V_2$.

We now construct an interval allocation instance $\mathcal A_{G,b,s}$ with $S=2s|V(G)|$ sites. In vertex order, give each vertex $v$ a block of $2s$ consecutive sites, beginning at site $2s(v-1)+1$ and ending at site $2sv$. Set $c_p=1$ at the first $s$ sites of each block and $c_p=2$ at the last $s$ sites. For each edge $\{u,v\}$, with $u\in V_1$ and $v\in V_2$, create one job with allowed interval $\{2su+1,\ldots,2sv\}$. This interval begins immediately after the block for $u$ and ends at the last site of the block for $v$. Next, for each site $p$, create $a_p$ additional jobs with allowed interval $\{1,\ldots,p\}$, where $a_p=2-b_v$ if $p=2sv$ is the last site of the block for $v$, and $a_p=c_p$ otherwise. These $a_p$ jobs are distinguishable; exchanging the assignments of two jobs assigned to different sites gives a different allocation. Since $b_v\le 2$, these multiplicities are nonnegative. The block for vertex $v$ contributes one additional job for each of its first $s$ sites, two for each of its next $s-1$ sites, and $2-b_v$ for its last site. Including the one job for each edge, the total number of jobs is
\[
 J=|E(G)|+\sum_{v\in V(G)}\bigl(s+2(s-1)+(2-b_v)\bigr)
 =|E(G)|+\sum_{v\in V(G)}(3s-b_v)
 =3s|V(G)|,
\]
since $\sum_v b_v=|E(G)|$. Each block has capacity $s+2s=3s$, so the total capacity of the sites is $3s|V(G)|$, equal to the number of jobs.

Introduce a variable $x_p$ for each site $p$ and form the product $\prod_{j=1}^{J}\bigl(\sum_{p\in I_j}x_p\bigr)$. Given an assignment $\alpha$ of each job to an allowed site, encode $\alpha$ by choosing $x_{\alpha(j)}$ from the factor for job $j$. Conversely, a choice of one summand from each factor specifies such an assignment. In the resulting monomial, the exponent of $x_p$ is the number of jobs assigned to site $p$. Thus the coefficient of $x_1^{c_1}\cdots x_S^{c_S}$ counts exactly the allocations of $\mathcal A_{G,b,s}$.

Set $P_p=x_1+\cdots+x_p$. For each site $p$, the construction of $\mathcal A_{G,b,s}$ introduced $a_p$ jobs with allowed interval $\{1,\ldots,p\}$. The factor for each of these jobs is $P_p$, so their product is $P_p^{a_p}$. The job for an edge $\{u,v\}$, with $u\in V_1$ and $v\in V_2$, has allowed interval $\{2su+1,\ldots,2sv\}$, so its factor is $x_{2su+1}+\cdots+x_{2sv}=P_{2sv}-P_{2su}$. Thus
\begin{equation}\label{eq:allocation-product}
 \#\{\text{allocations of }\mathcal A_{G,b,s}\}
 =
 [x_1^{c_1}\cdots x_S^{c_S}]
 \left(\prod_{p=1}^{S}P_p^{a_p}\right)
 \left(\prod_{\{u,v\}\in E(G)}(P_{2sv}-P_{2su})\right).
\end{equation}

To express the product over the edges in \eqref{eq:allocation-product} in terms of orientations of $G$, introduce a variable $y_v$ for each vertex $v$. Encode an orientation by choosing, from each factor $y_u+y_v$, the variable corresponding to the head of the edge $\{u,v\}$. Every choice of one summand per edge specifies an orientation, and the exponent of $y_v$ in the resulting monomial is the indegree of $v$. Thus, if $g_\beta$ denotes the number of orientations with indegree vector $\beta$, then
\begin{equation}\label{eq:orientation-product}
 \prod_{\{u,v\}\in E(G)}(y_u+y_v)
 =\sum_\beta g_\beta\prod_v y_v^{\beta_v}.
\end{equation}
On both sides of \eqref{eq:orientation-product}, substitute $y_v=\epsilon_vP_{2sv}$, where $\epsilon_v=-1$ for $v\in V_1$ and $\epsilon_v=1$ for $v\in V_2$. Each factor $y_u+y_v$ on the left becomes $P_{2sv}-P_{2su}$, so the left-hand side of \eqref{eq:orientation-product} becomes exactly the product over the edges in \eqref{eq:allocation-product}. Replacing that product in \eqref{eq:allocation-product} by the resulting right-hand side of \eqref{eq:orientation-product} gives
\[
 \#\{\text{allocations of }\mathcal A_{G,b,s}\}
 =\sum_\beta g_\beta
   \left(\prod_v\epsilon_v^{\beta_v}\right)
   [x_1^{c_1}\cdots x_S^{c_S}]
   \left(\prod_{p=1}^{S}P_p^{a_p}\prod_v P_{2sv}^{\beta_v}\right).
\]
For the prescribed indegree vector $b$, the sign is positive because $\sum_{v\in V_1}b_v$ is even.

Fix an indegree vector $\beta$ occurring among the orientations of $G$. The coefficient of $x_1^{c_1}\cdots x_S^{c_S}$ in $\prod_{q=1}^{S}P_q^{a_q}\prod_v P_{2sv}^{\beta_v}$ counts the ways to choose one summand from each factor so that $x_p$ is chosen exactly $c_p$ times for every $p$. We make these choices in the order $p=S,S-1,\ldots,1$. At step $p$, we choose the $c_p$ factors from which to take $x_p$. Among the factors still unused, a copy of $P_q$ is available precisely when $q\ge p$, since $P_q=x_1+\cdots+x_q$. Every factor used at an earlier step contained some $x_r$ with $r>p$, so it also contained $x_p$. Thus the number of factors available at step $p$ is the total number of copies of $P_q$ with $q\ge p$, less $\sum_{r>p}c_r$, regardless of which factors were chosen earlier.

There are $c_q$ copies of each $P_q$, except at the last site $q=2sv$ of each block, where there are $c_q+\beta_v-b_v$. If $\beta=b$, exactly $c_p$ factors are therefore available at every step $p$. Every choice is forced, so the coefficient is one and the term contributes $g_b$. Otherwise, let $v$ be the last vertex with $\beta_v\ne b_v$. Since $\beta_u=b_u$ at every later vertex $u$, the number of factors available at each step $p$ in the block for $v$ is $c_p+\beta_v-b_v$. If $\beta_v<b_v$, there are too few factors from which to choose $x_p$, so the coefficient is zero. If $\beta_v>b_v$, the excess is at most two, since $\beta_v\le\deg_G(v)$ and $\deg_G(v)-b_v\le2$. An excess of one gives two choices at each of the $s$ steps with $c_p=1$; an excess of two gives $\binom{4}{2}=6$ choices at each of the $s$ steps with $c_p=2$. In either case the coefficient is divisible by $2^s$. Hence the number of allocations of $\mathcal A_{G,b,s}$ is congruent to $g_b$ modulo $2^s$.

To obtain $\overline{\mathcal A}_{G,b,s}$, raise the capacity of each capacity-one site $p$ to two and add one job with allowed interval $\{p\}$; extending each allocation by these forced assignments gives a bijection whose inverse deletes the added jobs.
\end{proof}

\subsection{Realizing the allocations by a single-cycle Pieri input}\label{sec:sat-pieri}
We now construct a single Schubert coefficient equal to the number of allocations. Let $r\in\{1,2\}$, and fix an interval allocation instance with $S\ge 1$ sites, each of capacity $r$, and $J=rS$ labeled jobs. The allowed sites for job $j$ form a nonempty interval $I_j\subseteq\{1,\ldots,S\}$. For either value of $r$, we first construct a word that specifies a pair of permutation positions for each job and a cut for each site. When $r=2$, we use these positions and cuts to construct a single-cycle Pieri input whose coefficient counts the allocations. This applies in particular to $\overline{\mathcal A}_{G,b,s}$ from Lemma~\ref{lem:sat-allocations}. Section~\ref{sec:permanent-monk} uses the same word construction with $r=1$ for the reduction to Monk inputs. Recall from Section~\ref{sec:schubert-counting-problem} that $(u,v;w)$ is a single-cycle Pieri input if $v$ is a product of factors $s_{k-1}s_k$ whose indices $k$ differ pairwise by at least three, and $u^{-1}w$ has exactly one nontrivial cycle, of length $\ell(w)-\ell(u)+1$.

For each site $p$, form two words. To form the left word $W_p^{\mathrm L}$, write the labels of the jobs whose first allowed site is $p$, in increasing order, and append $r$ dots. To form the right word $W_p^{\mathrm R}$, write the labels of the jobs whose last allowed site is $p$, in increasing order, and append one dot.

The \emph{interval endpoint word} of the instance is the concatenation
\[
 W_1^{\mathrm L}W_1^{\mathrm R}\,W_2^{\mathrm L}W_2^{\mathrm R}\cdots W_S^{\mathrm L}W_S^{\mathrm R}.
\]
Each job label and each dot occupies one position in this word. Each label $j$ occurs twice, first in the left word for its first allowed site and then in the right word for its last allowed site. Let $a_j$ and $b_j$ be the indices of its first and second occurrences, respectively.

For each site $p$, let $k_p$ be the index in the concatenated word of the last dot of $W_p^{\mathrm L}$. The \emph{cut for site $p$} is the gap between positions $k_p$ and $k_p+1$, where $W_p^{\mathrm L}$ ends and $W_p^{\mathrm R}$ begins.

If $I_j=\{h,\ldots,t\}$, the first occurrence of $j$ lies in $W_h^{\mathrm L}$ and the second in $W_t^{\mathrm R}$. The cuts between the two occurrences are therefore exactly those for sites $h,\ldots,t$. Equivalently,
\begin{equation}\label{eq:site-layout}
 a_j\le k_p<b_j \quad\Longleftrightarrow\quad p\in I_j.
\end{equation}
The word has length $2J+(r+1)S$. Between the cuts for sites $p$ and $p+1$ lie the two words $W_p^{\mathrm R}W_{p+1}^{\mathrm L}$, so
\begin{equation}\label{eq:cut-spacing}
 k_{p+1}-k_p=|W_p^{\mathrm R}|+|W_{p+1}^{\mathrm L}|\ge r+1
 \qquad (1\le p<S).
\end{equation}

\begin{example}\label{ex:interval-endpoint-word}
Take two sites of capacity two and four jobs with allowed intervals
\[
 I_1=\{1\},\qquad I_2=I_3=\{1,2\},\qquad I_4=\{2\}.
\]
Jobs $1,2,3$ have site $1$ as their first allowed site, and only job $1$ has it as its last. At site $2$, only job $4$ begins its allowed interval, and jobs $2,3,4$ end theirs. The interval endpoint word is shown below, with vertical bars marking the cuts.
\[
 \underbrace{1\,2\,3\,\bullet\,\bullet}_{W_1^{\mathrm L}}
 \;\big|\;
 \underbrace{1\,\bullet}_{W_1^{\mathrm R}}
 \qquad
 \underbrace{4\,\bullet\,\bullet}_{W_2^{\mathrm L}}
 \;\big|\;
 \underbrace{2\,3\,4\,\bullet}_{W_2^{\mathrm R}}.
\]
The cuts are after positions $k_1=5$ and $k_2=10$. Both cuts lie between the two occurrences of label $2$, at positions $a_2=2$ and $b_2=11$. Only the first cut lies between the two occurrences of label $1$, at positions $1$ and $6$.
\end{example}

\begin{lemma}\label{lem:spaced-cuts}
Let $r\in\{1,2\}$ and $r\le k_1<\cdots<k_S<n$ with $k_{p+1}-k_p\ge r+1$ for every $1\le p<S$. Put $v_p=s_{k_p-r+1}\cdots s_{k_p}$ and $v=v_1\cdots v_S$. Then $\sigma_v=\prod_{p=1}^S\sigma_{v_p}$.
\end{lemma}
\begin{proof}
Each $v_p=s_{k_p-r+1}\cdots s_{k_p}$ acts only on the positions $k_p-r+1,\ldots,k_p+1$. Since $k_{p+1}-k_p\ge r+1$, these intervals are pairwise disjoint and occur in increasing order. Applying Macdonald's block-sum formula~\cite[(4.6)]{M91} successively gives $\mathfrak S_v=\prod_{p=1}^S\mathfrak S_{v_p}$. Passing to cohomology gives $\sigma_v=\prod_{p=1}^S\sigma_{v_p}$.
\end{proof}

We use cycle notation, so $(i_1,\ldots,i_m)$ sends $i_1$ to $i_2$, $i_2$ to $i_3$, and so on, with $i_m$ sent back to $i_1$. For $1\le a<b\le n$, let $t_{ab}$ be the transposition of positions $a$ and $b$. We say that $t_{ab}$ crosses the cut after $k$ if $a\le k<b$. Write $x\lessdot y$ when $y$ covers $x$ in the strong Bruhat order on $S_n$. Then $x\lessdot xt_{ab}$ precisely when $\ell(xt_{ab})=\ell(x)+1$. Equivalently, $x(a)<x(b)$ and no position $i$ with $a<i<b$ satisfies $x(a)<x(i)<x(b)$.

For $x,y\in S_n$ and $2\le k<n$, the two-box column Pieri rule~\cite[Theorem~$1'$]{S96} gives
\begin{equation}\label{eq:two-box-column-pieri}
 c^y_{x,s_{k-1}s_k}=
 \begin{cases}
  1, & \begin{aligned}
       &\text{if there exist }1\le a_i\le k<b_i\le n\quad(i=1,2)
           \text{ with }a_1\ne a_2\\
       &\text{such that }x\lessdot xt_{a_1b_1}
          \lessdot xt_{a_1b_1}t_{a_2b_2}=y,
       \end{aligned}\\[4pt]
  0, & \text{otherwise.}
 \end{cases}
\end{equation}
Thus $\sigma_y$ occurs with coefficient one in $\sigma_x\sigma_{s_{k-1}s_k}$ whenever such a chain exists, even if more than one chain reaches $y$.

\begin{lemma}\label{lem:sat-cycle}
Let $\mathcal A$ be an interval allocation instance with $S\ge1$ sites of capacity two and $J=2S$ labeled jobs, each with a nonempty allowed interval. Given $\mathcal A$, one can construct in deterministic polynomial time a balanced triple of permutations $\mathbf w=(u,v;w)$ such that $\mathbf w$ is a single-cycle Pieri input and
\[
 \Schubert(\mathbf w)=c^w_{u,v}=\#\{\text{allocations of }\mathcal A\}.
\]
\end{lemma}
\begin{proof}
We construct permutations $u,v,w\in S_n$, with $n=6J+3S+1$, for which the two-box column Pieri rule~\eqref{eq:two-box-column-pieri} computes $c^w_{u,v}$. The interval endpoint word of $\mathcal A$ occupies the first $2J+3S$ positions and gives one cut for each of the $S$ sites, after positions $k_1,\ldots,k_S$. For each job $j$, in addition to its two positions $a_j,b_j$ in the word, set aside the position $g_j=2J+3S+j$. Divide the next $3J$ positions into $J$ consecutive blocks of three. For $1\le j\le J$, let $k_{S+j}$ be the middle position of the $j$th block and place a cut immediately after it.

Define $u$ by
\begin{equation}\label{eq:sat-values}
 u(a_j)=3j-2,\quad u(b_j)=3j,\quad u(g_j)=3j-1,\quad u(n)=3J+1,
\end{equation}
assigning the remaining values to the remaining positions in increasing order. Set
\begin{equation}\label{eq:sat-cycle}
 v=\prod_{p=1}^{S+J}(s_{k_p-1}s_{k_p}),\qquad
 w=u\,(n,a_1,b_1,g_1,\ldots,a_J,b_J,g_J).
\end{equation}

The product defining $v$ is taken in order of increasing $p$. By \eqref{eq:cut-spacing}, the original cut indices are at least three apart. The first added cut has index $k_{S+1}=g_J+2\ge k_S+3$, and successive added cut indices differ by three. Hence Lemma~\ref{lem:spaced-cuts} gives $\sigma_v=\prod_{p=1}^{S+J}\sigma_{s_{k_p-1}s_{k_p}}$.

We can therefore compute $c^w_{u,v}$ by multiplying $\sigma_u$ successively by these factors and taking the coefficient of $\sigma_w$. Summing over the intermediate permutations gives
\[
 c^w_{u,v}
 =\sum_{\substack{\pi_0=u,\;\pi_{S+J}=w\\
                   \pi_1,\ldots,\pi_{S+J-1}\in S_n}}
   \prod_{p=1}^{S+J}c^{\pi_p}_{\pi_{p-1},\,s_{k_p-1}s_{k_p}}.
\]

At step $p$, the index $k_p$ specifies which transpositions may be used to pass from $\pi_{p-1}$ to $\pi_p$. The $p$th factor is one if two upward Bruhat covers take $\pi_{p-1}$ to $\pi_p$ using transpositions $t_{i_1j_1}$ and $t_{i_2j_2}$ with $i_1\ne i_2$ and $i_q\le k_p<j_q$ for $q=1,2$. Otherwise the factor is zero. Thus, by the two-box column Pieri rule~\eqref{eq:two-box-column-pieri}, $c^w_{u,v}$ counts the sequences $u=\pi_0,\ldots,\pi_{S+J}=w$ for which such a pair of covers exists at every step. We now show that these sequences of permutations are in bijection with the allocations of $\mathcal A$.

For each $p$, choose an intermediate permutation $\tau_p$ that gives the two covers $\pi_{p-1}\lessdot\tau_p\lessdot\pi_p$ required by \eqref{eq:two-box-column-pieri}. Reading the resulting chain backward gives
\begin{equation}\label{eq:sat-backward-chain}
 w=\pi_{S+J}\gtrdot\tau_{S+J}\gtrdot\pi_{S+J-1}
 \gtrdot\cdots\gtrdot\pi_1\gtrdot\tau_1\gtrdot\pi_0=u.
\end{equation}
Multiplying each permutation in \eqref{eq:sat-backward-chain} on the left by $u^{-1}$ gives the sequence
\begin{equation}\label{eq:sat-relative-sequence}
 u^{-1}w\longrightarrow u^{-1}\tau_{S+J}\longrightarrow u^{-1}\pi_{S+J-1}
 \longrightarrow\cdots\longrightarrow u^{-1}\pi_1
 \longrightarrow u^{-1}\tau_1\longrightarrow\mathrm{id}.
\end{equation}
Each arrow in \eqref{eq:sat-relative-sequence} is right multiplication by the same transposition as the corresponding cover in \eqref{eq:sat-backward-chain}, since $u^{-1}(\pi t_{ab})=(u^{-1}\pi)t_{ab}$ for each step from $\pi$ to $\pi t_{ab}$. Right multiplication by $t_{ab}$ exchanges the images of $a$ and $b$, splitting their cycle into two if they lie in the same cycle and joining their cycles otherwise. By \eqref{eq:sat-cycle}, the only nontrivial cycle of $u^{-1}w$ has length $3J+1$. Counting fixed points as cycles, the identity therefore has $3J$ more cycles than $u^{-1}w$. Since \eqref{eq:sat-relative-sequence} has exactly $2(S+J)=3J$ arrows, every swap must split a cycle.

Since every arrow in \eqref{eq:sat-relative-sequence} splits a cycle, every position fixed by $u^{-1}w$ is fixed by every permutation in \eqref{eq:sat-relative-sequence}. None of the corresponding swaps in \eqref{eq:sat-backward-chain} can therefore use such a position. Each of the first $2J$ swaps in \eqref{eq:sat-backward-chain} must exchange a position to the left of an added cut with one to its right. Every added cut comes after position $g_J$, and by \eqref{eq:sat-cycle}, $u^{-1}w$ fixes every position strictly between $g_J$ and $n$. Hence the position on the right in each of these swaps must be $n$.

To determine which positions can occur on the left, follow the cycle containing $n$ in \eqref{eq:sat-relative-sequence}. If this cycle is $(n,x_1,\ldots,x_t)$, exchanging $n$ with $x_i$ splits off $(x_1,\ldots,x_i)$ and leaves $(n,x_{i+1},\ldots,x_t)$ as the cycle containing $n$. The next swap with $n$ can therefore use only a position appearing after $x_i$. Reading the cycle $u^{-1}w$ in \eqref{eq:sat-cycle} starting just after $n$, we see that the left positions in the first $2J$ swaps must form a subsequence of $a_1,b_1,g_1,\ldots,a_J,b_J,g_J$.

We now use the downward covers in \eqref{eq:sat-backward-chain} to show that no $a_j$ can occur in this subsequence. Suppose a swap uses $a_j$, and let $\pi$ be the permutation in \eqref{eq:sat-backward-chain} immediately before that swap. The position $a_j$ has not been used before, and $b_j$ comes later in the list. Hence $\pi(a_j)=w(a_j)=3j$ and $\pi(b_j)=w(b_j)=3j-1$, by \eqref{eq:sat-values} and \eqref{eq:sat-cycle}. A downward swap of $a_j$ and $n$ requires $\pi(n)<3j$. Since $3j-1$ already occupies position $b_j$, we would have $\pi(n)<\pi(b_j)<\pi(a_j)$. But $b_j$ lies strictly between $a_j$ and $n$, so the Bruhat cover criterion rules out this swap. Removing the $a_j$ from the list leaves exactly $2J$ positions for the $2J$ swaps. Reading backward from $w$, the successive positions exchanged with $n$ must therefore be
\begin{equation}\label{eq:sat-last-swaps}
 b_1,g_1,b_2,g_2,\ldots,b_J,g_J.
\end{equation}

Starting from $w$, we prove by induction on $j$ that every swap in the first $j$ pairs of \eqref{eq:sat-last-swaps} is a downward Bruhat cover and that, after these pairs, position $n$ carries $3j+1$. The case $j=0$ holds since $w(n)=1$. For $1\le j\le J$, the induction hypothesis gives $3j-2$ in position $n$ just before the swaps with $b_j$ and $g_j$. Neither position has yet been used, so by \eqref{eq:sat-values} and \eqref{eq:sat-cycle} their entries are still $w(b_j)=3j-1$ and $w(g_j)=3j+1$. The swap with $b_j$ is a downward cover because it exchanges consecutive values, with the larger value on the left. The swap with $g_j$ then exchanges $3j+1$ and $3j-1$. The only value that could block this cover is $3j$, which lies at $a_j<g_j$. Position $n$ now carries $3j+1$, completing the induction. Both swaps in each pair cross every added cut, and their left positions $b_j$ and $g_j$ are distinct, as \eqref{eq:two-box-column-pieri} requires.

Consider the effect of these swaps on the cycles in \eqref{eq:sat-relative-sequence}. For each $j$, the swap with $b_j$ splits off the two-cycle $(a_j,b_j)$, and the swap with $g_j$ leaves $g_j$ fixed. After the first $2J$ swaps, the relative permutation is therefore $\prod_{j=1}^{J}(a_j,b_j)$. To reach the identity, each of the remaining $J$ swaps must split one of these two-cycles by exchanging $a_j$ with $b_j$. At this point in \eqref{eq:sat-backward-chain}, positions $a_j$ and $b_j$ carry $3j$ and $3j-2$, and the only value between them, $3j-1$, lies at $g_j>b_j$. Thus exchanging $a_j$ with $b_j$ is a downward cover. The swaps for other jobs leave these three entries in place. Following the $2J$ swaps in \eqref{eq:sat-last-swaps} by the $J$ job swaps in any order therefore gives a chain of $3J$ downward covers from $w$ to $u$. Hence $\ell(w)-\ell(u)=3J$. The $S+J$ factors of $v$ each have length two and act on disjoint consecutive blocks, so $\ell(v)=2(S+J)=3J$. Thus $(u,v;w)$ is balanced.

By \eqref{eq:site-layout}, job $j$ is allowed at site $p$ precisely when the transposition $t_{a_j b_j}$ crosses the cut after $k_p$. Given an allocation of $\mathcal A$, start at $w$, perform the forced swaps \eqref{eq:sat-last-swaps}, and then visit the sites in order $S,S-1,\ldots,1$. At site $p$, perform the swaps $t_{a_j b_j}$ for the two jobs $j$ assigned there. Both swaps cross the cut after $k_p$ by \eqref{eq:site-layout}. They have distinct left positions and commute, so either order gives the same endpoint $\pi_{p-1}$ from $\pi_p$. Conversely, given a sequence counted by $c^w_{u,v}$, the two nontrivial cycles of $\pi_p^{-1}\pi_{p-1}$ identify the two jobs assigned to site $p$. By \eqref{eq:site-layout}, each job is allowed at that site, and each occurs exactly once because its two-cycle is split exactly once. These constructions are inverse. In particular, if $\mathcal A$ has no allocation, no sequence of endpoints satisfies all the cut conditions, and $c^w_{u,v}=0$.

Equation~\eqref{eq:sat-cycle} expresses $v$ as a product of factors $s_{k_p-1}s_{k_p}$, and we have shown that $k_{p+1}-k_p\ge3$ for every $1\le p<S+J$. The same equation gives $u^{-1}w$ as a single cycle of length $3J+1=\ell(w)-\ell(u)+1$. Hence $\mathbf w=(u,v;w)$ is a single-cycle Pieri input. Since $n=6J+3S+1$, the construction gives the three permutations in one-line notation in deterministic polynomial time.
\end{proof}

\begin{proof}[Proof of Theorem~\ref{thm:low-bits}]
Given $x=(F,1^s)$, apply Lemma~\ref{lem:sat-orientations} to construct a simple bipartite graph $G$ and a prescribed indegree vector $b$ such that the number of orientations of $G$ with indegree vector $b$ is congruent to $\#\mathrm{SAT}(F)$ modulo $2^s$. Applying Lemma~\ref{lem:sat-allocations} to $G,b$ with the same $s$ gives an interval allocation instance $\overline{\mathcal A}_{G,b,s}$ in which every site has capacity two and whose number of allocations is congruent to that orientation count modulo $2^s$. Lemma~\ref{lem:sat-cycle} now gives a single-cycle Pieri input $\mathbf w=(u,v;w)$ satisfying
\[
 \Schubert(\mathbf w)=c^w_{u,v}
 =\#\{\text{allocations of }\overline{\mathcal A}_{G,b,s}\}
 \equiv\#\mathrm{SAT}(F)\pmod{2^s}.
\]
The three constructions together take deterministic polynomial time in the length of $(F,1^s)$.

For the metric reduction, let $N$ be the number of variables of $F$. Take $s=N+1$, construct $\mathbf w$ as above, and make one exact query to $\Schubert$ on $\mathbf w$. Since $0\le\#\mathrm{SAT}(F)\le 2^N<2^{N+1}$, the least nonnegative residue of the oracle answer modulo $2^{N+1}$ is $\#\mathrm{SAT}(F)$. The unary string $1^{N+1}$ has polynomial length in the input size. Moreover, if $\overline{\mathcal A}_{G,b,s}$ has $J$ jobs and $S$ sites, the oracle answer is at most $S^J$, since each job is assigned to one site. Thus the answer has polynomial bit length, and its residue can be computed in polynomial time.
\end{proof}

\subsection{From the zero-one permanent to Monk inputs}\label{sec:permanent-monk}

We prove Theorem~\ref{thm:hardness} by giving a polynomial-time metric reduction from the zero-one permanent to $\Schubert$ on Monk inputs. Given a square zero-one matrix $B$, we construct a single Monk input and recover $\operatorname{per}(B)$ in polynomial time from $B$ and the resulting Schubert coefficient.

Call a square zero-one matrix an \emph{interval matrix} if the ones in each row occupy consecutive columns in the given column order; a row may be empty. A \emph{perfect matching} of a $k\times k$ zero-one matrix $M$ is a bijection $\alpha\colon\{1,\ldots,k\}\to\{1,\ldots,k\}$ such that $M_{j,\alpha(j)}=1$ for every $j$. Its permanent $\operatorname{per}(M)$ counts these matchings.

Recall that $(u,v;w)$ is a Monk input if $v$ is a product of pairwise nonadjacent simple reflections. For $x\in S_n$ and $1\le k<n$, Monk's rule~\cite[Theorem~3]{M59} gives
\begin{equation}\label{eq:monk-rule}
 \sigma_x\,\sigma_{s_k}
 =\sum_{\substack{1\le a\le k<b\le n\\ \ell(xt_{ab})=\ell(x)+1}}
   \sigma_{xt_{ab}}.
\end{equation}
Thus multiplication by $\sigma_{s_k}$ gives one term for each upward cover of $x$ whose transposition crosses the cut after position $k$. Iterating \eqref{eq:monk-rule}, the coefficient of $\sigma_w$ in $\sigma_x\sigma_{s_{i_1}}\cdots\sigma_{s_{i_m}}$ counts directed paths from $x$ to $w$ in the Hasse diagram of the strong Bruhat order whose $t$-th step is an upward cover crossing the cut after $i_t$.

\begin{lemma}\label{lem:interval-schubert}
Given a $k\times k$ interval matrix $M$ with $k\ge1$, one can construct in deterministic polynomial time a balanced triple $\mathbf w=(u,v;w)$ of permutations in $S_n$, with $n\le4k$, such that $\mathbf w$ is a Monk input and $\Schubert(\mathbf w)=c^w_{u,v}=\operatorname{per}(M)$.
\end{lemma}
\begin{proof}
If $M$ has an empty row, its permanent is zero. Take $(u,v;w)=(213,213;231)$ in $S_3$. This triple is balanced, and $\sigma_{213}^2=\sigma_{312}$ by \eqref{eq:monk-rule}, so $c^{231}_{213,213}=0$.

Now suppose every row of $M$ contains a one. Define the interval allocation instance $\mathcal A_M$ by taking the $k$ rows of $M$ as jobs and the $k$ columns, in their given order, as sites of capacity one. The allowed sites for job $j$ form the interval $I_j=\{p:M_{jp}=1\}$. Assigning job $j$ to site $p$ matches row $j$ to column $p$, so the allocations of $\mathcal A_M$ are precisely the perfect matchings of $M$.

Form the interval endpoint word of $\mathcal A_M$ as in Section~\ref{sec:sat-pieri}. The word has length $4k$; job $j$ occurs at positions $a_j,b_j$, and the cut for site $p$ follows position $k_p$. Set $u(a_j)=2j-1$ and $u(b_j)=2j$, and fill the remaining positions of $u$ with the remaining values in increasing order. Put
\[
 v=\prod_{p=1}^k s_{k_p},\qquad
 w=u\prod_{j=1}^k t_{a_j b_j}.
\]
By \eqref{eq:cut-spacing}, $k_{p+1}-k_p\ge2$, so the simple reflections in $v$ are pairwise nonadjacent. In particular, $\ell(v)=k$. Apply the $k$ job transpositions to $u$ in any order. When $t_{a_j b_j}$ is applied, positions $a_j,b_j$ still carry $2j-1,2j$, since all other job transpositions leave those positions fixed. Exchanging these consecutive values gives an upward cover, so the $k$ steps form a path from $u$ to $w$. Hence $\ell(w)-\ell(u)=k$, and the triple is balanced.

Lemma~\ref{lem:spaced-cuts} gives $\sigma_v=\prod_{p=1}^k\sigma_{s_{k_p}}$. By \eqref{eq:monk-rule}, $c^w_{u,v}$ counts paths from $u$ to $w$ whose $p$th cover crosses the cut after $k_p$. We show that these paths are in bijection with the allocations of $\mathcal A_M$, with the transposition at step $p$ identifying the job assigned to site $p$. To see which transpositions can occur, read any such path backwards and multiply every permutation on the left by $u^{-1}$. The resulting sequence goes from $u^{-1}w=\prod_j(a_j,b_j)$ to the identity by the same $k$ transpositions. Right multiplication by a transposition splits one cycle or joins two. Since the identity has $k$ more cycles than $u^{-1}w$, each step must split one of the remaining two-cycles $(a_j,b_j)$. Thus every job transposition occurs exactly once.

By \eqref{eq:site-layout}, $t_{a_j b_j}$ crosses the cut after $k_p$ precisely when $M_{jp}=1$. Given an allocation of $\mathcal A_M$, use at step $p$ the transposition for the unique job assigned to site $p$. Conversely, if step $p$ of a path uses $t_{a_j b_j}$, assign job $j$ to site $p$. These constructions are inverse, proving $c^w_{u,v}=\operatorname{per}(M)$. The word and the three permutations in one-line notation can all be constructed in polynomial time.
\end{proof}

\begin{proof}[Proof of Theorem~\ref{thm:hardness}]
Given a square zero-one matrix $B$, form a CNF formula with one variable for each entry equal to one, requiring exactly one such entry to be chosen in each row and each column. Its satisfying assignments are in bijection with the perfect matchings of $B$. By the parsimonious reduction to $3$-CNF~\cite[(1.3.6)]{W93}, we obtain in polynomial time a $3$-CNF formula $F$ with $\#\mathrm{SAT}(F)=\operatorname{per}(B)$.

Let $N$ be the number of variables of $F$, and set $s=N+1$. Apply Lemma~\ref{lem:sat-orientations} to $(F,1^s)$ to obtain the graph $G$ and prescribed indegrees $b$. By Lemma~\ref{lem:sat-allocations}, the instance $\overline{\mathcal A}_{G,b,s}$ has $S$ sites of capacity two and $2S$ jobs, and its number of allocations $A$ satisfies $A\equiv\operatorname{per}(B)\pmod{2^{N+1}}$.

At this point the proof of Theorem~\ref{thm:low-bits} applies Lemma~\ref{lem:sat-cycle} to obtain a Pieri input; to obtain a Monk input, we instead turn the allocation instance into an interval matrix and apply Lemma~\ref{lem:interval-schubert}. Form a $2S\times2S$ zero-one matrix $M$ with one row for each job and two columns for each site. The columns for site $p$ are $2p-1$ and $2p$. In row $j$, the entries in these two columns are both one if $p\in I_j$ and both zero otherwise. The allowed sites for each job are consecutive, so $M$ is an interval matrix.

A perfect matching of $M$ gives an allocation by assigning job $j$ to site $p$ whenever row $j$ is matched to one of the two columns for $p$. Conversely, given an allocation, there are two ways to match the two jobs assigned to site $p$ to its two columns. These choices are independent across the $S$ sites, so
\begin{equation}\label{eq:allocation-permanent}
 \operatorname{per}(M)=2^S A.
\end{equation}

Apply Lemma~\ref{lem:interval-schubert} to $M$ and query $\Schubert$ on the resulting Monk input. The answer $C$ is $\operatorname{per}(M)$, so \eqref{eq:allocation-permanent} gives $C/2^S=A$. Since $A\equiv\operatorname{per}(B)\pmod{2^{N+1}}$ and $0\le\operatorname{per}(B)\le2^N$, taking the remainder of $C/2^S$ modulo $2^{N+1}$ recovers $\operatorname{per}(B)$ exactly. The query, $N$, and $S$ are computable from $B$ in polynomial time, and $C\le(2S)!$, so the exact division and reduction modulo $2^{N+1}$ also take polynomial time. This proves the metric reduction. Valiant proved that the zero-one permanent is $\cP$-complete~\cite[Theorem~1]{V79}; Zank\'o~\cite{Z91} and Ben-Dor and Halevi~\cite[Theorem~1]{BH93} established completeness under polynomial-time metric reductions. Composition therefore gives metric $\cP$-hardness both on Monk inputs and for unrestricted $\Schubert$.

For the $\cP$ upper bound on Monk inputs, we use the paths counted by Monk's rule as witnesses. Let $i_1<\cdots<i_m$ be the descents of $v$. A product of pairwise nonadjacent simple reflections has descents precisely at the indices of its factors, so we can recognize a Monk input by checking that $i_{t+1}-i_t\ge2$ for every $1\le t<m$ and that $v=s_{i_1}\cdots s_{i_m}$. On such an input, Lemma~\ref{lem:spaced-cuts} and \eqref{eq:monk-rule} show that $c^w_{u,v}$ counts paths from $u$ to $w$ whose $t$-th cover crosses the cut after $i_t$. A witness lists the $m$ pairs of positions to be exchanged, with each position written in a fixed number of bits. Starting at $u$, we check at step $t$ that the proposed positions $a,b$ satisfy $1\le a\le i_t<b\le n$ and that exchanging them increases the length by one. We accept if all checks pass and the final permutation is $w$. Each path counted by $c^w_{u,v}$ gives exactly one accepting witness, and all checks take polynomial time. Thus the restriction of $\Schubert$ to Monk inputs belongs to $\cP$.
\end{proof}

By Lemma~\ref{lem:sat-cycle}, the allocation count $A$ in \eqref{eq:allocation-permanent} is a Schubert coefficient on a single-cycle Pieri input. Equation~\eqref{eq:allocation-permanent} gives $\operatorname{per}(M)=2^S A$, where $S$, the number of sites, can grow with the input. One might ask whether a fixed exponent $t\ge0$ would suffice for a polynomial-time reduction that, given a single-cycle Pieri input $(u,v;w)$, produces an integer matrix $D$ satisfying $\operatorname{per}(D)=2^t c^w_{u,v}$. For such a reduction, $\operatorname{per}(D)$ modulo $2^{t+1}$ would determine the parity of $c^w_{u,v}$. Since $t$ is fixed, Valiant's algorithm computes this remainder in polynomial time~\cite[Theorem~3]{V79}. By Corollary~\ref{cor:schubert-odd}, such a reduction would therefore imply $\mathrm P=\oplus\mathrm P$.

More generally, suppose a polynomial-time reduction on single-cycle Pieri inputs produces an integer matrix $D$ and integers $a\ne0$ and $b$ satisfying $\operatorname{per}(D)=a\,c^w_{u,v}+b$. If $2^t$ is the largest power of two dividing $a$, then $c^w_{u,v}$ is even exactly when $\operatorname{per}(D)\equiv b\pmod{2^{t+1}}$. If $t$ were bounded on all inputs by a constant $T$, computing $\operatorname{per}(D)$ modulo $2^{T+1}$ would suffice to test this congruence in polynomial time. Thus, unless $\mathrm P=\oplus\mathrm P$, the exponent $t$ must be unbounded over the single-cycle Pieri inputs.
\section{The Schubert evaluation map}\label{sec:compact}
Fix a balanced triple $(u,v;w)$ in $S_n$, with $n\ge2$. Recall that $c^w_{u,v}$ counts the flags common to general translates of $X^u$, $X^v$, and $X^{w_0w}$. A simultaneous change of coordinates preserves this count, so we may fix the first translate to be $P_u^{-1}X^u$, where the permutation matrix $P_\sigma$ acts on the standard basis $e_1,\ldots,e_n$ of $\mathbb C^n$ by $P_\sigma e_j=e_{\sigma(j)}$.

For $U_2,U_3\in U(n)$, set $g=U_2P_{w_0}$ and $h=U_3P_{w_0}$. We construct the \emph{Schubert evaluation map} $\evSchub\colon\Omega\to U(n)\times U(n)$, a smooth map from a product $\Omega$ of closed intervals and circles. We equip $U(n)$ with normalized Haar measure, the unique probability measure invariant under multiplication on either side by a fixed unitary matrix. On $U(n)\times U(n)$ we use the corresponding product measure. For almost every pair $(U_2,U_3)$, the points of $\evSchub^{-1}(U_2,U_3)$ are in bijection with the flags in $P_u^{-1}X^u\cap gX^v\cap hX^{w_0w}$. To prepare for the counting argument in Section~\ref{sec:witness-sets}, we express $\evSchub$ in real coordinates near the identity pair $(I,I)$ in the target. We bound the first and second derivatives of this real map so that, when we divide $\Omega$ into small cubes, we can control the error of the linear approximation on each cube.

Let $E_\bullet$ be the standard flag, with $E_j=\operatorname{span}(e_1,\ldots,e_j)$. A unitary matrix $V$ with columns $v_1,\ldots,v_n$ represents the flag $F_\bullet=VE_\bullet$, whose $j$th subspace is $F_j=\operatorname{span}(v_1,\ldots,v_j)$. Given a complete flag $0=F_0\subset F_1\subset\cdots\subset F_n=\mathbb C^n$, we obtain such a matrix by choosing $v_j$ to be any unit vector in the one-dimensional space $F_j\cap F_{j-1}^{\perp}$. Any two choices for $v_j$ differ by a complex scalar of absolute value one. Multiplying the columns of $V$ by these scalars amounts to multiplying $V$ on the right by a diagonal unitary matrix. Thus $V$ and $V'$ represent the same flag precisely when $V'=VD$ for some diagonal unitary matrix $D$.

\subsection{The incidence projection and its parametrization}
For $g=U_2P_{w_0}$ and $h=U_3P_{w_0}$, we have $gX^v=U_2(P_{w_0}X^v)=U_2X_{w_0v}$, and similarly $hX^{w_0w}=U_3X_w$. The incidence space for these translates is
\[
 \mathcal I=\bigl\{(U_2,U_3,F_\bullet)\in U(n)\times U(n)\times\Fl(n)
 \mid F_\bullet\in P_u^{-1}X^u\cap U_2X_{w_0v}\cap U_3X_w\bigr\}.
\]
Let $\pi_{1,2}\colon\mathcal I\to U(n)\times U(n)$ and $\pi_3\colon\mathcal I\to\Fl(n)$ be the projections onto the pair of unitary matrices and the flag, respectively. By definition of $\mathcal I$, for each pair $(U_2,U_3)$ the restriction of $\pi_3$ gives a bijection
\[
 \pi_3\big|_{\pi_{1,2}^{-1}(U_2,U_3)}\colon
 \pi_{1,2}^{-1}(U_2,U_3)\xrightarrow{\;\sim\;}
 P_u^{-1}X^u\cap U_2X_{w_0v}\cap U_3X_w.
\]
We first show that $\lvert\pi_{1,2}^{-1}(U_2,U_3)\rvert=c^w_{u,v}$ for Haar-almost every pair $(U_2,U_3)$. We will then parametrize the triples in $\mathcal I$ by points of a product $\Omega$ of closed intervals and circles, giving the following factorization of the Schubert evaluation map
\[
 \Omega\xrightarrow{\operatorname{par}}\mathcal I\xrightarrow{\pi_{1,2}}U(n)\times U(n).
\]

\begin{lemma}\label{lem:intersection-count}
For Haar-almost every pair $(U_2,U_3)\in U(n)\times U(n)$, the intersection $P_u^{-1}X^u\cap U_2X_{w_0v}\cap U_3X_w$ consists of exactly $c^w_{u,v}$ reduced points. For each flag $F_\bullet$ in this intersection, the flags $P_uF_\bullet$, $U_2^{-1}F_\bullet$, and $U_3^{-1}F_\bullet$ lie in $X^u_\circ$, $X_{w_0v}^\circ$, and $X_w^\circ$, respectively.
\end{lemma}
\begin{proof}
Fix $g_1\in\GL_n(\mathbb C)$, and let $\Delta$ be the diagonal embedding $F_\bullet\mapsto(F_\bullet,F_\bullet)$ of $\Fl(n)$ into $\Fl(n)\times\Fl(n)$. By Kleiman's transversality theorem~\cite[Theorem 2 and Corollary 4(ii)]{K74}, for a general pair $(g_2,g_3)\in\GL_n(\mathbb C)\times\GL_n(\mathbb C)$, the diagonal copy $\Delta(g_1X^u_\circ)$ meets $(g_2X^v_\circ)\times(g_3X^{w_0w}_\circ)$ transversely. Thus $g_1X^u_\circ$, $g_2X^v_\circ$, and $g_3X^{w_0w}_\circ$ meet transversely in $\Fl(n)$. Their expected intersection dimension is zero because the triple is balanced.

The boundary of a Schubert variety is the disjoint union of the open cells of its proper Schubert subvarieties. Choose one cell from each of $X^u$, $X^v$, and $X^{w_0w}$, with at least one chosen from the boundary. The three open cells have expected intersection dimension zero, so replacing one or more of them by boundary cells makes the expected intersection dimension negative. For each such choice, Kleiman's theorem therefore gives a nonempty Zariski-open set of pairs $(g_2,g_3)$ for which the chosen cells, translated by $g_1,g_2,g_3$, respectively, have empty intersection. Let $\mathcal O$ be the intersection of these sets with the nonempty Zariski-open set on which $g_1X^u_\circ$, $g_2X^v_\circ$, and $g_3X^{w_0w}_\circ$ meet transversely. There are only finitely many triples of cells, so $\mathcal O$ is Zariski-open and is nonempty by irreducibility of $\GL_n(\mathbb C)\times\GL_n(\mathbb C)$. For every $(g_2,g_3)\in\mathcal O$, every flag in $g_1X^u\cap g_2X^v\cap g_3X^{w_0w}$ thus lies in all three translated open cells, where the intersection is transverse. Each such flag is a reduced point and contributes one to the intersection number $\int_{\Fl(n)}\sigma_u\,\sigma_v\,\sigma_{w_0w}=c^w_{u,v}$.

Take $g_1=P_u^{-1}$. Since $U(n)\times U(n)$ is compact and Zariski-dense in the connected group $\GL_n(\mathbb C)\times\GL_n(\mathbb C)$, \cite[Proposition~5.12]{S12} implies that Haar-almost every unitary pair belongs to $\mathcal O$. Right multiplication by $P_{w_0}$ preserves Haar measure, so $(U_2P_{w_0},U_3P_{w_0})\in\mathcal O$ for Haar-almost every $(U_2,U_3)$. For each such pair, the corresponding fiber of $\pi_{1,2}$ has the asserted count.
\end{proof}

Write $P_u^{-1}X^u$ as $P_u^{-1}P_{w_0}X_{w_0u}$. A triple $(U_2,U_3,F_\bullet)$ belongs to $\mathcal I$ precisely when
\begin{equation}\label{eq:fiber-flags}
 P_{w_0}^{-1}P_uF_\bullet\in X_{w_0u},\qquad U_2^{-1}F_\bullet\in X_{w_0v},\qquad U_3^{-1}F_\bullet\in X_w.
\end{equation}
We now define $\operatorname{par}\colon\Omega\to\mathcal I$. Its domain is
\[
 \Omega=\bigl([0,1]\times(\mathbb R/\mathbb Z)\bigr)^{n(n-1)}\times(\mathbb R/\mathbb Z)^n\times(\mathbb R/\mathbb Z)^n.
\]
Since $\ell(w_0\sigma)=\binom n2-\ell(\sigma)$ and $\ell(u)+\ell(v)=\ell(w)$, we have $\ell(w_0u)+\ell(w_0v)+\ell(w)=n(n-1)$. We may therefore write a point of $\Omega$ as
\[
 \omega=\Bigl((r_{1,f},\theta_{1,f})_{f=1}^{\ell(w_0u)},\,(r_{2,f},\theta_{2,f})_{f=1}^{\ell(w_0v)},\,(r_{3,f},\theta_{3,f})_{f=1}^{\ell(w)},\,(\alpha_j)_{j=1}^{n},\,(\beta_j)_{j=1}^{n}\Bigr),
\]
where the three blocks of pairs correspond to the reduced words for $w_0u,w_0v,w$, respectively, and $f$ indexes the factors within each word. Each $r_{a,f}$ lies in $[0,1]$ and all angles lie in $\mathbb R/\mathbb Z$. The interior $\Omega^\circ$ consists of those $\omega\in\Omega$ for which every radius $r_{a,f}$ lies in $(0,1)$.

Given $\omega$, set $z_{a,f}=r_{a,f}e^{2\pi\mathrm i\theta_{a,f}}$. For $z$ in the closed unit disk and $1\le i<n$, let $\mathcal R_i(z)$ be the $n\times n$ unitary matrix obtained from $I_n$ by replacing the $2\times2$ identity block in rows and columns $i,i+1$ with
\begin{equation}\label{eq:sc-rotation}
 \frac1{1+|z|^2}
 \begin{pmatrix}1-|z|^2&-2\bar z\\2z&1-|z|^2\end{pmatrix}.
\end{equation}

Writing $s_i=(i,i+1)$, we fix reduced expressions for $w_0u$, $w_0v$, and $w$ and define the unitary matrices $V_1,V_2,V_3$ by
\begin{subequations}
\begin{equation}\label{eq:word-matrices}
\begin{aligned}
 w_0u &= \prod_{f=1}^{\ell(w_0u)} s_{i_f}, &\qquad V_1 &= \prod_{f=1}^{\ell(w_0u)} \mathcal R_{i_f}(z_{1,f}),\\
 w_0v &= \prod_{f=1}^{\ell(w_0v)} s_{j_f}, & V_2 &= \prod_{f=1}^{\ell(w_0v)} \mathcal R_{j_f}(z_{2,f}),\\
 w &= \prod_{f=1}^{\ell(w)} s_{k_f}, & V_3 &= \prod_{f=1}^{\ell(w)} \mathcal R_{k_f}(z_{3,f}).
\end{aligned}
\end{equation}
In both columns, the factors occur from left to right in increasing order of $f$. The empty products are the identity permutation and $I_n$, respectively. For $i=2,3$, a unitary matrix $U_i$ carries $V_iE_\bullet$ to $P_u^{-1}P_{w_0}V_1E_\bullet$ precisely when $U_iV_i=P_u^{-1}P_{w_0}V_1D_i$ for some diagonal unitary matrix $D_i$. Let $D_2,D_3$ be the diagonal matrices with $j$th entries $e^{2\pi\mathrm i\alpha_j}$ and $e^{2\pi\mathrm i\beta_j}$, respectively. We define
\begin{equation}\label{eq:compact-map}
 \operatorname{par}(\omega)\coloneqq
 \bigl(P_u^{-1}P_{w_0}V_1D_2V_2^*,\;
       P_u^{-1}P_{w_0}V_1D_3V_3^*,\;
       P_u^{-1}P_{w_0}V_1E_\bullet\bigr),
\end{equation}
\end{subequations}
where $V_i^*$ denotes the conjugate transpose of $V_i$.

To show that this triple belongs to $\mathcal I$, we first determine which flags are represented by a product of rotations along a fixed reduced expression.

\begin{lemma}\label{lem:word-coordinates}
Fix a reduced expression $\sigma=s_{i_1}\cdots s_{i_k}$. A flag $G_\bullet$ lies in $X_\sigma$ if and only if there exist pairs $(r_f,\theta_f)\in[0,1]\times(\mathbb R/\mathbb Z)$, $1\le f\le k$, such that
\begin{equation}\label{eq:flag-rotation-product}
 G_\bullet=\mathcal R_{i_1}(z_1)\cdots\mathcal R_{i_k}(z_k)E_\bullet,
 \qquad z_f=r_fe^{2\pi\mathrm i\theta_f}.
\end{equation}
If $r_f>0$ for every $f$, then $G_\bullet\in X_\sigma^\circ$. For each $G_\bullet\in X_\sigma$, equation~\eqref{eq:flag-rotation-product} has at most one solution $\bigl((r_f,\theta_f)\bigr)_{f=1}^k\in\bigl((0,1)\times(\mathbb R/\mathbb Z)\bigr)^k$.
\end{lemma}
\begin{proof}
The Bott--Samelson construction for this reduced expression starts with $E_\bullet$ and proceeds in the order $s_{i_1},\ldots,s_{i_k}$. At step $f$, let $a=i_f$ and let $F_\bullet$ be the current flag. One replaces $F_a$ by any $a$-plane between $F_{a-1}$ and $F_{a+1}$, leaving all other subspaces fixed. The flags obtainable after $k$ steps are precisely the points of $X_\sigma$~\cite[Chapter~18, Section~2, Lemma~2.1 and Proposition~2.8]{AF24}. To see that $\mathcal R_a(z)$ realizes every choice at step $f$, choose a unitary matrix $V$ representing the current flag $F_\bullet=VE_\bullet$, and let $v_1,\ldots,v_n$ be its columns. Each possible replacement for $F_a$ is obtained by adjoining to $F_{a-1}$ a line in $\operatorname{span}(v_a,v_{a+1})$. By \eqref{eq:sc-rotation}, right multiplication of $V$ by $\mathcal R_a(z)$ selects the line spanned by $(1-|z|^2)v_a+2zv_{a+1}$. As $z$ varies over $|z|<1$, the ratio $2z/(1-|z|^2)$ ranges over $\mathbb C$, and $|z|=1$ gives the remaining line $\mathbb C v_{a+1}$. Applying this at each of the $k$ steps, we see that the products $\mathcal R_{i_1}(z_1)\cdots\mathcal R_{i_k}(z_k)$ represent precisely the flags in $X_\sigma$.

For the remaining two assertions, we induct on $k$. For the empty word, the empty tuple represents the standard flag $E_\bullet\in X_{\mathrm{id}}^\circ$.
For $k>0$, let $\tau=s_{i_1}\cdots s_{i_{k-1}}$ and let $s_j$ be the last factor, so that $\sigma=\tau s_j$.
Then $\ell(\sigma)=\ell(\tau)+1$ and $\tau(j)<\tau(j+1)$.

Suppose $r_f>0$ for every $1\le f\le k$. Set $V=\mathcal R_{i_1}(z_1)\cdots\mathcal R_{i_{k-1}}(z_{k-1})$, where $z_f=r_fe^{2\pi\mathrm i\theta_f}$.
By induction, $F_\bullet=VE_\bullet$ lies in $X_\tau^\circ$, so $V\in BP_\tau B$, where $B$ is the group of invertible upper triangular matrices.
The matrix $\mathcal R_j(z_k)$ is the identity outside its $2\times2$ block, whose lower-left entry is $2z_k/(1+|z_k|^2)\ne0$.
Hence $\mathcal R_j(z_k)\in BP_{s_j}B$. Applying Springer's multiplication rule \cite[Lemma~8.3.7]{S98} to $\tau^{-1}$ and taking inverses gives
\[
 V\mathcal R_j(z_k)\in (BP_\tau B)(BP_{s_j}B)=BP_\sigma B.
\]
Thus $V\mathcal R_j(z_k)E_\bullet$ lies in $X_\sigma^\circ$.

For injectivity, suppose $0<r_f<1$ for every $1\le f\le k$.
Given the flag $G_\bullet=V\mathcal R_j(z_k)E_\bullet$, we first recover $F_\bullet=VE_\bullet$.
The two flags agree at every step except possibly the $j$-th, so only $F_j$ remains to be determined.
Since $F_\bullet$ lies in $X_\tau^\circ$ and $\tau(j)<\tau(j+1)$, the rank conditions give $F_{j+1}\cap E_{\tau(j)}=F_j\cap E_{\tau(j)}$.
This intersection has dimension one more than $F_{j-1}\cap E_{\tau(j)}$, so adjoining it to $F_{j-1}$ recovers $F_j$. In terms of the given flag, this reads
\[
 F_j=G_{j-1}+\bigl(G_{j+1}\cap E_{\tau(j)}\bigr).
\]
Thus $G_\bullet$ determines $F_\bullet$. By induction, $F_\bullet$ determines the first $k-1$ radius--angle pairs and hence $V$.

Let $v_j,v_{j+1}$ be columns $j$ and $j+1$ of $V$. By \eqref{eq:sc-rotation}, column $j$ of $V\mathcal R_j(z_k)$ is
\[
 \frac{1-r_k^2}{1+r_k^2}\,v_j
 +\frac{2r_ke^{2\pi\mathrm i\theta_k}}{1+r_k^2}\,v_{j+1}.
\]
Since $r_k<1$, the coefficient of $v_j$ is nonzero. The images of $v_j,v_{j+1}$ form a basis of $G_{j+1}/G_{j-1}$.
In this basis, the line $G_j/G_{j-1}$ has homogeneous coordinates $[1:\lambda]$, where $\lambda=\frac{2r_k}{1-r_k^2}e^{2\pi\mathrm i\theta_k}$.
Thus $G_j$ and $V$ determine $\lambda$. Its modulus determines $r_k$, since $2r/(1-r^2)$ is strictly increasing on $(0,1)$, and its argument determines $\theta_k$ modulo one.
This determines the final radius--angle pair and proves injectivity.
\end{proof}

\begin{lemma}\label{lem:incidence-par}
The map $\operatorname{par}\colon\Omega\to\mathcal I$ is surjective. Its restriction $\operatorname{par}|_{\Omega^\circ}\colon\Omega^\circ\to\mathcal I$ is injective.
\end{lemma}
\begin{proof}
Fix $\omega\in\Omega$ and write $\operatorname{par}(\omega)=(U_2,U_3,F_\bullet)$. By Lemma~\ref{lem:word-coordinates}, the matrices in \eqref{eq:word-matrices} satisfy
\[
 V_1E_\bullet\in X_{w_0u},\qquad V_2E_\bullet\in X_{w_0v},\qquad V_3E_\bullet\in X_w.
\]
The first inclusion gives $F_\bullet=P_u^{-1}P_{w_0}V_1E_\bullet\in P_u^{-1}X^u$. For $i=2,3$, the matrix $U_i$ is unitary, and $U_iV_iE_\bullet=F_\bullet$ because $D_i$ fixes the standard flag. Thus $F_\bullet$ also lies in $U_2X_{w_0v}\cap U_3X_w$, so $\operatorname{par}(\omega)\in\mathcal I$.

Conversely, suppose $(U_2,U_3,F_\bullet)\in\mathcal I$. By \eqref{eq:fiber-flags} and Lemma~\ref{lem:word-coordinates}, we may choose the three blocks of radius--angle pairs so that
\[
 V_1E_\bullet=P_{w_0}^{-1}P_uF_\bullet,\qquad
 V_2E_\bullet=U_2^{-1}F_\bullet,\qquad
 V_3E_\bullet=U_3^{-1}F_\bullet.
\]
For $i=2,3$, the unitary matrices $U_iV_i$ and $P_u^{-1}P_{w_0}V_1$ now represent the same flag $F_\bullet$. Hence there is a unique diagonal unitary matrix $D_i$ such that $U_iV_i=P_u^{-1}P_{w_0}V_1D_i$. The diagonal entries of $D_2,D_3$ determine the two remaining lists of angles in $\mathbb R/\mathbb Z$. With these choices, $\operatorname{par}(\omega)=(U_2,U_3,F_\bullet)$.

Finally, suppose $\omega,\omega'\in\Omega^\circ$ satisfy $\operatorname{par}(\omega)=\operatorname{par}(\omega')=(U_2,U_3,F_\bullet)$. The triple determines the three flags in the last display. Applying Lemma~\ref{lem:word-coordinates} to each flag shows that the corresponding radius--angle blocks of $\omega$ and $\omega'$ agree, so both points give the same matrices $V_1,V_2,V_3$. The equations $U_iV_i=P_u^{-1}P_{w_0}V_1D_i$ then determine $D_2,D_3$ and the remaining angles. Thus $\omega=\omega'$.
\end{proof}

Define the Schubert evaluation map by $\evSchub\coloneqq\pi_{1,2}\circ\operatorname{par}$. By \eqref{eq:compact-map},
\[
 \evSchub(\omega)=\bigl(P_u^{-1}P_{w_0}V_1D_2V_2^*,\;
                         P_u^{-1}P_{w_0}V_1D_3V_3^*\bigr).
\]
Let $\partial\Omega=\Omega\setminus\Omega^\circ$. To transfer the count from the fibers of $\pi_{1,2}$ to those of $\evSchub$, we show that Haar-almost every pair $(U_2,U_3)$ lies outside $\evSchub(\partial\Omega)$.

\begin{lemma}\label{lem:compact}
The Schubert evaluation map $\evSchub\colon\Omega\to U(n)\times U(n)$ is smooth up to the boundary of $\Omega$. For Haar-almost every pair $(U_2,U_3)\in U(n)\times U(n)$, the fiber $\evSchub^{-1}(U_2,U_3)$ consists of exactly $c^w_{u,v}$ points. At each point of this fiber, every radius $r_{a,f}$ satisfies $0<r_{a,f}<1$, and the differential of $\evSchub$ is an isomorphism.
\end{lemma}
\begin{proof}
In \eqref{eq:sc-rotation}, the entries of each rotation matrix are smooth in the radius and angle for all real values of the radius, since $1+r^2$ never vanishes. Thus the first two entries in \eqref{eq:compact-map} give a smooth map $\evSchub$ up to the boundary of $\Omega$.

The boundary $\partial\Omega$ is the union of the finitely many faces obtained by fixing one radius $r_{a,f}$ at $0$ or $1$. Each face has dimension $2n^2-1$, so its image under $\evSchub$ has Haar measure zero. Hence $\evSchub(\partial\Omega)$ has Haar measure zero. For any pair $(U_2,U_3)$ outside this image, the fiber $\evSchub^{-1}(U_2,U_3)$ lies in $\Omega^\circ$. Since $\evSchub=\pi_{1,2}\circ\operatorname{par}$, surjectivity of $\operatorname{par}$ gives a representative in this fiber for every point of $\pi_{1,2}^{-1}(U_2,U_3)$. By Lemma~\ref{lem:incidence-par}, $\operatorname{par}$ is injective on $\Omega^\circ$, so each representative is unique. Thus $\operatorname{par}$ gives a bijection between the two fibers, and Lemma~\ref{lem:intersection-count} gives their common cardinality $c^w_{u,v}$ for Haar-almost every pair.

Finally, by Sard's theorem~\cite[Theorem~6.10]{L13}, the critical values of $\evSchub|_{\Omega^\circ}$ have Haar measure zero. For a pair outside both this set and $\evSchub(\partial\Omega)$, the differential is surjective at every point of its fiber. Since the source and target both have real dimension $2n^2$, the differential is an isomorphism there.
\end{proof}

\subsection{Real coordinates near the identity pair}\label{sec:target-chart}
Lemma~\ref{lem:compact} counts the preimages of a pair $(U_2,U_3)$ under the Schubert evaluation map. In Section~\ref{sec:witness-sets} we will subdivide $\Omega$ into small cubes and use real coordinates to approximate the evaluation map on each cube. We therefore use the Hermitian imaginary parts of $U_2$ and $U_3$ as real coordinates for pairs of unitary matrices near $(I,I)$. We will specify a cube of coordinate values and give an inequality that selects, for each point of the cube, precisely the unitary pair near $(I,I)$ with those coordinates.

A complex matrix $Y$ is \emph{Hermitian} if $Y=Y^*$, where $Y^*$ is its conjugate transpose. Let $\operatorname{Herm}(n)$ be the real vector space of $n\times n$ Hermitian matrices. We identify it with $\mathbb R^{n^2}$ by listing the diagonal entries, followed by the real and imaginary parts of each entry below the diagonal in row order. Define
\[
 \operatorname{Im}_{\mathrm{herm}}\colon U(n)\longrightarrow\operatorname{Herm}(n),
 \qquad U\longmapsto\frac{U-U^*}{2\mathrm i}.
\]
Let $d=2n^2$ be the common real dimension of $\Omega$ and $U(n)\times U(n)$. Write $\|\cdot\|_F$ for the Frobenius norm. On pairs of matrices in $M_n(\mathbb C)$ we use the product Frobenius norm $\|(A_2,A_3)\|_{F,\times}=(\|A_2\|_F^2+\|A_3\|_F^2)^{1/2}$. For $\omega\in\Omega$, write $\evSchub(\omega)=(U_2,U_3)$. Using the identification $\operatorname{Herm}(n)\times\operatorname{Herm}(n)\cong\mathbb R^d$, define
\begin{equation}\label{eq:target-map}
\begin{aligned}
 \evIm &\coloneqq
 \bigl(\operatorname{Im}_{\mathrm{herm}}\times\operatorname{Im}_{\mathrm{herm}}\bigr)
 \circ\evSchub\colon\Omega\longrightarrow\mathbb R^d,\\
 \distIdSq &\colon\Omega\longrightarrow[0,\infty),\qquad
 \distIdSq(\omega)=\bigl\|(U_2-I,U_3-I)\bigr\|_{F,\times}^{\,2}.
\end{aligned}
\end{equation}
The map $\evIm$ is smooth on all of $\Omega$, and $\distIdSq(\omega)$ is the squared distance of the pair $(U_2,U_3)$ from $(I,I)$ in the product Frobenius norm.

For a linear map $L\colon V\to W$, write $\|L\|_{\alpha\to\beta}=\sup_{\|h\|_\alpha=1}\|Lh\|_\beta$, where $\|\cdot\|_\alpha$ is the norm on $V$ and $\|\cdot\|_\beta$ is the norm on $W$. For a bilinear map $H$, the notation $\|H\|_{(\alpha,\gamma)\to\beta}$ uses the supremum over two independently chosen unit vectors in the indicated input norms. For a real or complex vector $t$, we write $\|t\|_2=(\sum_j|t_j|^2)^{1/2}$ for its Euclidean norm. For a scalar this is the absolute value.

Write $\evSchub(\omega)=(U_2,U_3)$ and $\evIm(\omega)=(Y_2,Y_3)$. We show how to recover $U_2$ from $Y_2$ when the Hermitian real part of $U_2$ is positive definite, as it is near $I$. The map $\operatorname{Im}_{\mathrm{herm}}$ is not injective on all of $U(n)$, since $I$ and $-I$ both map to zero. Let $S_2=(U_2+U_2^*)/2$, so that $U_2=S_2+\mathrm iY_2$. Unitarity gives $S_2Y_2=Y_2S_2$ and $S_2^2=I-Y_2^2$. When $S_2$ is positive definite, it is the unique positive definite square root of $I-Y_2^2$, and hence $U_2=\sqrt{I-Y_2^2}+\mathrm iY_2$. The same formula recovers $U_3$ from $Y_3$ when its Hermitian real part is positive definite. Conversely, let $Y$ be a Hermitian matrix with $\|Y\|_{2\to2}<1$, where we take the operator norm of $Y\colon(\mathbb C^n,\|\cdot\|_2)\to(\mathbb C^n,\|\cdot\|_2)$. Then $\sqrt{I-Y^2}+\mathrm iY$ is unitary and has positive definite Hermitian real part. On the unitary matrices with positive definite Hermitian real part, $\operatorname{Im}_{\mathrm{herm}}$ therefore has smooth inverse
\begin{equation}\label{eq:hermitian-inverse}
 Y\longmapsto\sqrt{I-Y^2}+\mathrm iY,\qquad
 Y\in\operatorname{Herm}(n),\quad \|Y\|_{2\to2}<1.
\end{equation}

Let
\begin{equation}\label{eq:target-box}
 B=2^{-\lceil\log_2(100n)\rceil}(-1,1)^d.
\end{equation}
For $t\in\mathbb R^d$, write $\dist_B(t)=\inf_{b\in B}\|t-b\|_2$ for its Euclidean distance from $B$. Section~\ref{sec:witness-sets} uses approximations to $\evIm(\omega)$, so we need the following estimate on a neighborhood of $B$.

\begin{lemma}\label{lem:branch-alternatives}
Suppose $\omega\in\Omega$ satisfies $\dist_B(\evIm(\omega))\le 1/100$. If both unitary matrices in $\evSchub(\omega)$ have positive definite Hermitian real part, then $\distIdSq(\omega)<1/200$. Otherwise, $\distIdSq(\omega)>39/10$.
\end{lemma}
\begin{proof}
For any $t\in\mathbb R^d$ with $\dist_B(t)\le 1/100$, let $Y_2,Y_3$ be the Hermitian matrices specified by its first and last $n^2$ coordinates, respectively. We have
\begin{equation}\label{eq:hermitian-pair-bound}
 \bigl(\|Y_2\|_F^2+\|Y_3\|_F^2\bigr)^{1/2}
 \le\sqrt{2}\,\|t\|_2
 \le\sqrt{2}\left(\frac{\sqrt d}{100n}+\frac1{100}\right)<1/20,
\end{equation}
where the first inequality follows because the squared modulus of each entry below the diagonal contributes once to $\|t\|_2^2$ and twice to $\|Y_2\|_F^2+\|Y_3\|_F^2$, while each diagonal entry contributes its square once to both. The second inequality follows from the triangle inequality, since \eqref{eq:target-box} gives $\|b\|_2\le\sqrt d/(100n)$ for every $b\in B$. The last inequality uses $d=2n^2$. In particular, \eqref{eq:hermitian-pair-bound} gives $\|Y_i\|_F<1/20$ for $i=2,3$. For a Hermitian matrix $Y$ with eigenvalues $\lambda_1,\ldots,\lambda_n$, counted with multiplicity, the spectral theorem gives
\[
 \|Y\|_{2\to2}=\max_j|\lambda_j|
 \le\Bigl(\sum_j|\lambda_j|^2\Bigr)^{1/2}=\|Y\|_F.
\]
Thus every eigenvalue of $Y_2$ or $Y_3$ has absolute value less than $1/20$.

Now take $t=\evIm(\omega)$ and write $\evSchub(\omega)=(U_2,U_3)$. For $i=2,3$, write $U_i=S_i+\mathrm iY_i$, where $S_i=(U_i+U_i^*)/2$. Expanding $U_i^*U_i=U_iU_i^*=I$ gives $S_iY_i=Y_iS_i$ and $S_i^2+Y_i^2=I$. Thus $S_i$ and $Y_i$ have a common orthonormal eigenbasis. On a common eigenvector, let $s$ be the eigenvalue of $S_i$ and $\lambda$ the eigenvalue of $Y_i$. Then $s^2=1-\lambda^2>0$, since $|\lambda|<1/20$ by \eqref{eq:hermitian-pair-bound}. The contribution of this eigenvector to $\distIdSq(\omega)$ is
\begin{equation}\label{eq:eigenvector-contribution}
 \lvert s+\mathrm i\lambda-1\rvert^2=(s-1)^2+\lambda^2=2(1-s).
\end{equation}

If $S_2$ and $S_3$ are both positive definite, then $s=\sqrt{1-\lambda^2}$ on every common eigenvector of $S_i$ and $Y_i$, and
\[
 \distIdSq(\omega)=\sum_\lambda 2\bigl(1-\sqrt{1-\lambda^2}\bigr)
 \le 2\sum_\lambda\lambda^2
 =2\bigl(\|Y_2\|_F^2+\|Y_3\|_F^2\bigr)<1/200,
\]
where the first equality follows by summing \eqref{eq:eigenvector-contribution} over the eigenvalues of $Y_2$ and $Y_3$, counted with multiplicity. The first inequality uses $1-\sqrt{1-\lambda^2}\le\lambda^2$, and the final bound follows from \eqref{eq:hermitian-pair-bound}.

Otherwise, one of $S_2,S_3$ has a nonpositive eigenvalue $s$. Since $s^2=1-\lambda^2>0$, we have $s=-\sqrt{1-\lambda^2}$. By \eqref{eq:eigenvector-contribution}, this eigenvector alone contributes $2(1+\sqrt{1-\lambda^2})>39/10$, since $|\lambda|<1/20$. Thus $\distIdSq(\omega)>39/10$.
\end{proof}

\begin{corollary}\label{cor:real-fiber-count}
For Lebesgue-almost every $t\in B$, the fiber $\evIm^{-1}(t)$ contains exactly $c^w_{u,v}$ points $\omega$ satisfying $\distIdSq(\omega)<1/2$.
\end{corollary}
\begin{proof}
Fix $t\in B$ and let $Y_2,Y_3$ be the Hermitian matrices specified by its first and last $n^2$ coordinates, respectively. Since $\dist_B(t)=0$, \eqref{eq:hermitian-pair-bound} gives $\|Y_i\|_{2\to2}<1/20$ for $i=2,3$. By the inverse formula~\eqref{eq:hermitian-inverse}, $U_i=\sqrt{I-Y_i^2}+\mathrm iY_i$ is the unique unitary matrix with $\operatorname{Im}_{\mathrm{herm}}(U_i)=Y_i$ and positive definite Hermitian real part. By Lemma~\ref{lem:branch-alternatives}, a point $\omega\in\evIm^{-1}(t)$ satisfies $\distIdSq(\omega)<1/2$ precisely when both matrices in $\evSchub(\omega)$ have positive definite Hermitian real part. The definition of $\evIm$ in \eqref{eq:target-map} therefore gives
\[
 \bigl\{\omega\in\evIm^{-1}(t):\distIdSq(\omega)<1/2\bigr\}
 =\evSchub^{-1}(U_2,U_3).
\]

By Lemma~\ref{lem:compact}, the fiber on the right has exactly $c^w_{u,v}$ points for Haar-almost every pair $(U_2,U_3)\in U(n)\times U(n)$. The map $t\mapsto(U_2,U_3)$ is a diffeomorphism from $B$ onto an open subset of $U(n)\times U(n)$. In these coordinates Haar measure has a smooth positive density with respect to Lebesgue measure, so the same count holds for Lebesgue-almost every $t\in B$.
\end{proof}

\subsection{Approximating the evaluation map and bounding the Schubert coefficient}
For Lebesgue-almost every $t\in B$, Corollary~\ref{cor:real-fiber-count} counts the points $\omega\in\evIm^{-1}(t)$ satisfying $\distIdSq(\omega)<1/2$. In Section~\ref{sec:witness-sets} we will subdivide $\Omega$ into cubes and approximate $\evIm$ on each cube by its affine approximation at the center. We first bound the derivatives that control the error of this approximation and the variation of $\distIdSq$ across a cube. On cubes where the approximation does not certify uniqueness, the upper count must allow for as many as $c^w_{u,v}$ points. We therefore also give an upper bound for $c^w_{u,v}$ that depends only on $n$.

For a map defined on $\Omega$, we write $D$ and $D^2$ for its first and second derivatives with respect to the radius and angle coordinates. We differentiate with respect to each angle using a real representative of that angle. The derivatives are independent of the representative because the formulas are periodic with period one. Although each radius $r_{a,f}$ lies in $[0,1]$, the rotation matrix in \eqref{eq:sc-rotation} is smooth in $r_{a,f}$ on all of $\mathbb R$, since its denominator is $1+r_{a,f}^2$.

At each $\omega\in\Omega$, we take the operator norms of the linear maps
\[
\begin{aligned}
 D\evSchub(\omega)&\colon(\mathbb R^d,\|\cdot\|_2)
 \longrightarrow(M_n(\mathbb C)\times M_n(\mathbb C),\|\cdot\|_{F,\times}),\\
 D\evIm(\omega)&\colon(\mathbb R^d,\|\cdot\|_2)
 \longrightarrow(\mathbb R^d,\|\cdot\|_2),\\
 D\distIdSq(\omega)&\colon(\mathbb R^d,\|\cdot\|_2)
 \longrightarrow(\mathbb R,|\cdot|).
\end{aligned}
\]
For $\evSchub$, we differentiate the entries of both matrices. For each second derivative, we use the same target norm and take the supremum over two independently chosen Euclidean unit vectors in $\mathbb R^d$.

\begin{lemma}\label{lem:bounds}
For every $\omega\in\Omega$, the six operator norms
\[
 \begin{array}{ccc}
 \bigl\|D\evSchub(\omega)\bigr\|_{2\to(F,\times)} &
 \bigl\|D\evIm(\omega)\bigr\|_{2\to2} &
 \bigl\|D\distIdSq(\omega)\bigr\|_{2\to2} \\[4pt]
 \bigl\|D^2\evSchub(\omega)\bigr\|_{(2,2)\to(F,\times)} &
 \bigl\|D^2\evIm(\omega)\bigr\|_{(2,2)\to2} &
 \bigl\|D^2\distIdSq(\omega)\bigr\|_{(2,2)\to2}
 \end{array}
\]
are each at most $K_0=10^6d^2$.
\end{lemma}
\begin{proof}
Write $\evSchub(\omega)=(U_2,U_3)$. By \eqref{eq:compact-map}, $U_i=P_u^{-1}P_{w_0}V_1D_iV_i^*$ for $i=2,3$. In each of these two products, a given radius or angle occurs in at most one factor when $V_1$ and $V_i^*$ are written as products of rotations. Thus a partial derivative with respect to that coordinate either vanishes or differentiates just that factor.

In the rotation matrix \eqref{eq:sc-rotation}, the two functions of the radius are $(1-r^2)/(1+r^2)$ and $2r/(1+r^2)$. On $[0,1]$, both have absolute value at most $1$, and direct differentiation bounds their first and second derivatives in absolute value by $4$ and $16$, respectively. The angle occurs only in the two off-diagonal entries, where differentiating $e^{\pm2\pi\mathrm i\theta}$ introduces a factor of $\pm2\pi\mathrm i$. Taking the Frobenius norm of the differentiated $2\times2$ block therefore gives a bound of $20$ for each first partial derivative and $100$ for each second partial derivative, including the mixed radius--angle derivative. The same bounds hold for $D_2,D_3$, since each of their angles occurs in a single diagonal entry.

Multiplication on either side by a unitary matrix preserves the Frobenius norm. Hence each first partial derivative of $U_i$ has Frobenius norm at most $20$. For a second partial derivative, differentiating the same factor twice gives a bound of $100$. Differentiating two distinct factors gives a bound of $20^2=400$ by submultiplicativity of the Frobenius norm.

Taking the Hermitian imaginary part gives $\|(A-A^*)/(2\mathrm i)\|_F\le\|A\|_F$, and the Euclidean norm of the coordinate vector of a Hermitian matrix is at most its Frobenius norm. By \eqref{eq:target-map}, applying these two real-linear operations to each component of a derivative of $\evSchub$ gives the corresponding derivative of $\evIm$. Write $\partial_p$ for differentiation in the $p$-th coordinate of $\Omega$. For any $1\le p,q\le d$, including $p=q$, we have
\[
\begin{aligned}
 \bigl\|\partial_p\evIm(\omega)\bigr\|_2
 &\le \bigl\|\partial_p\evSchub(\omega)\bigr\|_{F,\times}\le 20\sqrt 2,\\
 \bigl\|\partial_p\partial_q\evIm(\omega)\bigr\|_2
 &\le \bigl\|\partial_p\partial_q\evSchub(\omega)\bigr\|_{F,\times}\le 400\sqrt 2,
\end{aligned}
\]
where the last inequality in each line uses the product Frobenius norm for the pair $(U_2,U_3)$.

For $\distIdSq$, unitarity gives $\|U_i-I\|_F^2=2n-2\operatorname{Re}\operatorname{tr}(U_i)$, so $\distIdSq(\omega)=4n-2\operatorname{Re}\operatorname{tr}(U_2+U_3)$. Since $\lvert\operatorname{tr}(A)\rvert\le\sqrt n\,\|A\|_F$, we have
\[
\begin{aligned}
 \bigl|\partial_p\distIdSq(\omega)\bigr|
 &\le 2\sqrt n\,(20+20)=80\sqrt n,\\
 \bigl|\partial_p\partial_q\distIdSq(\omega)\bigr|
 &\le 2\sqrt n\,(400+400)=1600\sqrt n.
\end{aligned}
\]

It remains to pass from coordinate partial derivatives to the operator norms in the statement. Fix $\omega\in\Omega$ and Euclidean unit vectors $h,k\in\mathbb R^d$. For each of the three maps, linearity expresses the first derivative at $\omega$ in direction $h$ as a sum of the first coordinate partial derivatives with coefficients $h_p$. Each of these partial derivatives has norm at most $80\sqrt n$. Since $\sum_{p=1}^d|h_p|\le\sqrt d$ by Cauchy--Schwarz, the triangle inequality bounds the norm of the first derivative in direction $h$ by $80\sqrt{nd}$. Similarly, bilinearity expresses the second derivative at $\omega$ evaluated on $(h,k)$ as a sum of the second coordinate partial derivatives with coefficients $h_pk_q$. These coefficients satisfy
\[
 \sum_{p,q=1}^{d}|h_pk_q|
 =\left(\sum_{p=1}^{d}|h_p|\right)
  \left(\sum_{q=1}^{d}|k_q|\right)
 \le\sqrt d\,\sqrt d=d.
\]
Each second partial derivative has norm at most $1600\sqrt n$, so the triangle inequality bounds the norm of the second derivative on $(h,k)$ by $1600d\sqrt n$. Taking the suprema over unit directions gives operator-norm bounds of $80\sqrt{nd}$ and $1600d\sqrt n$ for the first and second derivatives, respectively. Since $d=2n^2$, both are at most $K_0=10^6d^2$.
\end{proof}

In Section~\ref{sec:witness-sets} we subdivide $\Omega$ into cubes in the radius and angle coordinates. To bound the change in each output coordinate when each input coordinate changes by at most a prescribed amount, we use the maximum norm $\|z\|_\infty=\max_i|z_i|$ on $\mathbb R^d$. The corresponding operator norm of a matrix $A$ is $\|A\|_{\infty\to\infty}=\max_i\sum_j|A_{ij}|$.

\begin{corollary}\label{cor:max-norm-bounds}
Let $\omega,\omega'\in\Omega$, and choose real representatives for their angle coordinates when forming $\omega-\omega'$. Then
\[
\begin{aligned}
 \|D\evIm(\omega)\|_{\infty\to\infty}
 &\le dK_0,\\
 \|D\evIm(\omega)-D\evIm(\omega')\|_{\infty\to\infty}
 &\le dK_0\|\omega-\omega'\|_\infty,\\
 |\distIdSq(\omega)-\distIdSq(\omega')|
 &\le dK_0\|\omega-\omega'\|_\infty.
\end{aligned}
\]
\end{corollary}
\begin{proof}
Since $\|z\|_\infty\le\|z\|_2\le\sqrt d\,\|z\|_\infty$, every $d\times d$ matrix $A$ satisfies $\|A\|_{\infty\to\infty}\le\sqrt d\,\|A\|_{2\to2}$. Applying this to $D\evIm(\omega)$ gives the first inequality by Lemma~\ref{lem:bounds}.

For the second inequality, integrate $D^2\evIm$ along the straight segment between the chosen representatives. Lemma~\ref{lem:bounds} gives
\[
 \|D\evIm(\omega)-D\evIm(\omega')\|_{2\to2}\le K_0\|\omega-\omega'\|_2.
\]
Passing to the maximum norm for the matrix and for the displacement costs a factor of at most $\sqrt d$ each, giving $dK_0\|\omega-\omega'\|_\infty$. Finally, integrating $D\distIdSq$ along the same segment bounds the change in $\distIdSq$ by $K_0\|\omega-\omega'\|_2\le\sqrt d\,K_0\|\omega-\omega'\|_\infty$.
\end{proof}

A rational number is \emph{dyadic} if it has the form $m/2^b$ for $m\in\mathbb Z$ and $b\in\mathbb Z_{\ge 0}$. A point $\omega\in\Omega$ is \emph{dyadic} if every radius and the representative in $[0,1)$ of every angle are dyadic. We write these coordinates in finite binary expansions.

\begin{lemma}\label{lem:dyadic-evaluation}
Given the reduced expressions in \eqref{eq:word-matrices}, a dyadic point $\omega\in\Omega$, and an integer $a\ge 0$, one can approximate the values and first two derivatives of $\evSchub$, $\evIm$, and $\distIdSq$ at $\omega$ by rationals with error at most $2^{-a}$ in the respective norms, with derivatives measured as in Lemma~\ref{lem:bounds}. The running time is polynomial in $n$, $a$, and the bit length of the coordinates of $\omega$.
\end{lemma}
\begin{proof}
Fix a dyadic point $\omega\in\Omega$. The two functions of $r$ in \eqref{eq:sc-rotation} are $r\mapsto (1-r^2)/(1+r^2)$ and $r\mapsto 2r/(1+r^2)$. Since each radius $r_{a,f}$ of $\omega$ is rational, we can evaluate both functions and their first two derivatives exactly at $r=r_{a,f}$ by rational arithmetic. For each angle of $\omega$, let $\theta\in[0,1)$ be its dyadic representative. We can approximate $e^{\pm 2\pi\mathrm i\theta}$ and its first two derivatives with respect to $\theta$ to $b$ bits in polynomial time by evaluating sine and cosine at $2\pi\theta$~\cite[Section~4.9.1]{BZ10}.

As in the proof of Lemma~\ref{lem:bounds}, each $U_i$ and each of its nonzero first and second coordinate partial derivatives is a product of $m\le d$ matrices $A_j$ satisfying $\|A_j\|_{2\to2}\le100$. If each factor $A_j$ is approximated by a dyadic matrix $\widetilde A_j$ with $\|\widetilde A_j-A_j\|_{2\to2}\le\varepsilon\le1$, then $\|\widetilde A_j\|_{2\to2}\le 101$. Replacing one factor at a time gives
\[
 \bigl\|\widetilde A_1\cdots\widetilde A_m-A_1\cdots A_m\bigr\|_{2\to2}
 \le m\,101^{m-1}\varepsilon.
\]
An error of $2^{-b}$ in the real and imaginary parts of each entry gives $\varepsilon\le 2n\,2^{-b}$. Taking Hermitian imaginary parts and real traces gives the approximations for $\evIm$ and $\distIdSq$. These operations and the passage from coordinate partial derivatives to the norms of Lemma~\ref{lem:bounds} amplify the absolute error by at most a factor polynomial in $n$, so they require only $O(\log n)$ additional bits of precision. Since $d=2n^2$, taking $b=a+O(d)$ therefore gives error at most $2^{-a}$ in each required norm. There are polynomially many products to compute, and their dyadic factors can be multiplied exactly in polynomial time.
\end{proof}

We can now compute the affine approximation to $\evIm$ on each cube and bound its error. When this approximation does not certify that the cube contains at most one preimage of $t$, the upper count in Section~\ref{sec:witness-sets} must allow for all $c^w_{u,v}$ points counted by Corollary~\ref{cor:real-fiber-count} to lie in that cube. To bound this number in terms of $n$ alone, we apply Monk's rule~\eqref{eq:monk-rule}.

\begin{lemma}\label{lem:cap}
For every balanced triple $(u,v;w)$ in $S_n$, we have
\begin{equation}\label{eq:coefficient-cap}
 c^w_{u,v}\le d^d,
\end{equation}
where $d=2n^2$. The integer $d^d$ has $O(d\log d)$ bits and is computable in time polynomial in $n$.
\end{lemma}
\begin{proof}
Fix a reduced expression $u=s_{i_1}\cdots s_{i_k}$, and expand $\sigma_{s_{i_1}}\cdots\sigma_{s_{i_k}}$ in the Schubert basis as
\[
 \sigma_{s_{i_1}}\cdots\sigma_{s_{i_k}}
 =\sum_{x\in S_n} a_x\,\sigma_x.
\]
We claim that $a_u\ge 1$. Apply \eqref{eq:monk-rule} successively, starting at the identity. At step $j$, let $x=s_{i_1}\cdots s_{i_{j-1}}$ be the prefix reached so far. In multiplying $\sigma_x$ by $\sigma_{s_{i_j}}$, choose the transposition $t_{i_j,i_j+1}=s_{i_j}$ itself. It crosses the cut after position $i_j$, and $\ell(xs_{i_j})=\ell(x)+1$ because the expression for $u$ is reduced. Thus \eqref{eq:monk-rule} includes the term $\sigma_{xs_{i_j}}$ indexed by the next prefix. These choices give a directed path from the identity to $u$ in the Hasse diagram of the strong Bruhat order on $S_n$, contributing one to $a_u$.

Multiplying this expansion by $\sigma_v$, we find that the coefficient of $\sigma_w$ in $\sigma_v\sigma_{s_{i_1}}\cdots\sigma_{s_{i_k}}$ is
\[
 \sum_{x\in S_n}a_x\,c^w_{x,v}\;\ge\;a_u\,c^w_{u,v}\;\ge\;c^w_{u,v},
\]
since all terms are nonnegative and $a_u\ge 1$. Applying \eqref{eq:monk-rule} successively, starting at $v$, we find that the coefficient of $\sigma_w$ in $\sigma_v\sigma_{s_{i_1}}\cdots\sigma_{s_{i_k}}$ equals the number of directed paths of length $k$ from $v$ to $w$ in the Bruhat Hasse diagram whose $j$-th edge crosses the cut after position $i_j$. At each step there are at most $\binom n2$ transpositions to choose from. Thus
\[
 c^w_{u,v}\le \left(\binom n2\right)^k\le d^d,
\]
where the last inequality uses $k=\ell(u)\le\binom n2<d$. Finally, $d^d$ has $\lfloor d\log_2 d\rfloor+1$ bits and can be computed by integer exponentiation in polynomial time.
\end{proof}
\section{Bounding Schubert coefficients by witness counts}\label{sec:witness-sets}
Fix a balanced triple $(u,v;w)$ in $S_n$, with $n\ge2$. By Corollary~\ref{cor:real-fiber-count}, for almost every $t\in B$, the coefficient $c^w_{u,v}$ counts the solutions of $\evIm(\omega)=t$ satisfying $\distIdSq(\omega)<1/2$. We construct two finite sets of witnesses whose cardinalities bound $c^w_{u,v}$ from below and above for \emph{every} $t\in B$.

We subdivide $\Omega$ into cubes and approximate $\evIm$ on each cube by an affine map. A cube contributes a lower witness when the approximation certifies a solution in its interior satisfying the distance bound. For the upper bound, we assign each solution counted by Corollary~\ref{cor:real-fiber-count} to a cube containing it, allowing for solutions on shared faces. When we can prove that a cube contains at most one solution, one upper witness suffices. Otherwise we allow up to $d^d$ upper witnesses, using the coefficient bound from Lemma~\ref{lem:cap}. The last step of the proof extends both inequalities to every $t\in B$.

\subsection{The evaluation map on a single cube}\label{sec:single-cube}
Subdivide each radius interval and each angle circle in $\Omega$ into intervals of length $h=2^{-p}$. Their products give closed cubes with disjoint interiors. For each angle use consecutive endpoints in $[0,1]$ to describe its interval, identifying $0$ and $1$ on the circle. Fix a cube $Q$ and let $q$ be its center. In these coordinates $Q=\{\omega:\|\omega-q\|_\infty\le r\}$, where $r=h/2$. We write $Q^\circ$ for the open cube given by the strict inequality.

Choose $p$ large enough that the side length $h=2^{-p}$ satisfies
\begin{equation}\label{eq:source-mesh}
 h\le\frac{1}{1000d(dK_0+1)}.
\end{equation}
Set
\begin{equation}\label{eq:mesh-choice}
 \varepsilon_{\mathrm{eval}}=h^3,\qquad \varepsilon_{\mathrm{aff}}=\frac{dK_0h^2}{4}.
\end{equation}
We use $\varepsilon_{\mathrm{eval}}$ as the tolerance for numerical evaluations at the center $q$. We will show that the resulting affine approximation to $\evIm$ has error at most $\varepsilon_{\mathrm{aff}}$ throughout $Q$.

\begin{lemma}\label{lem:cube-affine-approximation}
Given a cube $Q$ of side length $h=2^{-p}$ and center $q$, one can compute in time polynomial in $n$ and $p$ an affine map $\affineEvIm\colon\mathbb R^d\to\mathbb R^d$ with rational coefficients satisfying
\[
\begin{aligned}
 \|\evIm(q)-\affineEvIm(q)\|_\infty
 &\le\varepsilon_{\mathrm{eval}},\\
 \|D\evIm(q)-D\affineEvIm\|_{\infty\to\infty}
 &\le\varepsilon_{\mathrm{eval}}.
\end{aligned}
\]
Throughout $Q$, this map satisfies
\begin{equation}\label{eq:affine-error}
 \|\evIm(\omega)-\affineEvIm(\omega)\|_\infty
 \le\varepsilon_{\mathrm{aff}}\qquad(\omega\in Q).
\end{equation}
\end{lemma}
\begin{proof}
The center $q$ is dyadic. Apply Lemma~\ref{lem:dyadic-evaluation} at $q$ with the least integer $b$ such that $2^{-b}\le\varepsilon_{\mathrm{eval}}/\sqrt d$ to approximate $\evIm(q)$ and $D\evIm(q)$. Writing $\affineEvIm(q)$ for the resulting vector and $D\affineEvIm$ for the resulting matrix, define the affine map by
\[
 \affineEvIm(\omega)=\affineEvIm(q)+D\affineEvIm\,(\omega-q)
 \qquad(\omega\in\mathbb R^d).
\]
The two estimates at $q$ follow from $\|z\|_\infty\le\|z\|_2$ for vectors and $\|M\|_{\infty\to\infty}\le\sqrt d\,\|M\|_{2\to2}$ for matrices. Since $\varepsilon_{\mathrm{eval}}=2^{-3p}$, the required precision is $b=O(p+\log d)$, so the computation takes polynomial time.

For $\omega\in Q$, we have $\|\omega-q\|_\infty\le r=h/2$. The errors in the constant and linear terms of the Taylor expansion at $q$ therefore contribute at most $\varepsilon_{\mathrm{eval}}$ and $r\varepsilon_{\mathrm{eval}}$, respectively. By Corollary~\ref{cor:max-norm-bounds}, $D\evIm$ is $dK_0$-Lipschitz in the maximum norm, so the Taylor remainder is at most $dK_0r^2/2$. The sum of these three bounds is at most $\varepsilon_{\mathrm{aff}}$ by \eqref{eq:source-mesh} and \eqref{eq:mesh-choice}.
\end{proof}

\begin{figure}[!htb]
\centering
\begin{tikzpicture}[>=stealth, every node/.style={inner sep=2pt},
                    map label/.style={font=\small, inner sep=3pt}]
 \node (cube) at (0,0) {$Q$};
 \node (domain) at (3,0) {$\Omega$};
 \node (unitaries) at (7,0) {$U(n)\times U(n)$};
 \node (coordinates) at (7,-1.65) {$\mathbb R^d$};
 \draw[{Hooks[right]}-stealth] (cube) -- (domain);
 \draw[->] (domain) -- node[map label,above] {$\evSchub$} (unitaries);
 \draw[->] (unitaries) -- node[map label,right]
     {$\operatorname{Im}_{\mathrm{herm}}\times\operatorname{Im}_{\mathrm{herm}}$} (coordinates);
 \draw[->] (domain.south east) -- node[map label,below left] {$\evIm$} (coordinates.north west);
 \node at (5.8,-.48) {$\circlearrowright$};
 \draw[->,densely dotted,thick] (cube.south east) to[out=-33,in=180]
     node[map label,below,pos=.54] {$\affineEvIm|_Q$} (coordinates.west);
\end{tikzpicture}
\caption{For fixed $t\in B$, we seek to count the points $\omega\in Q\cap\evIm^{-1}(t)$ satisfying $\distIdSq(\omega)<1/2$. When the affine approximation $\affineEvIm$ is invertible, applying its inverse derivative to the error in \eqref{eq:affine-error} bounds the distance from each such $\omega$ to the affine solution $\affineEvIm^{-1}(t)$.}
\label{fig:cube-evaluation-maps}
\end{figure}

Suppose the affine map in Figure~\ref{fig:cube-evaluation-maps} has invertible derivative $D\affineEvIm$. For each $t\in\mathbb R^d$, the affine equation $\affineEvIm(\omega)=t$ has the unique solution $\affineEvIm^{-1}(t)$. We use the position of this point relative to $Q$ to obtain inner and outer bounds on $\evIm(Q)$.

We say that $Q$ \emph{passes the inverse test} if $D\affineEvIm$ is invertible and
\begin{equation}\label{eq:conditioning}
 \invAffineNorm(\varepsilon_{\mathrm{eval}}+dK_0h)\le\tfrac14.
\end{equation}
For a cube passing this test, define
\begin{equation}\label{eq:inverse-sets}
\begin{aligned}
 \innerImageQ&=\Bigl\{t\in\mathbb R^d:
 \bigl\|\affineEvIm^{-1}(t)-q\bigr\|_\infty
 <r-2\invAffineNorm\varepsilon_{\mathrm{aff}}\Bigr\},\\
 \outerImageQ&=\Bigl\{t\in\mathbb R^d:
 \bigl\|\affineEvIm^{-1}(t)-q\bigr\|_\infty
 \le r+\invAffineNorm\varepsilon_{\mathrm{aff}}\Bigr\}.
\end{aligned}
\end{equation}

\begin{lemma}\label{lem:contraction}
Suppose $Q$ passes the inverse test. Then
\begin{enumerate}[label=\textup{(\arabic*)}]
\item\label{part:cube-injective} $\evIm$ is injective on $Q$.
\item\label{part:cube-image-bounds} $\innerImageQ\subseteq\evIm(Q^\circ)\subseteq\evIm(Q)\subseteq\outerImageQ$.
\end{enumerate}
\end{lemma}
\begin{proof}
Fix $t\in\mathbb R^d$. To solve $\evIm(\omega)=t$ in $Q$, define $T_t\colon Q\to\mathbb R^d$ by
\[
 T_t(\omega)=\omega+\invAffineDerivative\bigl(t-\evIm(\omega)\bigr).
\]
Its fixed points are precisely the solutions of $\evIm(\omega)=t$ in $Q$. For every $\omega\in Q$,
\[
\begin{aligned}
 \|DT_t(\omega)\|_{\infty\to\infty}
 &\le\invAffineNorm\,\bigl\|D\affineEvIm-D\evIm(\omega)\bigr\|_{\infty\to\infty}\\
 &\le\invAffineNorm\bigl(\varepsilon_{\mathrm{eval}}+dK_0r\bigr)\le\tfrac14.
\end{aligned}
\]
The second inequality uses the derivative estimate at $q$ from Lemma~\ref{lem:cube-affine-approximation} and the Lipschitz bound from Corollary~\ref{cor:max-norm-bounds}. The last inequality follows from \eqref{eq:conditioning}. Since $Q$ is convex in these coordinates, $T_t$ is $1/4$-Lipschitz on $Q$ and has at most one fixed point. This proves~\ref{part:cube-injective}.

To prove~\ref{part:cube-image-bounds}, compare $T_t(\omega)$ with the affine solution. Since $\affineEvIm$ is affine,
\[
 T_t(\omega)-\affineEvIm^{-1}(t)=\invAffineDerivative
 \bigl(\affineEvIm(\omega)-\evIm(\omega)\bigr).
\]
The uniform error bound \eqref{eq:affine-error} therefore gives
\begin{equation}\label{eq:affine-solution-error}
 \bigl\|T_t(\omega)-\affineEvIm^{-1}(t)\bigr\|_\infty
 \le\invAffineNorm\varepsilon_{\mathrm{aff}}\qquad(\omega\in Q).
\end{equation}

If $t\in\innerImageQ$, then \eqref{eq:affine-solution-error} and the defining inequality for the inner bound in \eqref{eq:inverse-sets} give $\|T_t(\omega)-q\|_\infty<r$ for every $\omega\in Q$. Thus $T_t$ maps the closed cube $Q$ into $Q^\circ$. The contraction theorem gives a fixed point in $Q$, and this point lies in $Q^\circ$. Hence $t\in\evIm(Q^\circ)$.

For the outer inclusion, take $t=\evIm(\omega)$ with $\omega\in Q$. Then $T_t(\omega)=\omega$. Applying \eqref{eq:affine-solution-error} at this fixed point and using $\|\omega-q\|_\infty\le r$ gives
\[
 \bigl\|\affineEvIm^{-1}(t)-q\bigr\|_\infty
 \le r+\invAffineNorm\varepsilon_{\mathrm{aff}}.
\]
Thus $t\in\outerImageQ$, proving~\ref{part:cube-image-bounds}.
\end{proof}

For a cube $Q$ that fails the inverse test, we still need a closed set $\outerImageQ$ containing $\evIm(Q)$. The affine approximation gives a box containing this image. For Section~\ref{sec:discrepancy}, we also need a linear combination of the output coordinates that varies little on $Q$. We therefore choose a rational row vector $\nu^\top=(\nu_1,\ldots,\nu_d)$ satisfying
\begin{equation}\label{eq:slab-normal}
 \|\nu\|_\infty=1,\qquad
 \bigl\|\nu^\top D\affineEvIm\bigr\|_1\le 4d(\varepsilon_{\mathrm{eval}}+dK_0h),
\end{equation}
where the $1$-norm of a row is the sum of the absolute values of its entries.

If $D\affineEvIm$ is singular, solve $\nu^\top D\affineEvIm=0$ by row reduction, setting the first free variable to one and the others to zero. Dividing the resulting row by its maximum norm gives \eqref{eq:slab-normal}.

If $D\affineEvIm$ is invertible, take the first row of $\invAffineDerivative$ having largest $1$-norm. Its $1$-norm is the $\infty\!\to\!\infty$ operator norm of the inverse, so its largest absolute entry is at least $\invAffineNorm/d$. Its product with $D\affineEvIm$ is a standard basis row. Dividing the chosen row by its largest absolute entry therefore gives a row $\nu^\top$ of maximum norm one satisfying
\[
 \bigl\|\nu^\top D\affineEvIm\bigr\|_1
 \le\frac{d}{\invAffineNorm}<4d(\varepsilon_{\mathrm{eval}}+dK_0h),
\]
where the last inequality holds because $Q$ fails \eqref{eq:conditioning}.

For this choice of $\nu^\top$, let $\outerImageQ$ consist of the $t\in\mathbb R^d$ satisfying
\begin{equation}\label{eq:outer}
\begin{aligned}
 \bigl\|t-\affineEvIm(q)\bigr\|_\infty
 &\le(dK_0+1)r+\varepsilon_{\mathrm{aff}},\\
 \bigl|\nu^\top\bigl(t-\affineEvIm(q)\bigr)\bigr|
 &\le r\bigl\|\nu^\top D\affineEvIm\bigr\|_1+\varepsilon_{\mathrm{aff}}\|\nu\|_1.
\end{aligned}
\end{equation}
To see that $\evIm(Q)\subseteq\outerImageQ$, take $t=\evIm(\omega)$ with $\omega\in Q$. By Corollary~\ref{cor:max-norm-bounds} and Lemma~\ref{lem:cube-affine-approximation}, every cube satisfies
\[
 \bigl\|D\affineEvIm\bigr\|_{\infty\to\infty}\le dK_0+\varepsilon_{\mathrm{eval}}\le dK_0+1.
\]
Since $\|\omega-q\|_\infty\le r$, the affine map changes by at most $(dK_0+1)r$ between $q$ and $\omega$. Adding the approximation error from \eqref{eq:affine-error} gives the first inequality in \eqref{eq:outer}. For the second, apply $\nu^\top$ to the same difference. The affine term contributes at most $r\|\nu^\top D\affineEvIm\|_1$, and the approximation error contributes at most $\varepsilon_{\mathrm{aff}}\|\nu\|_1$.

It remains to impose the condition $\distIdSq(\omega)<1/2$ from Section~\ref{sec:target-chart}. We use a test at the center of each cube $Q$ to decide whether $Q$ is eligible to contribute witnesses to the lower and upper counts in Section~\ref{sec:cube-witnesses}. By Lemma~\ref{lem:dyadic-evaluation}, compute a rational approximation $\hatDistIdSq(q)$ to $\distIdSq(q)$ with error at most $\varepsilon_{\mathrm{eval}}$. We call $Q$ \emph{retained} if $\hatDistIdSq(q)\le 1$.

Fix a deterministic algorithm for the approximations in Lemma~\ref{lem:dyadic-evaluation}. The membership tests for the witness sets in Section~\ref{sec:cube-witnesses} and the decoder in Section~\ref{sec:discrepancy} use this algorithm at the center $q$ of each cube $Q$, with the precision specified in Lemma~\ref{lem:cube-affine-approximation} for $\evIm(q)$ and its derivative, and with precision parameter $3p$ for $\distIdSq(q)$. Thus, given the same reduced expressions and cube $Q$, the decoder reconstructs exactly the rational affine map and the rational distance value used by those membership tests.

\begin{lemma}\label{lem:cube-cutoff}
If $Q$ contains a point $\omega$ satisfying $\distIdSq(\omega)<1/2$, then $Q$ is retained. If $Q$ is retained and $\outerImageQ\cap B\ne\varnothing$, then $\distIdSq(\omega)<1/2$ for every $\omega\in Q$.
\end{lemma}
\begin{proof}
For the first assertion, suppose $\distIdSq(\omega)<1/2$ for some $\omega\in Q$. Since $\|\omega-q\|_\infty\le r$, Corollary~\ref{cor:max-norm-bounds} gives
\[
 \hatDistIdSq(q)<\tfrac12+dK_0r+\varepsilon_{\mathrm{eval}}<1
\]
by \eqref{eq:source-mesh} and \eqref{eq:mesh-choice}. Thus $Q$ is retained.

For the second assertion, we first show that every $t\in\outerImageQ$ satisfies
\begin{equation}\label{eq:cube-image-window}
 \bigl\|t-\affineEvIm(q)\bigr\|_\infty\le(dK_0+1)h.
\end{equation}
If $Q$ fails the inverse test, the first inequality in \eqref{eq:outer} gives \eqref{eq:cube-image-window}, since $r=h/2$ and $\varepsilon_{\mathrm{aff}}\le(dK_0+1)h/2$. If $Q$ passes the test, \eqref{eq:conditioning} and \eqref{eq:mesh-choice} give
\[
 \invAffineNorm\varepsilon_{\mathrm{aff}}\le h/16.
\]
The outer inequality in \eqref{eq:inverse-sets} then places $\affineEvIm^{-1}(t)$ within $r+h/16\le h$ of $q$ in the maximum norm. Applying the affine map, whose derivative has norm at most $dK_0+1$, gives \eqref{eq:cube-image-window}.

Now take $t\in\outerImageQ\cap B$. By Lemma~\ref{lem:cube-affine-approximation} and \eqref{eq:cube-image-window},
\[
 \dist_B\bigl(\evIm(q)\bigr)\le\|\evIm(q)-t\|_2
 \le\sqrt d\,\bigl(\varepsilon_{\mathrm{eval}}+(dK_0+1)h\bigr)<1/100
\]
by \eqref{eq:source-mesh}. Lemma~\ref{lem:branch-alternatives} therefore gives either $\distIdSq(q)<1/200$ or $\distIdSq(q)>39/10$. Since $Q$ is retained, $\distIdSq(q)\le1+\varepsilon_{\mathrm{eval}}$, so the first alternative holds. Corollary~\ref{cor:max-norm-bounds} now gives $\distIdSq(\omega)<1/200+dK_0r<1/2$ throughout $Q$.
\end{proof}

\subsection{The witness sets and the pointwise bounds}\label{sec:cube-witnesses}
We now use the tests on individual cubes to define two sets of witnesses for each $t\in B$. A witness is a pair $(Q,j)$, where $Q$ is a cube in the subdivision of $\Omega$ and $j$ is an integer with $0\le j<d^d$. Only retained cubes contribute witnesses. For a cube passing the inverse test, Lemma~\ref{lem:contraction} bounds its contribution to the fiber by one, and we use just the index $j=0$. For a cube failing the test, we allow all $d^d$ indices in the upper count. With $Q$ ranging over the cubes in the subdivision, define
\begin{gather}
 \mathcal L(t)=\{(Q,0): Q\text{ is retained, passes the inverse test, and }t\in \innerImageQ\},\label{eq:witness-predicates}\\
 \mathcal U(t)=\bigl\{(Q,j): Q\text{ is retained},\ t\in\outerImageQ,\ j\in\{0,\ldots,d^d-1\},\ j=0\text{ or }Q\text{ fails the inverse test}\bigr\}.\notag
\end{gather}
Since $\innerImageQ\subseteq \outerImageQ$ by Lemma~\ref{lem:contraction} whenever $Q$ passes the test, $\mathcal L(t)\subseteq\mathcal U(t)$.

\begin{lemma}\label{lem:pointwise}
\begin{enumerate}[label=\textup{(\arabic*)}]
\item\label{part:pointwise-counts} For every $t\in B$, we have $|\mathcal L(t)|\le c^w_{u,v}\le|\mathcal U(t)|$.
\item\label{part:witness-membership} Given the reduced expressions in \eqref{eq:word-matrices}, a rational point $t\in B$, and a candidate pair $(Q,j)$, one can decide membership in each of $\mathcal L(t)$ and $\mathcal U(t)$ in deterministic time polynomial in $n$, $p$, and the total bit length of the binary numerators and denominators of the coordinates of $t$.
\end{enumerate}
\end{lemma}
\begin{proof}
First take $t\in B$ for which Corollary~\ref{cor:real-fiber-count} gives exactly $c^w_{u,v}$ solutions of $\evIm(\omega)=t$ with $\distIdSq(\omega)<1/2$. Each lower witness supplies one such solution in $Q^\circ$ by Lemmas~\ref{lem:contraction} and~\ref{lem:cube-cutoff}. Distinct lower witnesses specify distinct cubes, whose interiors are disjoint, so $|\mathcal L(t)|\le c^w_{u,v}$.

For the upper bound, assign each of these solutions to one cube containing it, choosing one of the incident cubes if the solution lies on a shared face. Each chosen cube is retained by Lemma~\ref{lem:cube-cutoff}, and $t\in \outerImageQ$ because $\evIm(Q)\subseteq \outerImageQ$. A cube passing the inverse test receives at most one solution. A cube failing the test receives at most $c^w_{u,v}\le d^d$ solutions by Lemma~\ref{lem:cap}. In either case we can assign distinct accepted indices $j$ to all the solutions assigned to $Q$. This gives $c^w_{u,v}\le|\mathcal U(t)|$.

The points $t$ just considered have full measure in $B$ and are dense there. At fixed $p$ there are finitely many pairs $(Q,j)$. For each pair its lower acceptance set in $B$ is relatively open, by the strict inequality defining $\innerImageQ$, and its upper acceptance set is relatively closed, by the weak inequalities defining $\outerImageQ$. If more than $c^w_{u,v}$ lower witnesses were accepted at some $t$, those witnesses would all remain accepted in a neighborhood of $t$. If fewer than $c^w_{u,v}$ upper witnesses were accepted, all the pairs rejected there would remain rejected in a neighborhood of $t$. Each neighborhood contains a point where both bounds have already been proved. This establishes the inequalities everywhere in $B$.

For~\ref{part:witness-membership}, specify $Q$ by its $d$ interval indices of $p$ bits each. An interval with index $k\in\{0,\ldots,2^p-1\}$ has midpoint $(2k+1)/2^{p+1}$, so these indices give the dyadic center $q$. Lemma~\ref{lem:dyadic-evaluation} at precision $3p$ computes $\hatDistIdSq(q)$ for the retention test, since $\varepsilon_{\mathrm{eval}}=2^{-3p}$. If this value exceeds one, $(Q,j)$ belongs to neither set. Otherwise compute $\affineEvIm(q)$ and $D\affineEvIm$ by Lemma~\ref{lem:cube-affine-approximation}. These rational data have bit length polynomial in $n$ and $p$.

Exact row reduction tests whether $D\affineEvIm$ is invertible. If it is, the largest absolute row sum of its inverse gives the norm in \eqref{eq:conditioning}. For a cube passing that test, evaluate the two inequalities in \eqref{eq:inverse-sets}. For a cube failing it, compute the row $\nu^\top$ prescribed after \eqref{eq:slab-normal} and evaluate \eqref{eq:outer}. Together with the conditions on $j$ in \eqref{eq:witness-predicates}, these are exact rational tests. After clearing denominators in the linear systems, fraction-free elimination computes the inverse or null vector in polynomially many integer operations. The cleared matrices have bit length polynomial in $n$ and $p$, so their minors do as well by Hadamard's inequality~\cite[Theorem~16.6]{GG13}. This bounds the bit lengths of the intermediate integers. The remaining matrix-vector products, row sums, norms, and comparisons take polynomial time in $n$, $p$, and the bit length of $t$.
\end{proof}

\section{The randomized counting sandwich}\label{sec:discrepancy}

Section~\ref{sec:witness-sets} gives lower and upper bounds on $c^w_{u,v}$ for every $t\in B$. Given the unary parameter $s\ge1$ of Theorem~\ref{thm:sandwich}, we choose $t$ uniformly from a finite grid in $B$ so that the expected difference between the two counts is at most $2^{-s}$. A binary string $R$, called the seed, specifies the grid point $t$. For a fixed triple, the difference at that seed is the number of witnesses $(Q,j)$ in $\mathcal U(t)\setminus\mathcal L(t)$.

To bound the expected difference between the upper and lower witness counts, we count pairs consisting of a seed $R$ and a witness $(Q,j)\in\mathcal U(t)\setminus\mathcal L(t)$, where $t$ is the grid point specified by $R$. The estimates for $Q$ restrict the possible coordinates of $t$ enough to describe the seed and witness together in $s$ fewer bits than the seed alone. Dividing the number of possible descriptions by the number of seeds gives the bound $2^{-s}$.

\subsection{Short descriptions of discrepancy pairs}

Fix a balanced input $x=(\mathbf w,1^s)$ with $\mathbf w=(u,v;w)$ of rank $n\ge2$. Recall that the cubes $Q\subseteq\Omega$ have side length $h=2^{-p}$ satisfying \eqref{eq:source-mesh}. In $B$ we use grid points spaced $h^3$ apart in each coordinate. By \eqref{eq:target-box}, each coordinate interval of $B$ has length $2^{1-\lceil\log_2(100n)\rceil}$. Dividing it into intervals of length $h^3$ gives $2^\ell$ midpoints, where $\ell=3p+1-\lceil\log_2(100n)\rceil\ge1$. A seed $R$ of length $\ell_{\mathrm{seed}}(x)=d\ell$ specifies, for each of the $d$ coordinates of $B$, one of the $2^\ell$ midpoints in that coordinate interval. Reading its $d$ consecutive blocks of $\ell$ bits as integers $k_i\in\{0,\ldots,2^\ell-1\}$ gives the grid point $t$ with coordinates
\begin{equation}\label{eq:seed-center}
 t_i=(k_i+\tfrac12-2^{\ell-1})h^3\qquad(1\le i\le d).
\end{equation}
Since each coordinate interval of $B$ is centered at zero, its left endpoint is $-2^{\ell-1}h^3$, and the midpoint indexed by $k_i$ lies $(k_i+\tfrac12)h^3$ to its right. Each grid point corresponds to exactly one seed.

For the fixed input $x$, we encode each witness $(Q,j)$ from Section~\ref{sec:cube-witnesses} by a bit string $W$. We first write the $d$ interval indices specifying $Q$, using $p$ bits for each index, and then write $j$ using $\lceil\log_2(d^d)\rceil$ bits. Thus $W$ has length $\ell_{\mathrm{wit}}(x)=dp+\lceil\log_2(d^d)\rceil$. We call $(R,W)$ a \emph{discrepancy pair for $x$} if $R$ specifies $t$ and $W$ specifies a pair $(Q,j)\in\mathcal U(t)\setminus\mathcal L(t)$.

To compute the inequalities in Lemma~\ref{lem:discrepancy-intervals}, we need to obtain the reduced expressions in \eqref{eq:word-matrices} from the triple $\mathbf w$. For each triple we use the reduced expressions for $w_0u,w_0v,w$ obtained by sorting each permutation into increasing order, always swapping the leftmost adjacent pair that is out of order. Each swap removes one inversion, so reading the swaps in reverse order gives a reduced expression for the original permutation.

We want to specify a discrepancy pair $(R,W)$ using $s$ fewer bits than the seed $R$ alone. The seed is determined by its grid point $t$, and the witness string $W$ tells us which cube $Q$ to consider. Since $(Q,j)\in\mathcal U(t)$, we have $t\in\outerImageQ$. Thus, if $q$ is the center of $Q$, \eqref{eq:cube-image-window} says that each coordinate $t_i$ lies within $(dK_0+1)h$ of the corresponding coordinate of $\affineEvIm(q)$. We can therefore specify $t_i$ by its position among the grid midpoints in this interval. Lemma~\ref{lem:discrepancy-intervals} uses the additional condition $(Q,j)\notin\mathcal L(t)$ to give a further saving. It provides a list of inequalities, at least one of which $t$ satisfies. Once we specify such an inequality, it singles out one coordinate of $t$; specifying the other $d-1$ coordinates then confines that coordinate to a shorter interval.

\begin{lemma}\label{lem:discrepancy-intervals}
Given the balanced triple $\mathbf w$ of rank $n$, the precision $p$, and a cube $Q$ with center $q$, one can compute in time polynomial in $n$ and $p$ a list of at most $2d$ inequalities of the form
\[
 \nu^\top\bigl(t-\affineEvIm(q)\bigr)\in J,
\]
where $\nu^\top=(\nu_1,\ldots,\nu_d)$ is a nonzero rational row vector and $J$ is a closed interval with rational endpoints. The list of inequalities satisfies the following two properties.
\begin{enumerate}[label=\textup{(\arabic*)}]
\item For every $t\in B$, if $(Q,j)\in\mathcal U(t)\setminus\mathcal L(t)$ for some $j$, then $t\in\outerImageQ$ and $t$ satisfies at least one inequality on the list.
\item Choose any inequality from the list, and denote its row vector by $\nu^\top$ and its interval by $J$. Let $i$ be the smallest index for which $|\nu_i|=\max_{1\le k\le d}|\nu_k|$. For every choice of real coordinates $(t_k)_{k\ne i}$, the set
\[
 \bigl\{t_i\in\mathbb R:\ \nu^\top\bigl(t-\affineEvIm(q)\bigr)\in J\bigr\}
\]
is a closed interval of length $\operatorname{length}(J)/|\nu_i|\le 8d(dK_0+1)^2h^{3/2}$.
\end{enumerate}
\end{lemma}
\begin{proof}
Given $\mathbf w,p,Q$, we first construct the list of inequalities in the variable $t\in\mathbb R^d$. We compute the reduced expressions prescribed above. These specify the sequence of rotations in each matrix product in \eqref{eq:word-matrices}. Using those products, we approximate $\evIm(q)$ and its derivative at the center $q$ of $Q$ to obtain the rational affine approximation $\affineEvIm$. The inverse test \eqref{eq:conditioning} and, when $Q$ passes that test, the norm of the inverse derivative determine which of the three lists \eqref{eq:discrepancy-outer-slab}--\eqref{eq:discrepancy-largest-row} we use. We compare the inverse norm with $h^{-1/2}$ by comparing its square with the integer $h^{-1}=2^p$.

If $Q$ fails the inverse test, take the row vector $\nu^\top$ constructed in Section~\ref{sec:single-cube} to satisfy \eqref{eq:slab-normal}. The list consists of the second inequality in \eqref{eq:outer},
\begin{equation*}\tag{I1}\label{eq:discrepancy-outer-slab}
 \left|\nu^\top\bigl(t-\affineEvIm(q)\bigr)\right|
 \le r\norm{\nu^\top D\affineEvIm}_1+\varepsilon_{\mathrm{aff}}\norm{\nu}_1.
\end{equation*}

If $Q$ passes the inverse test and $\invAffineNorm\le h^{-1/2}$, take the rows of the inverse derivative in order, each followed by its negative. For each of these $2d$ row vectors $\nu^\top$, include the inequality
\begin{equation*}\tag{I2}\label{eq:discrepancy-signed-rows}
 r-2\invAffineNorm\varepsilon_{\mathrm{aff}}
 \le \nu^\top\bigl(t-\affineEvIm(q)\bigr)
 \le r+\invAffineNorm\varepsilon_{\mathrm{aff}}.
\end{equation*}

If $Q$ passes the inverse test and $\invAffineNorm>h^{-1/2}$, take the first row $\nu^\top$ of the inverse derivative having largest $1$-norm. The list consists of the single inequality
\begin{equation*}\tag{I3}\label{eq:discrepancy-largest-row}
 \left|\nu^\top\bigl(t-\affineEvIm(q)\bigr)\right|
 \le r+\invAffineNorm\varepsilon_{\mathrm{aff}}.
\end{equation*}

Each list contains at most $2d$ inequalities. The row vector in \eqref{eq:discrepancy-outer-slab} is nonzero by \eqref{eq:slab-normal}, and the row vectors in \eqref{eq:discrepancy-signed-rows} and \eqref{eq:discrepancy-largest-row} are nonzero by invertibility. The rational computations in the proof of Lemma~\ref{lem:pointwise}\ref{part:witness-membership} give all the row vectors and interval endpoints in time polynomial in $n$ and $p$.

To prove (1), now fix $t\in B$ and an index $j$ such that $(Q,j)\in\mathcal U(t)\setminus\mathcal L(t)$. By \eqref{eq:witness-predicates}, $Q$ is retained and $t\in\outerImageQ$. The inequality in \eqref{eq:discrepancy-outer-slab} is one of the defining conditions for $\outerImageQ$ when $Q$ fails the inverse test, so $t$ satisfies it in that case.

In \eqref{eq:discrepancy-signed-rows} and \eqref{eq:discrepancy-largest-row}, $Q$ passes the inverse test. Since $(Q,j)\in\mathcal U(t)$, \eqref{eq:witness-predicates} gives $j=0$. Since $Q$ is retained and $(Q,0)\notin\mathcal L(t)$, the same definition gives $t\notin\innerImageQ$. The inner and outer tests in \eqref{eq:inverse-sets} bound the maximum norm of the vector
\begin{equation}\label{eq:discrepancy-affine-inverse}
 \affineEvIm^{-1}(t)-q
 =\invAffineDerivative\bigl(t-\affineEvIm(q)\bigr).
\end{equation}
For the list in \eqref{eq:discrepancy-signed-rows}, choose a coordinate of the vector in \eqref{eq:discrepancy-affine-inverse} having largest absolute value. Since $t$ lies outside the inner set and inside the outer set, \eqref{eq:inverse-sets} places that absolute value between the two endpoints in \eqref{eq:discrepancy-signed-rows}. Both signs of the corresponding row are on the list, so one of them gives an inequality satisfied by $t$. For the list in \eqref{eq:discrepancy-largest-row}, the outer test bounds the absolute value of every coordinate of the vector in \eqref{eq:discrepancy-affine-inverse}, including the coordinate corresponding to the selected row. Thus $t$ satisfies the inequality in \eqref{eq:discrepancy-largest-row}. This proves (1).

To prove (2), choose any inequality on the list, with row vector $\nu^\top$ and interval $J$. Let $i$ be the smallest index satisfying $\lvert\nu_i\rvert=\max_{1\le k\le d}\lvert\nu_k\rvert$. For fixed $(t_k)_{k\ne i}$, the expression $\nu^\top(t-\affineEvIm(q))$ is an affine function of $t_i$ with nonzero slope $\nu_i$. The values of $t_i$ for which this expression belongs to $J$ therefore form a closed interval of length $\operatorname{length}(J)/|\nu_i|$. It remains to bound this ratio for each of the three lists.

For \eqref{eq:discrepancy-outer-slab}, \eqref{eq:slab-normal} gives $|\nu_i|=\norm{\nu}_\infty=1$. Using $r=h/2$, \eqref{eq:slab-normal}, and $\norm{\nu}_1\le d$, the right-hand side of the inequality in \eqref{eq:discrepancy-outer-slab} is at most $2dh(\varepsilon_{\mathrm{eval}}+dK_0h)+d\varepsilon_{\mathrm{aff}} \le 4d^2K_0h^2$ by \eqref{eq:source-mesh} and \eqref{eq:mesh-choice}. The interval $J$ has twice this radius, so $\operatorname{length}(J)/|\nu_i|\le 8d^2K_0h^2$.

For each signed row in \eqref{eq:discrepancy-signed-rows}, $\nu^\top D\affineEvIm$ is a signed standard basis row. Hence
\begin{equation}\label{eq:discrepancy-signed-row-bound}
 1=\norm{\nu^\top D\affineEvIm}_1
 \le \norm{\nu}_1\norm{D\affineEvIm}_{\infty\to\infty}
 \le d|\nu_i|(dK_0+1),
\end{equation}
where the last inequality uses the derivative bound from Section~\ref{sec:single-cube}. Subtracting the two endpoints in \eqref{eq:discrepancy-signed-rows} gives $\operatorname{length}(J)=3\invAffineNorm\varepsilon_{\mathrm{aff}}$. Dividing by $|\nu_i|$ and using \eqref{eq:discrepancy-signed-row-bound} and $\invAffineNorm\le h^{-1/2}$ gives $\operatorname{length}(J)/|\nu_i| \le 3d(dK_0+1)h^{-1/2}\varepsilon_{\mathrm{aff}}$.

For \eqref{eq:discrepancy-largest-row}, the selected row has $1$-norm equal to the largest absolute row sum of the inverse derivative. Thus $d|\nu_i|\ge\norm{\nu}_1=\invAffineNorm$. The interval $J$ has twice the radius displayed in \eqref{eq:discrepancy-largest-row}. Dividing by $|\nu_i|$ and using $\invAffineNorm>h^{-1/2}$ gives
\[
 \frac{\operatorname{length}(J)}{|\nu_i|}
 \le 2d\left(\frac{r}{\invAffineNorm}+\varepsilon_{\mathrm{aff}}\right)
 \le 2d\bigl(rh^{1/2}+\varepsilon_{\mathrm{aff}}\bigr).
\]
With $r=h/2$, $\varepsilon_{\mathrm{aff}}=dK_0h^2/4$, and $h\le1$, each of the three bounds is at most $8d(dK_0+1)^2h^{3/2}$, as required.
\end{proof}

We now use the inequalities from Lemma~\ref{lem:discrepancy-intervals} to construct a \emph{decoder} that recovers every discrepancy pair from a short binary description. The number of descriptions then bounds the number of discrepancy pairs.

\begin{lemma}\label{lem:discrepancy-encoding}
For $n\ge2$ and $s\ge1$, one can choose a precision $p=p(n,s)$ satisfying \eqref{eq:source-mesh}. Use this precision for the grid in $B$ that defines the seeds and the subdivision of $\Omega$ into cubes used to encode the witnesses. The lengths $\ell_{\mathrm{seed}}(x)$ and $\ell_{\mathrm{wit}}(x)$ are common to all balanced inputs $x=(\mathbf w,1^s)$ of rank $n$. There is a map
\[
 \operatorname{Dec}_{n,s}\colon
 \{0,1\}^{\ell_{\mathrm{seed}}(x)-s}\longrightarrow
 \{0,1\}^{\ell_{\mathrm{seed}}(x)}\times\{0,1\}^{\ell_{\mathrm{wit}}(x)}
\]
whose range contains every discrepancy pair for every such $x$. Given $n$ and $1^s$, one can compute $p(n,s)$ in deterministic time polynomial in $n+s$. Given in addition any $z\in\{0,1\}^{\ell_{\mathrm{seed}}(x)-s}$, one can compute $\operatorname{Dec}_{n,s}(z)$ within the same time bound.
\end{lemma}
\begin{proof}
We first choose $p$ so that a discrepancy pair can be described in $\ell_{\mathrm{seed}}(x)-s$ bits. For a discrepancy pair with grid point $t$ and witness $(Q,j)$, \eqref{eq:cube-image-window} places each coordinate of $t$ in an interval of length $2(dK_0+1)h$. Lemma~\ref{lem:discrepancy-intervals} supplies an inequality satisfied by $t$ and an index $i$ such that, once the other $d-1$ coordinates are specified, $t_i$ lies in an interval of length at most $8d(dK_0+1)^2h^{3/2}$. An interval of length $L$ contains at most $L/h^3+1$ grid midpoints. Thus, with $b=\lceil\log_2(16d(dK_0+1)^2)\rceil$ and $h=2^{-p}$, we can specify each $t_k$ for $k\ne i$ using $2p+b$ bits and $t_i$ using $\lceil 3p/2\rceil+b$ bits. Including the triple $\mathbf w$, the witness string $W$, and the index of the inequality gives a total of
\begin{equation}\label{eq:description-length}
\begin{aligned}
 &3n\lceil\log_2(n+1)\rceil+\ell_{\mathrm{wit}}(x)+\lceil\log_2(2d)\rceil
   +(d-1)(2p+b)+\lceil 3p/2\rceil+b\\
 &\qquad=3dp-\lfloor p/2\rfloor+3n\lceil\log_2(n+1)\rceil
   +\lceil\log_2(d^d)\rceil+\lceil\log_2(2d)\rceil+db
\end{aligned}
\end{equation}
bits. Choose $p=p(n,s)$ to be the least precision satisfying \eqref{eq:source-mesh} for which the total in \eqref{eq:description-length} is at most $\ell_{\mathrm{seed}}(x)-s$. Since $\ell_{\mathrm{seed}}(x)=3dp-d(\lceil\log_2(100n)\rceil-1)$, the terms $3dp$ cancel, leaving a lower bound on $\lfloor p/2\rfloor$ of $s$ plus a quantity polynomially bounded in $n$. Thus such a $p$ exists and can be found in time polynomial in $n+s$ by testing successive precisions.

Let $z\in\{0,1\}^{\ell_{\mathrm{seed}}(x)-s}$. We define $\operatorname{Dec}_{n,s}(z)=(R,W)$ first for strings whose fields are valid. The first $3n$ blocks of $\lceil\log_2(n+1)\rceil$ bits each give the entries of $u$, then $v$, then $w$, in one-line notation. The next $\ell_{\mathrm{wit}}(x)$ bits give $W$, which specifies $(Q,j)$ in the format described at the start of Section~\thesubsection. The triple $\mathbf w=(u,v;w)$ and the cube $Q$ determine the list of inequalities in Lemma~\ref{lem:discrepancy-intervals}. The next $\lceil\log_2(2d)\rceil$ bits of $z$ specify an index in this list, with the first inequality indexed by zero. For the row vector $\nu^\top$ of the selected inequality, let $i$ be the smallest index satisfying $\lvert\nu_i\rvert=\max_{1\le k\le d}\lvert\nu_k\rvert$.

For each $k\ne i$, in increasing order of $k$, the next block of $2p+b$ bits gives the position of $t_k$ among the grid midpoints in the interval specified by \eqref{eq:cube-image-window} for that coordinate, counting from zero in increasing order. Substituting these $d-1$ coordinate values into the selected inequality gives a closed interval for $t_i$. The following $\lceil 3p/2\rceil+b$ bits give the position of $t_i$ among the grid midpoints in that interval, again counting from zero in increasing order. In each interval, \eqref{eq:seed-center} gives the smallest and largest permitted grid indices by rational ceiling and floor. Adding each specified position to the corresponding smallest index gives the $d$ grid indices of $t$, and hence the seed $R$.

We ignore any bits of $z$ following the last coordinate field. If the initial fields fail to specify a balanced triple of rank $n$, a witness $(Q,j)$ in the format of Section~\thesubsection, or an inequality on the list for $\mathbf w$ and $Q$, we set $\operatorname{Dec}_{n,s}(z)$ equal to the pair of all-zero strings of the prescribed lengths. We use the same value if a coordinate interval contains no grid midpoint or if the position specified for that coordinate exceeds the index of the last midpoint in the interval, counting from zero.

Now fix a discrepancy pair $(R,W)$ for a balanced input $x=(\mathbf w,1^s)$ of rank $n$, and let $t$ be the grid point specified by $R$. By Lemma~\ref{lem:discrepancy-intervals}(1), $t$ satisfies at least one inequality on the list for $\mathbf w$ and $Q$. Use $\mathbf w$, $W$, and the index of such an inequality for the initial fields of $z$. For each $k\ne i$, \eqref{eq:cube-image-window} places $t_k$ in its prescribed interval. After these coordinates are fixed, $t_i$ lies in the interval given by the selected inequality. The positions of these midpoints therefore supply the remaining fields. Padding with zeros to length $\ell_{\mathrm{seed}}(x)-s$ gives a string $z$ with $\operatorname{Dec}_{n,s}(z)=(R,W)$. To evaluate the map, computing the list takes time polynomial in $n$ and $p$ by Lemma~\ref{lem:discrepancy-intervals}, and computing the grid indices by \eqref{eq:seed-center} requires only rational arithmetic and integer rounding on numbers of polynomial bit length. Since $p$ is polynomially bounded in $n+s$, the evaluation takes time polynomial in $n+s$.
\end{proof}

\subsection{The expected gap and the sandwich theorem}\label{sec:uniformity}

We now construct the predicates $\operatorname{ACC}_{\mathrm{low}}$ and $\operatorname{ACC}_{\mathrm{up}}$ of Theorem~\ref{thm:sandwich} as functions from $(\{0,1\}^*)^3$ to $\{0,1\}$ on triples $(x,R,W)$ consisting of an encoded input, a seed, and a witness. For fixed $x$ and $R$, the sets $\mathcal L_{\mathrm{bin}}(x,R)$ and $\mathcal U_{\mathrm{bin}}(x,R)$ consist of the witnesses $W\in\{0,1\}^{\ell_{\mathrm{wit}}(x)}$ on which the respective predicates take the value $1$. We use $\operatorname{Dec}_{n,s}$ to bound the expected difference between the sizes of these sets for a uniformly chosen seed $R$. In Section~\ref{sec:one-np} we use the decoder to select a seed at which the lower count is exact.

We encode a positive integer with $b$ binary digits by $1^b0$ followed by its $b$ digits, with no leading zero. A valid input to $\Schubert$ starts with the encoded $n\ge1$ and then lists the $3n$ encoded entries, with each of the three lists a permutation of $[n]$. We set $\Schubert=0$ on all other encodings.

For balanced $x=(\mathbf w,1^s)$ of rank $n\ge2$, compute $p$ by Lemma~\ref{lem:discrepancy-encoding}. A seed $R$ specifies the point $t$ in \eqref{eq:seed-center}, and a witness string $W$ specifies $(Q,j)$. For strings of the prescribed lengths, the predicates and witness sets are related by
\begin{equation}\label{eq:binary-witness-tests}
\begin{aligned}
 \operatorname{ACC}_{\mathrm{low}}(x,R,W)=1
 &\ \Longleftrightarrow\ W\in\mathcal L_{\mathrm{bin}}(x,R)
 \ \Longleftrightarrow\ (Q,j)\in\mathcal L(t),\\
 \operatorname{ACC}_{\mathrm{up}}(x,R,W)=1
 &\ \Longleftrightarrow\ W\in\mathcal U_{\mathrm{bin}}(x,R)
 \ \Longleftrightarrow\ (Q,j)\in\mathcal U(t).
\end{aligned}
\end{equation}
Each coordinate of $t$ uses $O(p)$ bits. Since $p$ is polynomially bounded in $n+s$, Lemma~\ref{lem:pointwise}\ref{part:witness-membership} gives deterministic polynomial-time tests for both predicates. The seed and witness lengths are also computable in polynomial time from $n$ and $p$.

On a valid rank-one input, take seed length zero and witness length one, and accept just the witness $0$ in both predicates. On a malformed or unbalanced input, use the same lengths and reject both witnesses. In all cases, both predicates take the value $0$ if $|R|\ne\ell_{\mathrm{seed}}(x)$ or $|W|\ne\ell_{\mathrm{wit}}(x)$.

\begin{proof}[Proof of Theorem~\ref{thm:sandwich}]
Fix a balanced input $x=(\mathbf w,1^s)$ of rank $n\ge2$. For each seed $R$, let $t$ be the grid point it specifies. Since each pair $(Q,j)$ has a unique witness string $W$, \eqref{eq:binary-witness-tests} transfers the inclusion $\mathcal L(t)\subseteq\mathcal U(t)$ and the cardinality bounds of Lemma~\ref{lem:pointwise}\ref{part:pointwise-counts} to the binary witness sets, giving \eqref{eq:intro-sandwich}. Summing $|\mathcal U_{\mathrm{bin}}(x,R)\setminus\mathcal L_{\mathrm{bin}}(x,R)|$ over the seeds $R$ counts the discrepancy pairs for $x$. Every such pair is an output of $\operatorname{Dec}_{n,s}$, so for a uniform seed $R$,
\[
 \mathbb E_R\bigl[|\mathcal U_{\mathrm{bin}}(x,R)\setminus\mathcal L_{\mathrm{bin}}(x,R)|\bigr]
 =\frac{\#\{\text{discrepancy pairs for }x\}}{2^{\ell_{\mathrm{seed}}(x)}}
 \le\frac{2^{\ell_{\mathrm{seed}}(x)-s}}{2^{\ell_{\mathrm{seed}}(x)}}=2^{-s}.
\]
The remaining inputs have zero gap by construction. If either count differs from $\Schubert(\mathbf w)$, the gap is a positive integer, so the probability of this event is at most the expected gap.

Take $s=2$. For each fixed input $\mathbf w$, put $x=(\mathbf w,1^2)$ and choose $R$ uniformly from $\{0,1\}^{\ell_{\mathrm{seed}}(x)}$. The expected-gap bound gives
\[
 \Pr_R\!\left[
   \bigl|\mathcal L_{\mathrm{bin}}(x,R)\bigr|
   =\Schubert(\mathbf w)
   =\bigl|\mathcal U_{\mathrm{bin}}(x,R)\bigr|
 \right]\ge\tfrac34.
\]
To use common polynomial lengths for all inputs of a given length, ignore surplus seed bits and require surplus witness bits to be zero. Each seed then has equally many extensions and each witness has exactly one, so padding preserves both counts and the probability above. With this convention, both witness counts are $\cP$ functions of the input and seed. Either count therefore witnesses $\Schubert\in\BPcP$.
\end{proof}

\begin{remark}\label{rem:schubert-advice}
Theorem~\ref{thm:sandwich} gives the unconditional inclusion $\Schubert\in\#\mathrm P/\mathrm{poly}$. Fix a $\Schubert$ input length $m$, take $s=m+1$, and pad the seeds to a common polynomial length, ignoring surplus bits. For each input, the probability that the two counts disagree is at most $2^{-(m+1)}$. There are at most $2^m$ inputs, so by the union bound some seed makes both counts exact on every input of length $m$. This single seed serves as the polynomial-length advice.
\end{remark}

\begin{proof}[Proof of Corollary~\ref{cor:threshold}]
For a threshold input $y=(\mathbf w,k)$, apply Theorem~\ref{thm:sandwich} with $s=1$ and write $x=(\mathbf w,1)$. For every seed $R$, the lower witness set satisfies $\lvert\mathcal L_{\mathrm{bin}}(x,R)\rvert\le c^w_{u,v}$, and for at least half of the seeds equality holds. Thus $c^w_{u,v}\ge k$ if and only if there is a seed $R$ for which $\mathcal L_{\mathrm{bin}}(x,R)$ contains $k$ distinct witnesses.

A certificate consists of a seed $R$ and $k$ witness strings $W_1,\ldots,W_k$ listed in strictly increasing lexicographic order. The verifier checks $1\le k\le f(|y|)$, checks the ordering, and tests whether $\operatorname{ACC}_{\mathrm{low}}(x,R,W_i)=1$ for every $i$. The seed and each witness have polynomial length in $|y|$, and $k\le f(|y|)$, so the certificate length and verification time are polynomial in $|y|$.
\end{proof}
\subsection{Exact counting with one \texorpdfstring{$\mathrm{NP}$}{NP} query}\label{sec:one-np}
We prove that $\Schubert\in\#\mathrm P^{\mathrm{NP}}$ using at most one $\mathrm{NP}$ query per computation path. We use the decoder from Lemma~\ref{lem:discrepancy-encoding} and the oracle to single out one seed at which the lower witness count is exact, then count the witnesses accepted at that seed.

\begin{proof}[Proof of Theorem~\ref{cor:oracle-counting}]
We first turn the problem of finding a seed with exact lower count into the problem of finding a string outside the range of a specified map.

Handle malformed inputs, unbalanced triples, and rank one as in the proof of Theorem~\ref{thm:sandwich}. For a balanced triple $\mathbf w$ of rank $n\ge2$, put $x=(\mathbf w,1)$. Define
\[
 \operatorname{Seed}_n\colon
 \{0,1\}^{\ell_{\mathrm{seed}}(x)-1}\longrightarrow\{0,1\}^{\ell_{\mathrm{seed}}(x)},
 \qquad \operatorname{Seed}_n(z)=R
 \quad\text{where }\operatorname{Dec}_{n,1}(z)=(R,W).
\]
By Lemma~\ref{lem:discrepancy-encoding}, we can construct a Boolean circuit computing $\operatorname{Seed}_n$ in time polynomial in $n$. If the lower and upper counts differ at a seed $R$, then some $W$ belongs to $\mathcal U_{\mathrm{bin}}(x,R)\setminus\mathcal L_{\mathrm{bin}}(x,R)$. Thus $(R,W)$ is a discrepancy pair, so Lemma~\ref{lem:discrepancy-encoding} gives a string $z$ with $\operatorname{Dec}_{n,1}(z)=(R,W)$, and hence $\operatorname{Seed}_n(z)=R$. At every seed $R$ outside the range of $\operatorname{Seed}_n$, the witness counts $\lvert\mathcal L_{\mathrm{bin}}(x,R)\rvert$ and $\lvert\mathcal U_{\mathrm{bin}}(x,R)\rvert$ therefore agree, and \eqref{eq:intro-sandwich} forces their common value to be $\Schubert(\mathbf w)$. Such a seed exists because the domain of $\operatorname{Seed}_n$ has half as many strings as its codomain.

The output of $\operatorname{Seed}_n$ is one bit longer than its input. The range-avoidance construction we use from Chen, Hirahara, Li, and Ren requires a circuit whose output is twice as long as its input. Start with $z_0\in\{0,1\}^{\ell_{\mathrm{seed}}(x)-1}$. At step $j$, evaluate $\operatorname{Seed}_n(z_{j-1})$, take the first $\ell_{\mathrm{seed}}(x)-1$ bits of its output as the next input $z_j$, and save the last bit as $b_j$. After $\ell_{\mathrm{seed}}(x)-1$ steps, the final prefix and the saved bits in reverse order define the map
\[
\begin{aligned}
 \operatorname{SeedDouble}_n\colon \{0,1\}^{\ell_{\mathrm{seed}}(x)-1}
 &\longrightarrow \bigl(\{0,1\}^{\ell_{\mathrm{seed}}(x)-1}\bigr)^2,\\
 z_0 &\longmapsto
 \bigl(z_{\ell_{\mathrm{seed}}(x)-1},\,b_{\ell_{\mathrm{seed}}(x)-1}\cdots b_1\bigr).
\end{aligned}
\]

To select a particular pair outside the range of $\operatorname{SeedDouble}_n$, take a perfect binary tree with one pair of sibling leaves for each $(a,b)$ in its codomain. Assign the pairs to the leaves in lexicographic order from left to right, placing $a$ on the left leaf and $b$ on the right. Visit the internal vertices in postorder, left subtree first. At a vertex whose children have labels $a$ and $b$, assign the vertex the lexicographically least $y$ satisfying $\operatorname{SeedDouble}_n(y)=(a,b)$. Stop at the first vertex for which no such $y$ exists. Such a vertex must occur because the pairs at the leaves exhaust the codomain, which is larger than the domain. At the stopping vertex, the ordered pair of labels on its left and right children therefore lies outside the range of $\operatorname{SeedDouble}_n$. We call the following data the \emph{tree record}: the path from the root to the stopping vertex, the labels of its two children in left-to-right order, and the label of the left child at each vertex where the path turns right.

A witness for our counting function is a pair $(\rho,W)$. The first part of $\rho$ encodes the tree record. The second part describes the backward search that recovers a seed $R$ outside the range of $\operatorname{Seed}_n$ from the pair at the stopping vertex. The verifier tests $W$ for membership in $\mathcal L_{\mathrm{bin}}(x,R)$.

The tree has height $2(\ell_{\mathrm{seed}}(x)-1)+1$, so the tree record has polynomial length. Let $v$ be the claimed stopping vertex. Before visiting $v$, the traversal completes the left subtree at each right turn on the path to $v$, then the two subtrees rooted at the children of $v$. The record stores the root label of each of these subtrees. To recover the label of any vertex in one of them, follow the path from its root, applying $\operatorname{SeedDouble}_n$ at each step and taking the component for the indicated child.

We adapt the verification of Chen, Hirahara, Li, and Ren~\cite[Lemmas~3.8--3.9 and Theorem~4.1]{CHLR26}. At a leaf, the address determines the prescribed label, so the address alone refutes an incorrect recovered label. At an internal vertex with recovered label $y$, the ordered pair of recovered child labels is $\operatorname{SeedDouble}_n(y)$. Once the child labels are correct, the traversal therefore assigns $y$ unless some lexicographically smaller $y'$ satisfies $\operatorname{SeedDouble}_n(y')=\operatorname{SeedDouble}_n(y)$. In that case the vertex and $y'$ refute the record. If neither refutation exists, induction from the leaves shows that the traversal reaches $v$ with the two child labels stored in the record. It stops there exactly when that pair has no preimage, so a preimage of the pair is the third refutation. Each of the three can be checked in polynomial time.

Write the pair at the stopping vertex as $(z_{\ell_{\mathrm{seed}}(x)-1},\,b_{\ell_{\mathrm{seed}}(x)-1}\cdots b_1)$. Starting with $j=\ell_{\mathrm{seed}}(x)-1$ and working backwards, take the lexicographically least $z_{j-1}$ satisfying $\operatorname{Seed}_n(z_{j-1})=z_jb_j$. If every step succeeded, the resulting $z_0$ would map under $\operatorname{SeedDouble}_n$ to the selected pair. Hence some step fails, and at the first such step $R=z_jb_j$ lies outside the range of $\operatorname{Seed}_n$. The second part of $\rho$ gives the predecessors found, in order, and the index at which the search stops. An error in this part can be refuted by exhibiting a predecessor that fails its defining equality, a lexicographically smaller predecessor at a completed step, or a predecessor at the claimed stopping step. Each of these refutations can be checked in polynomial time.

Given $(\rho,W)$, the verifier first checks the format and padding, rejecting if either check fails. It then asks the $\mathrm{NP}$ oracle whether there exists a refutation of either part of $\rho$. If the answer is yes, it rejects. Otherwise it takes the seed $R$ from the stopping step of the backward search and accepts precisely when $\operatorname{ACC}_{\mathrm{low}}(x,R,W)=1$. The prescribed traversal and the lexicographically least predecessors determine both parts of $\rho$ uniquely. Using fixed-width fields and zero padding gives that $\rho$ a unique binary encoding. For this one $\rho$, exactly $\lvert\mathcal L_{\mathrm{bin}}(x,R)\rvert=\Schubert(\mathbf w)$ choices of $W$ are accepted. Thus $\Schubert(\mathbf w)$ is the number of pairs $(\rho,W)$ accepted by a polynomial-time verifier making at most one $\mathrm{NP}$ query. If $\mathrm P=\mathrm{NP}$, the verifier can decide its oracle query in deterministic polynomial time, so $\Schubert\in\cP$; equivalently, if $\Schubert\notin\cP$, then $\mathrm P\ne\mathrm{NP}$.
\end{proof}
\section{Conditional membership in \texorpdfstring{$\cP$}{\#P}}\label{sec:conditional-sat}

For a balanced triple $(u,v;w)$, Corollary~\ref{cor:real-fiber-count} computes $c^w_{u,v}$ by counting preimages of almost every point $t\in B$ under $\evIm$ with $\distIdSq<1/2$. We first show how to count these preimages when $t$ is separated from the images of boundary points of $\Omega$ and of points where the least singular value of $D\evIm$ is small. Under Zimand's circuit hardness hypothesis, we then encode a hard truth table in the coordinates of $t$ to choose one such point for all balanced triples of a given sufficiently large rank.

\subsection{Counting at a regular target}\label{sec:conditional-witness}

Fix a balanced triple $(u,v;w)$ of rank $n\ge2$. Recall that $\evIm\colon\Omega\to\mathbb R^d$, where $d=2n^2$, and that each angle coordinate belongs to $\mathbb R/\mathbb Z$. For $\tau>0$, let
\begin{equation}\label{eq:conditional-exceptional}
 \operatorname{ExcVal}_\tau
 =\left\{\evIm(\omega):\omega\in\Omega,\quad
   \omega\in\partial\Omega\ \text{or}\
   \min_{\|z\|_2=1}\bigl\|D\evIm(\omega)z\bigr\|_2\le\tau\right\}.
\end{equation}
The set $\operatorname{ExcVal}_\tau+[-\tau,\tau]^d$ is the closed $\tau$-neighborhood of these values in the infinity norm. If $t$ lies in the cube $B$ of \eqref{eq:target-box} and outside this neighborhood, we show that exactly $c^w_{u,v}$ points $\omega\in\evIm^{-1}(t)$ satisfy $\distIdSq(\omega)<1/2$. When $t$ and $\tau$ are dyadic and $0<\tau\le1$, we use the lower-witness test of Section~\ref{sec:cube-witnesses} on shifted grids to count these points. All logarithms below are to base two.

\begin{lemma}\label{lem:conditional-persistence}
Fix a balanced triple $(u,v;w)$ of rank $n\ge2$. If $t\in B$ and $t\notin\operatorname{ExcVal}_\tau+[-\tau,\tau]^d$ for some $\tau>0$, then exactly $c^w_{u,v}$ points $\omega\in\evIm^{-1}(t)$ satisfy $\distIdSq(\omega)<1/2$.
\end{lemma}
\begin{proof}
Since $t\notin\operatorname{ExcVal}_\tau$, \eqref{eq:conditional-exceptional} implies that every $\omega\in\evIm^{-1}(t)$ belongs to $\Omega^\circ$ and that the least singular value of $D\evIm(\omega)$ is greater than $\tau$. The inverse function theorem therefore isolates each point of the fiber. The fiber is closed in the compact space $\Omega$, so it is finite. For each point $\omega$ of the fiber, choose an open neighborhood $U_\omega\subset\Omega^\circ$ on which $\evIm$ is a diffeomorphism onto an open neighborhood of $t$. We may choose the $U_\omega$ pairwise disjoint. Since $t\in B$, Lemma~\ref{lem:branch-alternatives} gives $\distIdSq(\omega)\ne 1/2$. By continuity, we may also choose each $U_\omega$ so that $\distIdSq-1/2$ has constant sign on $U_\omega$.

The complement $\Omega\setminus\bigcup_\omega U_\omega$ is compact, and its image under $\evIm$ excludes $t$. Hence there is an open neighborhood $V\subset B$ of $t$ disjoint from that image and contained in every $\evIm(U_\omega)$. Each $t'\in V$ has exactly one preimage in each $U_\omega$ and none in the complement. Its preimage in $U_\omega$ satisfies $\distIdSq<1/2$ precisely when $\omega$ does. Thus the number of preimages satisfying the inequality is constant on $V$, including when the fiber at $t$ is empty. Corollary~\ref{cor:real-fiber-count} gives this number as $c^w_{u,v}$ for almost every $t'\in V$, so it equals $c^w_{u,v}$ at $t$ as well.
\end{proof}

Recall that the lower-witness test of Section~\ref{sec:cube-witnesses} uses a subdivision of the parameter space $\Omega$ into cubes of side $h$. A point $\omega$ counted by Lemma~\ref{lem:conditional-persistence} may lie on a face of one of these cubes, in which case the test need not certify $\omega$. We use a family of shifted grids so that each point counted by Lemma~\ref{lem:conditional-persistence} is certified by a cube in at least one grid. To count $\omega$ exactly once, the verifier accepts its certifying cube only in the first grid that certifies it.

\begin{lemma}\label{lem:conditional-exact}
There is a deterministic witness predicate for balanced triples of rank $n\ge2$ and dyadic inputs $t\in B$, $0<\tau\le1$, with running time polynomial in $n$ and the bit length of $(t,\tau)$. If $t\notin\operatorname{ExcVal}_\tau+[-\tau,\tau]^d$, its accepting witnesses are in bijection with the points $\omega\in\evIm^{-1}(t)$ satisfying $\distIdSq(\omega)<1/2$.
\end{lemma}
\begin{proof}
A witness specifies one of $m$ shifts of the subdivision from Section~\ref{sec:single-cube} and a cube for that shift. Let $m$ be the least power of two greater than $d$. With $K_0$ as in Lemma~\ref{lem:bounds}, choose $p$ to be the least nonnegative integer for which the cube side length $h=2^{-p}$ satisfies $h\le \tau/[1000md(dK_0+1)]$. For shift $k$, where $0\le k<m$, translate each coordinate interval $[\ell h,(\ell+1)h]$, $0\le\ell<2^p$, by $kh/m$, discarding any translated radial interval that extends outside $[0,1]$ and taking each translated angular interval modulo one. A nonzero shift thus leaves a gap of width less than $h$ at each radial endpoint; we show below that every preimage of $t$ lies more than $h$ from those endpoints. A witness records $k$ in $\log m$ bits, followed by the $d$ interval indices specifying its cube, in $p$ bits each.

In the affine approximation centered at $q$, compute each angular displacement $\omega_i-q_i$ using representatives from the same translated real interval. Each cube has a dyadic center and side length $h$ satisfying \eqref{eq:source-mesh}, so the affine estimates of Section~\ref{sec:single-cube} and the lower-witness test of Section~\ref{sec:cube-witnesses} apply to it. Since $h^3\le h$, the choice of $h$ also gives
\begin{equation}\label{eq:conditional-shift-scale}
 \frac{2d}{\tau}(h^3+dK_0h)
 \le \frac{2d}{\tau}(1+dK_0)h
 \le \frac{1}{500m}
 < \frac{1}{4m}.
\end{equation}

Set $\rho=h/(16m)$. For a cube $Q$ on which the affine approximation is invertible, let $\widehat\omega_Q=\affineEvIm^{-1}(t)$ be the solution of the affine equation. We call $Q$ \emph{certifying} if $(Q,0)$ passes the lower-witness test \eqref{eq:witness-predicates} and $\widehat\omega_Q$ lies inside $Q$ at distance greater than $3\rho$ from every face. By Lemmas~\ref{lem:contraction} and~\ref{lem:cube-cutoff}, the lower-witness test guarantees that $Q$ contains exactly one point $\omega$ with $\evIm(\omega)=t$, and that this point satisfies $\distIdSq(\omega)<1/2$. The same estimate on the distance from the affine solution to the preimage will show that some shift certifies each preimage counted by Lemma~\ref{lem:conditional-persistence} and will let the verifier detect when an earlier shift certifies that same preimage.

Fix $\omega\in\evIm^{-1}(t)$. We show that every shift has a cube containing $\omega$ and that, for every such cube $Q$, the affine solution $\widehat\omega_Q$ exists and lies within $\rho$ of $\omega$. By Corollary~\ref{cor:max-norm-bounds}, each $x\in\Omega$ within $h$ of $\omega$ in the maximum norm satisfies $\|\evIm(x)-t\|_\infty\le dK_0h<\tau$. Since $t\notin\operatorname{ExcVal}_\tau+[-\tau,\tau]^d$, \eqref{eq:conditional-exceptional} implies that every such $x$ belongs to $\Omega^\circ$ and that the least singular value of $D\evIm(x)$ exceeds $\tau$. If a radial coordinate of $\omega$ were within $h$ of an endpoint, moving that coordinate to the endpoint would give a point of $\partial\Omega$ within $h$ of $\omega$. Thus each radial coordinate of $\omega$ lies more than $h$ from both endpoints. Since the gaps left by discarding radial intervals lie within $h$ of those endpoints, every shift has at least one cube containing $\omega$. For any such cube $Q$, its center $q$ is within $h$ of $\omega$, so comparison of the Euclidean and maximum norms gives $\|D\evIm(q)v\|_\infty\ge(\tau/d)\|v\|_\infty$ for every $v\in\mathbb R^d$. By Lemma~\ref{lem:cube-affine-approximation} and \eqref{eq:conditional-shift-scale}, the affine derivative differs from $D\evIm(q)$ by at most $h^3\le\tau/(2d)$ in the induced maximum norm. Hence the affine derivative is invertible and its inverse has norm at most $2d/\tau$. Equation~\eqref{eq:conditional-shift-scale} now gives the inverse test \eqref{eq:conditioning}. Since $\evIm(\omega)=t$, the point $\omega$ is a fixed point of $T_t$. Applying \eqref{eq:affine-solution-error} at $\omega$ and using $\varepsilon_{\mathrm{aff}}=dK_0h^2/4$ from \eqref{eq:mesh-choice} gives
\begin{equation}\label{eq:conditional-cube-enclosure}
 \|\omega-\widehat\omega_Q\|_\infty
 \le\invAffineNorm\,\varepsilon_{\mathrm{aff}}\le\rho.
\end{equation}

We now show that every $\omega\in\evIm^{-1}(t)$ satisfying $\distIdSq(\omega)<1/2$ lies in a certifying cube. Fix a coordinate $i$. Modulo $h$, the interval endpoints for shift $k$ all lie at $kh/m$. These $m$ positions are spaced $h/m$ apart, so at most one shift places an endpoint within $4\rho$ of $\omega_i$, since $8\rho<h/m$. The $d$ coordinates therefore exclude at most $d$ shifts. As $m>d$, we may choose a shift for which the cube $Q$ containing $\omega$ has every face more than $4\rho$ from $\omega$. By \eqref{eq:conditional-cube-enclosure}, $\widehat\omega_Q$ lies inside $Q$ at distance greater than $3\rho$ from every face. This also gives $t\in\innerImageQ$, since the margin required in \eqref{eq:inverse-sets} is at most $2\rho$ by \eqref{eq:conditional-cube-enclosure}. Finally, Lemma~\ref{lem:cube-cutoff} retains $Q$ because $\distIdSq(\omega)<1/2$, and the preceding paragraph shows that $Q$ passes the inverse test \eqref{eq:conditioning}. Thus $(Q,0)$ passes the lower-witness test \eqref{eq:witness-predicates}, and $Q$ is certifying.

The verifier first checks that the witness specifies a shift $k$ and a certifying cube $Q$ for that shift. If this check fails, it rejects. For each earlier shift $k'<k$, it locates the interval containing each coordinate of $\widehat\omega_Q$, choosing the interval to the right at a shared endpoint. In coordinate $i$, the interval index is $\lfloor((\widehat\omega_Q)_i-k'h/m)/h\rfloor$. If any selected radial interval extends outside $[0,1]$, the verifier skips this shift. Otherwise, the selected intervals determine a cube $Q'$, with angular indices taken modulo $2^p$. If $Q'$ is certifying and $\widehat\omega_Q$ lies inside $Q'$ at distance greater than $\rho$ from every face, then \eqref{eq:conditional-cube-enclosure} places the preimage certified by $Q$ inside $Q'$. Since $Q'$ certifies that same preimage at the earlier shift $k'$, the verifier rejects the witness for $Q$. If no earlier shift causes rejection, the verifier accepts the witness.

We now show that the verifier finds any earlier cube certifying the same preimage. Suppose $Q$ certifies $\omega$ at shift $k$ and $Q'$ certifies $\omega$ at shift $k'<k$. By definition, $\widehat\omega_{Q'}$ lies inside $Q'$ at distance greater than $3\rho$ from every face. Applying \eqref{eq:conditional-cube-enclosure} first to $Q'$ and then to $Q$, we find that $\omega$ lies more than $2\rho$ inside $Q'$ and that $\widehat\omega_Q$ lies more than $\rho$ inside $Q'$. Thus, when the verifier checks shift $k'$, it finds $Q'$ and rejects the witness for $Q$.

Every preimage counted by Lemma~\ref{lem:conditional-persistence} has a first certifying shift. Since the preimage lies in the interior of its certifying cube and cubes of one shift have disjoint interiors, the verifier accepts exactly one witness for that preimage.

Since $m\le 2d$ and $K_0=10^6d^2$, the choice of $h=2^{-p}$ gives $p=O(\log d+\log(1/\tau))$. The witness therefore has $\log m+dp$ bits, and each coordinate of a shifted cube center has $O(p+\log m)$ bits. Compute the reduced expressions for the input triple as in Section~\ref{sec:discrepancy}.1. For each cube tested, Lemma~\ref{lem:cube-affine-approximation} gives the rational affine approximation, and Lemma~\ref{lem:pointwise}\ref{part:witness-membership} gives the lower-witness test in polynomial time. When the affine approximation is invertible, solving its rational linear system for $\widehat\omega_Q$, computing the interval indices for an earlier shift, and comparing distances to cube faces all take polynomial time in the bit lengths of the data. The verifier tests the cube specified by the witness and at most one cube for each earlier shift, hence at most $m\le 2d$ cubes in total. Since $d=2n^2$, its running time is polynomial in $n$ and the bit length of $(t,\tau)$.
\end{proof}

It remains to construct a dyadic pair $(t,\tau)$ from $n$ alone so that, for every sufficiently large $n$, the pair satisfies the separation in Lemma~\ref{lem:conditional-exact} for every balanced triple of rank $n$. To do this, we encode a truth table in the coordinates of $t$. The encoding is chosen so that failure of separation for even one triple would give a small circuit computing each bit of the table from its address.

We now state precisely Zimand's circuit hardness hypothesis from Theorem~\ref{thm:conditional-zimand}. There exist a language $\Hard\in\mathrm E$, a language $\SpaceComplete$ complete for $\mathrm{PSPACE}$ under polynomial-time many-one reductions, and a constant $\delta>0$ with the following property. For every sufficiently large $k$, every Boolean circuit that decides membership in $\Hard$ on $\{0,1\}^k$, even with membership gates for $\SpaceComplete$, has size at least $2^{\delta k}$. A membership gate for $\SpaceComplete$ receives a binary string on its input wires and returns one exactly when that string belongs to $\SpaceComplete$. We count the input wires of each such gate toward the circuit size.

\begin{lemma}\label{lem:conditional-index}
Fix a language $\SpaceComplete$ complete for $\mathrm{PSPACE}$ under polynomial-time many-one reductions. There exist a constant $C$ and a deterministic polynomial-time algorithm with the following property. Given $1^n$ with $n\ge2$ and a binary string $a_1\cdots a_L$ of power-of-two length $L\ge2$, the algorithm outputs a dyadic point $t\in B$ and a dyadic number $0<\tau\le1$. If $t\in\operatorname{ExcVal}_\tau+[-\tau,\tau]^d$ for some balanced triple of rank $n$, then there is a Boolean circuit of size at most $(n+\log L)^C$, with membership gates for $\SpaceComplete$, that outputs $a_r$ on input the $\log L$-bit binary expansion of $r-1$ for every $1\le r\le L$.
\end{lemma}

We defer the proof of Lemma~\ref{lem:conditional-index} to Section~\ref{sec:conditional-strings}. We now choose the truth table of the language in Zimand's circuit lower bound, at a length for which that bound rules out the circuit supplied by the lemma.

\begin{proposition}\label{prop:conditional-selection}
Under Zimand's circuit hardness hypothesis, there is a deterministic polynomial-time algorithm that, on input $1^n$ with $n\ge2$, computes a dyadic point $t\in B$ and a dyadic number $0<\tau\le1$ such that, for every sufficiently large $n$,
\[
 t\notin\operatorname{ExcVal}_\tau+[-\tau,\tau]^d
 \qquad\text{for every balanced triple of rank }n.
\]
\end{proposition}
\begin{proof}
Fix the languages $\Hard$ and $\SpaceComplete$ and the constant $\delta>0$ as in Zimand's circuit hardness hypothesis. Let $C$ be the circuit-size exponent supplied by Lemma~\ref{lem:conditional-index} for this choice of $\SpaceComplete$, and set
\[
 L=2^{\left\lceil (C+1)/\delta\right\rceil\lceil\log n\rceil}.
\]

For $1\le r\le L$, let $a_r=1$ exactly when the $\log L$-bit binary expansion of $r-1$ belongs to $\Hard$. Thus $a_1,\ldots,a_L$ is the truth table of $\Hard$ on $\{0,1\}^{\log L}$ in lexicographic order. Let $(t,\tau)$ be the output of the algorithm of Lemma~\ref{lem:conditional-index} on $1^n$ and this truth table.

If $t\in\operatorname{ExcVal}_\tau+[-\tau,\tau]^d$ for even one balanced triple of rank $n$, Lemma~\ref{lem:conditional-index} gives a circuit of size at most $(n+\log L)^C$, with membership gates for $\SpaceComplete$, that decides $\Hard$ on every $\log L$-bit input. Since $\log L=O(\log n)$, for all sufficiently large $n$ we have
\begin{equation}\label{eq:conditional-circuit-upper}
 (n+\log L)^C\le(2n)^C<n^{C+1}\le L^\delta.
\end{equation}
Since $\log L$ tends to infinity with $n$, Zimand's circuit lower bound applies at input length $\log L$ for all sufficiently large $n$. It requires every such circuit to have size at least $2^{\delta\log L}=L^\delta$. By \eqref{eq:conditional-circuit-upper}, the circuit supplied by Lemma~\ref{lem:conditional-index} has size strictly less than $L^\delta$, a contradiction. Thus, for all sufficiently large $n$, the point $t$ lies outside $\operatorname{ExcVal}_\tau+[-\tau,\tau]^d$ for every balanced triple of rank $n$.

To construct $t$, we first compute the truth table $a_1,\ldots,a_L$. For each $1\le r\le L$, run the decider for $\Hard$ on the $\log L$-bit binary expansion of $r-1$; its output is $a_r$. Since $\Hard\in\mathrm E$, each run takes time $2^{O(\log L)}=L^{O(1)}$. All $L$ runs together therefore take polynomial time in $n$, since $L$ is polynomial in $n$. Applying the algorithm of Lemma~\ref{lem:conditional-index} to the resulting table takes time polynomial in $n+L$, hence polynomial in $n$.
\end{proof}

\begin{proof}[Proof of Theorem~\ref{thm:conditional-zimand}]
On input $1^n$, compute the dyadic pair $(t,\tau)$ using Proposition~\ref{prop:conditional-selection} under Zimand's circuit hardness hypothesis or Proposition~\ref{prop:conditional-selection-shnp} under $\mathsf{SH}(\mathrm{NP},1)$. In either case, $t\in B$ and $0<\tau\le1$. Fix $n_0\ge 2$ such that, for every $n\ge n_0$, the computed pair satisfies $t\notin\operatorname{ExcVal}_\tau+[-\tau,\tau]^d$ for every balanced triple of rank $n$.

Given a balanced triple $\mathbf w=(u,v;w)$ of rank $n\ge n_0$, compute $(t,\tau)$ from $1^n$ and apply the verifier of Lemma~\ref{lem:conditional-exact} to $\mathbf w,t,\tau$ and the supplied witness. The separation of $t$ from the exceptional values allows us to apply Lemma~\ref{lem:conditional-exact} in the first equality of \eqref{eq:conditional-verifier-count} and Lemma~\ref{lem:conditional-persistence} in the second.
\begin{equation}\label{eq:conditional-verifier-count}
 \#\{\text{accepting witnesses for }\mathbf w,t,\tau\}
 =\#\bigl\{\omega\in\evIm^{-1}(t)\mid\distIdSq(\omega)<1/2\bigr\}
 =c^w_{u,v}.
\end{equation}
Computing $(t,\tau)$ takes polynomial time in $n$, so its bit length is polynomial in $n$. The running-time bound in Lemma~\ref{lem:conditional-exact} therefore gives a witness check polynomial in the bit length of $\mathbf w$.

Since $n_0$ is fixed, the verifier can store the coefficients of all balanced triples of ranks $1\le n<n_0$. Choose a single binary width large enough to represent every stored coefficient. For a triple with coefficient $c$, accept exactly the strings of that width whose binary value is less than $c$, giving exactly $c$ accepting witnesses. On malformed or unbalanced inputs, reject every witness.

We pad each witness to a length given by a fixed polynomial in the input length and require all padding bits to be zero; each accepting witness then has exactly one padded representation, so $\Schubert\in\cP$.

By the parsimonious Cook--Levin theorem~\cite[proof of Theorem~17.10]{AB09}, $\Schubert$ therefore admits a deterministic polynomial-time parsimonious reduction to $\#\mathrm{SAT}$. Together with the hardness result of Theorem~\ref{thm:low-bits}, membership in $\cP$ gives $\cP$-completeness under polynomial-time metric reductions.
\end{proof}

\subsection{Exceptional values and a coordinate estimate}\label{sec:conditional-tubes}

It remains to prove Lemma~\ref{lem:conditional-index}. We first ask what proximity to the exceptional values implies about one coordinate of $t$ when the other coordinates lie in prescribed intervals. We bound the length of each interval of possible values for the remaining coordinate; when that interval is short, its left endpoint gives the approximation we use to recover bits of the truth table.

Fix a balanced triple of rank $n\ge2$ and a number $\tau>0$. To describe $\operatorname{ExcVal}_\tau+[-\tau,\tau]^d$, we use rational coordinates for the angles in $\Omega$. Each angle $\theta\in\mathbb R/\mathbb Z$ enters $\evIm$ through $e^{2\pi\mathrm i\theta}$. Define $\operatorname{ang}_{+},\operatorname{ang}_{-}\colon[-1,1]\to\mathbb R/\mathbb Z$ by
\begin{equation}\label{eq:conditional-angle}
 \operatorname{ang}_{+}(\kappa)=\frac{\arctan \kappa}{\pi}\pmod 1,\qquad
 \operatorname{ang}_{-}(\kappa)=\frac{\arctan \kappa}{\pi}+\frac12\pmod 1.
\end{equation}
Their images are two closed semicircles that together cover $\mathbb R/\mathbb Z$. Both maps have derivative $1/(\pi(1+\kappa^2))\le1$, and their complex exponentials are rational functions of $\kappa$:
\begin{equation}\label{eq:conditional-angle-phase}
 e^{2\pi\mathrm i\operatorname{ang}_{\pm}(\kappa)}
 =\pm\frac{1-\kappa^2+2\mathrm i \kappa}{1+\kappa^2}.
\end{equation}

Let
\[
 \Omega_{\mathrm{box}}=\bigl([0,1]\times[-1,1]\bigr)^{n(n-1)}
 \times[-1,1]^n\times[-1,1]^n.
\]
Index the paired coordinates by $(a,f)$ as in $\Omega$, and write $\kappa^\alpha_j$ and $\kappa^\beta_j$ for the coordinates in the last two factors, with $1\le j\le n$. For a choice of signs $\mathsf{sgn}=\bigl((s_{a,f})_{a,f},(s^\alpha_j)_j,(s^\beta_j)_j\bigr)$, the maps in \eqref{eq:conditional-angle} define
\[
 \begin{aligned}
 \parBox\colon\Omega_{\mathrm{box}}&\longrightarrow\Omega,\\
 \bigl((r_{a,f},\kappa_{a,f})_{a,f},\,(\kappa^\alpha_j)_j,\,(\kappa^\beta_j)_j\bigr)
 &\longmapsto
 \bigl((r_{a,f},\operatorname{ang}_{s_{a,f}}(\kappa_{a,f}))_{a,f},\,
       (\operatorname{ang}_{s^\alpha_j}(\kappa^\alpha_j))_j,\,
       (\operatorname{ang}_{s^\beta_j}(\kappa^\beta_j))_j\bigr).
 \end{aligned}
\]
Set $\evImBox\coloneqq\evIm\circ\parBox\colon\Omega_{\mathrm{box}}\to\mathbb R^d$. Substituting \eqref{eq:conditional-angle-phase} into the matrix formulas \eqref{eq:word-matrices}, \eqref{eq:compact-map}, and \eqref{eq:target-map} gives rational circuits of size polynomial in $n$ for $\evImBox$ and its derivative, with positive denominators throughout $\Omega_{\mathrm{box}}$.

Suppose $t\in\operatorname{ExcVal}_\tau+[-\tau,\tau]^d$. By \eqref{eq:conditional-exceptional}, we can choose $\omega\in\Omega$ such that $\|\evIm(\omega)-t\|_\infty\le\tau$ and either $\omega\in\partial\Omega$ or the least singular value of $D\evIm(\omega)$ is at most $\tau$. Since the images of $\operatorname{ang}_{+}$ and $\operatorname{ang}_{-}$ cover $\mathbb R/\mathbb Z$, we can choose $\mathsf{sgn}$ and $x\in\Omega_{\mathrm{box}}$ such that $\parBox(x)=\omega$.

If $\omega\in\Omega^\circ$, choose a left singular vector $\eta$ for the least singular value of $D\evIm(\omega)$, scaled so that $\|\eta\|_\infty=1$. Since the least singular value is at most $\tau$, we have $\|\eta^{\mathsf T}D\evIm(\omega)\|_2\le\tau\|\eta\|_2\le\sqrt d\,\tau$, where the last inequality uses $\|\eta\|_\infty=1$. The map $\parBox$ leaves each radius unchanged, and each angle map in \eqref{eq:conditional-angle} has derivative of magnitude at most one. Thus the chain rule gives
\begin{equation}\label{eq:normal}
 \|\eta\|_\infty=1,\qquad
 \bigl\|\eta^{\mathsf T}D\evImBox(x)\bigr\|_\infty\le\sqrt d\,\tau.
\end{equation}

If $\omega\in\partial\Omega$, choose a radius $r_{a,f}$ whose value at $\omega$ is $e\in\{0,1\}$. Since $\parBox$ preserves the radii, $x$ lies on the face $r_{a,f}=e$ of $\Omega_{\mathrm{box}}$. To describe the image of this face, we hold $r_{a,f}=e$ fixed and vary the remaining $d-1$ coordinates. The derivative of $\left.\evImBox\right|_{r_{a,f}=e}$ at $x$ thus has $d$ rows and $d-1$ columns. Choose $\eta$ in its left kernel, scaled so that $\|\eta\|_\infty=1$. Then
\begin{equation}\label{eq:conditional-face-normal}
 \eta^{\mathsf T}D\!\left(\left.\evImBox\right|_{r_{a,f}=e}\right)(x)=0.
\end{equation}

Fix a sign vector $\mathsf{sgn}$ and choose as domain either $\Omega_{\mathrm{box}}$ or one of its faces $r_{a,f}=e$, where $e\in\{0,1\}$. For $x$ in the chosen domain, call $\eta\in\mathbb R^d$ with $\|\eta\|_\infty=1$ an \emph{admissible normal} at $x$ if $(x,\eta)$ satisfies \eqref{eq:normal} when the domain is the full box, or \eqref{eq:conditional-face-normal} when the domain is the chosen face.

Write $\mathrm dy_i$ for the differential of the $i$th output coordinate. On the full box, \eqref{eq:normal} gives $\bigl|\sum_i\eta_i\,\mathrm dy_i\bigr|\le d\tau\|\mathrm dx\|_1$ for a displacement $\mathrm dx$. For a displacement tangent to the chosen face, \eqref{eq:conditional-face-normal} gives $\sum_i\eta_i\,\mathrm dy_i=0$. Isolating $\eta_j\,\mathrm dy_j$ in this relation lets us bound $\mathrm dy_j$ in terms of the other output differentials whenever $|\eta_j|$ is bounded away from zero. When the other output coordinates lie in prescribed intervals and $|\eta_j|$ has a positive lower bound, the next lemma bounds the length of each connected component of the set of possible values of the $j$th coordinate, allowing an error of $\tau$ in that coordinate.

\begin{lemma}\label{lem:box}
There is an absolute integer $k_{\mathrm{width}}\ge1$ with the following property. Let $(u,v;w)$ be any balanced triple of rank $n\ge2$, and let $\tau>0$.
Fix a sign vector $\mathsf{sgn}$ assigning one sign to each angle coordinate of $\Omega$, and take as domain either $\Omega_{\mathrm{box}}$ or one of its faces $r_{a,f}=e$, where $e\in\{0,1\}$. Fix $1\le j\le d$ and compact intervals $I_i\subset\mathbb R$ for $i\ne j$ and $M_i\subseteq[0,1]$ for all $i$, with $\min M_j>0$.

For $x$ in the chosen domain, write $\tilde{t}(x)=\evImBox(x)$, and let
\[
 \mathcal N_j=\left\{(x,\eta):
 \begin{array}{l}
 \eta\text{ is an admissible normal at }x\text{ for the chosen domain},\\
 |\eta_i|\in M_i\text{ for all }i,\quad \tilde{t}_i(x)\in I_i\text{ for }i\ne j
 \end{array}\right\}.
\]
The union
\begin{equation}\label{eq:conditional-interval-union}
 \bigcup_{(x,\eta)\in\mathcal N_j}
 [\,\tilde{t}_j(x)-\tau,\;\tilde{t}_j(x)+\tau\,]
\end{equation}
has finitely many connected components, each a compact interval of length at most
\begin{equation}\label{eq:width}
       \frac{2^{n^{k_{\mathrm{width}}}}}{\min M_j}
       \left(\tau+\frac12\sum_{i\ne j}(\max M_i)\operatorname{length}(I_i)\right).
\end{equation}
\end{lemma}
\begin{proof}
We first realize the union \eqref{eq:conditional-interval-union} as the image of a bounded real algebraic set. Introduce $\xi\in[-1,1]^d$. For each $i\ne j$, the condition $\tilde{t}_i(x)\in I_i$ is equivalent to the existence of $\xi_i\in[-1,1]$ such that
\begin{equation}\label{eq:interval-coordinate}
 \tilde{t}_i(x)=\min I_i+\tfrac12(1+\xi_i)\operatorname{length}(I_i).
\end{equation}
For each $(x,\eta)\in\mathcal N_j$, letting $\xi_j$ vary over $[-1,1]$ gives the entire interval $[\tilde{t}_j(x)-\tau,\tilde{t}_j(x)+\tau]$. Thus \eqref{eq:conditional-interval-union} is exactly the set of values $\tilde{t}_j(x)+\tau \xi_j$ obtained from pairs $(x,\eta)\in\mathcal N_j$ and vectors $\xi\in[-1,1]^d$ satisfying \eqref{eq:interval-coordinate} for every $i\ne j$.

Write $x=(x_1,\ldots,x_d)$ for the coordinates on $\Omega_{\mathrm{box}}$, and let $q(x)=\prod_{\ell=1}^d(1+x_\ell^2)$. By \eqref{eq:sc-rotation} and \eqref{eq:conditional-angle-phase}, each rotation matrix with parameters $r,\kappa$ has denominator $(1+r^2)(1+\kappa^2)$, and each diagonal entry of $D_2$ or $D_3$ with angle parameter $\kappa$ has denominator $1+\kappa^2$. Since each parameter occurs in at most one factor of each matrix product in \eqref{eq:compact-map}, every coordinate of $\tilde{t}(x)$ can be written with denominator $q(x)$ and numerator of degree at most $2d$. By the quotient rule, its first derivatives can be written with denominator $q(x)^2$. Both denominators are positive throughout $\Omega_{\mathrm{box}}$, so we may clear them in \eqref{eq:interval-coordinate} and in the equations or inequalities defining an admissible normal.

Fix the domain chosen in the lemma. After clearing denominators, the geometric conditions on $(x,\xi,\eta)$ are as follows.
\begin{enumerate}[label=\textup{(G\arabic*)},ref=\textup{(G\arabic*)}]
\item\label{cond:geometry-domain} Each radius coordinate of $x$ lies in $[0,1]$, and each angle parameter lies in $[-1,1]$. If the chosen domain is the face $r_{a,f}=e$, we also impose that equality.
\item\label{cond:geometry-intervals} Each $\xi_i$ lies in $[-1,1]$. For $i\ne j$, we impose \eqref{eq:interval-coordinate}, which expresses $\tilde{t}_i(x)\in I_i$. There is no further constraint on $\xi_j$.
\item\label{cond:geometry-normalization} For every $i$, we impose $(\min M_i)^2\le\eta_i^2\le(\max M_i)^2$. Since $M_i\subseteq[0,1]$, the normalization $\|\eta\|_\infty=1$ is then equivalent to $\prod_{i=1}^d(1-\eta_i^2)=0$.
\item\label{cond:geometry-derivative} On the full box, \eqref{eq:normal} requires the square of each entry of $\eta^{\mathsf T}D\evImBox(x)$ to be at most $d\tau^2$. On the chosen face, we impose the equalities \eqref{eq:conditional-face-normal} for the restricted derivative.
\end{enumerate}
We convert the inequalities to equations using squared slack variables, then combine all the equations in a single sum of squares. Write the equalities in \ref{cond:geometry-domain}--\ref{cond:geometry-derivative} as $h_\ell(x,\xi,\eta)=0$ and the weak inequalities as $g_m(x,\xi,\eta)\ge0$. Introduce one real variable $z_m$ for each inequality and form the polynomial
\begin{equation}\label{eq:conditional-constraint-polynomial}
 \sum_\ell h_\ell^2+\sum_m(g_m-z_m^2)^2.
\end{equation}
A tuple $(x,\xi,\eta)$ satisfies \ref{cond:geometry-domain}--\ref{cond:geometry-derivative} exactly when it extends to a zero of the polynomial in \eqref{eq:conditional-constraint-polynomial}; each $h_\ell$ must vanish, and a real $z_m$ with $z_m^2=g_m$ exists exactly when $g_m\ge0$. The union \eqref{eq:conditional-interval-union} is therefore the image of this zero set under the map sending each point to $\tilde{t}_j(x)+\tau \xi_j$. Both the degree and the number of variables of the polynomial in \eqref{eq:conditional-constraint-polynomial} are polynomial in $n$. The finitely many polynomials $g_m$ are bounded on the compact box $\Omega_{\mathrm{box}}\times[-1,1]^d\times[-1,1]^d$ for $(x,\xi,\eta)$, so we may choose a single $s_{\mathrm{slack}}\ge1$ such that $g_m(x,\xi,\eta)\le s_{\mathrm{slack}}^2$ throughout the box for every $m$. At each zero of \eqref{eq:conditional-constraint-polynomial}, $z_m^2=g_m(x,\xi,\eta)$, so $z_m/s_{\mathrm{slack}}\in[-1,1]$. Using $z_m/s_{\mathrm{slack}}$ as the slack coordinates puts every coordinate in $[-1,1]$ and preserves the projected value $\tilde{t}_j(x)+\tau \xi_j$.

Let $N$ be the number of variables in \eqref{eq:conditional-constraint-polynomial} and $D$ its degree.
For the zero set of a real polynomial of degree $D$ in $N$ variables, Milnor's theorem~\cite[Theorem~2]{M64} bounds the sum of the Betti numbers by $D(2D-1)^{N-1}$. The zeroth Betti number counts the connected components. Since $N$ and $D$ are polynomial in $n$, the zero set of \eqref{eq:conditional-constraint-polynomial} therefore has at most $2^{\operatorname{poly}(n)}$ connected components.

Fix two points in the same connected component of the zero set of \eqref{eq:conditional-constraint-polynomial}, using $z_m/s_{\mathrm{slack}}$ as the slack coordinates. In these coordinates the zero set is still defined by a polynomial of degree $D$ in $N$ variables, and it lies in $[-1,1]^N$, hence in the ball of radius $2\sqrt N$ about the origin. By D'Acunto and Kurdyka~\cite[Theorem~2.1]{DK06}, a compact connected component of a degree-$D$ polynomial zero set in $\mathbb R^N$ contained in a ball of radius $R$ has geodesic diameter at most $R D^{O(N)}$ for $D\ge2$. The geodesic distance between our two points is the infimum of the lengths of rectifiable paths joining them within the component. We may therefore choose such a path $\gamma$ of length at most $2\sqrt N\,D^{O(N)}+1$. Since $D$ and $N$ are polynomial in $n$, we have $\operatorname{length}(\gamma)\le 2^{\operatorname{poly}(n)}$.

Parametrize $\gamma$ by arc length. Its coordinates are then Lipschitz, so they are differentiable almost everywhere. Since $\tilde{t}(x)$ is smooth on a neighborhood of $\Omega_{\mathrm{box}}$, the chain rule applies at each parameter value where the coordinates of $\gamma$ are differentiable. At each such value we claim that
\begin{equation}\label{eq:conditional-path-differential}
 |\mathrm d\tilde{t}_j|
  \le \frac{1}{\min M_j}\left(d\tau\sum_{\ell=1}^d|\mathrm dx_\ell|
             +\frac12\sum_{i\ne j}(\max M_i)\operatorname{length}(I_i)|\mathrm d\xi_i|\right).
\end{equation}
To see this, write $\eta_j\,\mathrm d\tilde{t}_j=\sum_{i=1}^d\eta_i\,\mathrm d\tilde{t}_i-\sum_{i\ne j}\eta_i\,\mathrm d\tilde{t}_i$.
If the domain is the full box, \eqref{eq:normal} bounds the absolute value of the first sum by $d\tau\sum_{\ell=1}^d|\mathrm dx_\ell|$. If the domain is a face $r_{a,f}=e$, then $x$ stays in that face along the path, so \eqref{eq:conditional-face-normal} applied to the tangent vector $\mathrm dx$ gives $\sum_{i=1}^d\eta_i\,\mathrm d\tilde{t}_i=0$. For the second sum, differentiating \eqref{eq:interval-coordinate} gives $\mathrm d\tilde{t}_i=\tfrac12\operatorname{length}(I_i)\,\mathrm d\xi_i$ for each $i\ne j$. The estimate follows from $|\eta_i|\le\max M_i$ and $|\eta_j|\ge\min M_j>0$.

Along $\gamma$, each $\xi_i$ has total variation at most $\operatorname{length}(\gamma)$, and by Cauchy--Schwarz the sum of the total variations of the $x_\ell$ is at most $\sqrt d\,\operatorname{length}(\gamma)$. Since $\tilde{t}_j(x)$ is absolutely continuous along $\gamma$, integrating \eqref{eq:conditional-path-differential} bounds the change in $\tilde{t}_j(x)$ between the endpoints. Adding the change in $\tau \xi_j$, whose absolute value is at most $\tau\operatorname{length}(\gamma)$, and using $\min M_j\le1$, we find that the endpoint values of $\tilde{t}_j(x)+\tau \xi_j$ differ by at most
\begin{equation}\label{eq:conditional-endpoint-estimate}
 \frac{\operatorname{length}(\gamma)}{\min M_j}
 \left((d^{3/2}+1)\tau+\frac12\sum_{i\ne j}(\max M_i)\operatorname{length}(I_i)\right).
\end{equation}
Each connected component of the zero set of \eqref{eq:conditional-constraint-polynomial} is compact, so its image under $(x,\xi,\eta,z)\mapsto \tilde{t}_j(x)+\tau \xi_j$ is a compact interval. Choose the two points in the component to map to the endpoints of this interval. Then \eqref{eq:conditional-endpoint-estimate} bounds its length with $\operatorname{length}(\gamma)$ replaced by the path-length bound $2^{p_{\mathrm{path}}(n)}$, for a fixed polynomial $p_{\mathrm{path}}$. Milnor's bound gives at most $2^{p_{\mathrm{comp}}(n)}$ such intervals for a fixed polynomial $p_{\mathrm{comp}}$. Each connected component $C$ of \eqref{eq:conditional-interval-union} has length at most the sum of the lengths of the intervals it contains. Hence
\begin{equation}\label{eq:conditional-component-length}
\begin{aligned}
 \operatorname{length}(C)
 &\le 2^{p_{\mathrm{comp}}(n)}\cdot\frac{2^{p_{\mathrm{path}}(n)}}{\min M_j}
 \left((d^{3/2}+1)\tau+\frac12\sum_{i\ne j}(\max M_i)\operatorname{length}(I_i)\right)\\
 &\le \frac{2^{p_{\mathrm{path}}(n)+p_{\mathrm{comp}}(n)}(d^{3/2}+1)}{\min M_j}
 \left(\tau+\frac12\sum_{i\ne j}(\max M_i)\operatorname{length}(I_i)\right).
\end{aligned}
\end{equation}
The degree and number of variables in \eqref{eq:conditional-constraint-polynomial} are bounded by fixed polynomials in $n$, uniformly over the triple, sign vector, domain, and index $j$; the interval endpoints and $\tau$ enter only as coefficients. Thus the same polynomials $p_{\mathrm{path}}$ and $p_{\mathrm{comp}}$ in \eqref{eq:conditional-component-length} work for every choice in the statement.
Since $d=2n^2$, the base-two logarithm of $2^{p_{\mathrm{path}}(n)+p_{\mathrm{comp}}(n)}(d^{3/2}+1)$ is $p_{\mathrm{path}}(n)+p_{\mathrm{comp}}(n)+O(\log n)$, which is at most $n^{k_{\mathrm{width}}}$ for all $n\ge2$ once the absolute integer $k_{\mathrm{width}}$ is sufficiently large. Thus $2^{n^{k_{\mathrm{width}}}}$ bounds the numerator in the second line of \eqref{eq:conditional-component-length}, giving \eqref{eq:width}.
\end{proof}

\subsection{Recovering the truth table}\label{sec:conditional-strings}

To construct the pair $(t,\tau)$ of Lemma~\ref{lem:conditional-index}, we encode the same string of bits in each coordinate of $t$, with a different spacing in each coordinate. If separation fails for some balanced triple, we use a known initial segment of the string and Lemma~\ref{lem:box} to bound the length of an interval containing one coordinate of $t$. When this interval is sufficiently short, we recover a block of subsequent bits by scaling and rounding an approximation to its left endpoint. Recording indices for these approximations, together with the geometric data and the remaining bits, gives a short description of the string. We show that any bit can be computed from this description and its address in polynomial space, yielding the circuit bound in Lemma~\ref{lem:conditional-index}.

\subsubsection*{Encoding the truth table}
Fix $k_{\mathrm{width}}$ as in Lemma~\ref{lem:box}. Choose an integer polynomial $b=b(n)$ such that for every $n\ge2$, with $d=2n^2$,
\begin{subequations}
\begin{align}
 b   &\ge \lceil\log(100n)\rceil+4,\label{eq:conditional-spacing-box}\\
 2^b &\ge 3(d+1)2^{n^{k_{\mathrm{width}}}}.\label{eq:conditional-spacing-width}
\end{align}
\end{subequations}

Fix $n\ge2$, a power of two $L\ge2$, and arbitrary bits $a_1,\ldots,a_L$. Define $t=(t_1,\ldots,t_d)$ by
\begin{equation}\label{eq:target}
 t_i=\sum_{r=1}^L a_r\,2^{-bir}\qquad(1\le i\le d).
\end{equation}
In the terminating binary expansion of $t_i$, the bit in position $bir$ after the binary point is $a_r$; all other bits are zero.

In the terminating binary expansion of a dyadic number, the $m$th position after the binary point has \emph{place value} $2^{-m}$, meaning that a $1$ in that position contributes $2^{-m}$ to the number. Take $\tau=2^{-4bd(L+2)}$ in \eqref{eq:conditional-exceptional}. The smallest place value used in \eqref{eq:target} is $2^{-bdL}$, so $\tau$ is smaller than every place value used to encode the string. Since $0\le t_i<2^{1-b}$ and $\tau\le2^{-b}$, \eqref{eq:conditional-spacing-box} gives
\begin{equation}\label{eq:conditional-target-in-box}
 t+[-\tau/4,\tau/4]^d\subset B.
\end{equation}

Suppose that $t\in\operatorname{ExcVal}_\tau+[-\tau,\tau]^d$ for some balanced triple of rank $n$. By \eqref{eq:conditional-exceptional}, we may choose $\omega\in\Omega$ with $\|\evIm(\omega)-t\|_\infty\le\tau$ such that either $\omega\in\partial\Omega$ or the least singular value of $D\evIm(\omega)$ is at most $\tau$. Choose a sign vector $\mathsf{sgn}$ and a point $x\in\Omega_{\mathrm{box}}$ with $\parBox(x)=\omega$. Then $\|\evImBox(x)-t\|_\infty\le\tau$. If $\omega\in\Omega^\circ$, take the full box as the domain and choose a normal $\eta$ satisfying \eqref{eq:normal}. If $\omega\in\partial\Omega$, choose a radius $r_{a,f}$ whose value at $\omega$ is $e\in\{0,1\}$. Take the face $r_{a,f}=e$ as the domain and choose a normal $\eta$ of infinity norm one satisfying \eqref{eq:conditional-face-normal} for the derivative on that face.

For each coordinate $i$, choose an integer $0\le m_i\le 4d(L+2)$ such that $|\eta_i|\in M_i$, where
\begin{equation}\label{eq:conditional-normal-intervals}
 M_i=
 \begin{cases}
 [2^{-b(m_i+1)},\,2^{-bm_i}],&m_i<4d(L+2),\\
 [0,\tau],&m_i=4d(L+2).
 \end{cases}
\end{equation}
Since $\|\eta\|_\infty=1$, some coordinate satisfies $|\eta_i|=1$, and for that coordinate $m_i=0$.

Fix $1\le r_0\le L$. In each coordinate $t_i$ of \eqref{eq:target}, the bits $a_1,\ldots,a_{r_0-1}$ contribute the partial sum $\sum_{r<r_0}a_r\,2^{-bir}$. The bit $a_{r_0}$ has place value $2^{-bi r_0}$ in coordinate $i$. Since $|\eta_i|\le 2^{-bm_i}$, this place value multiplied by $|\eta_i|$ is at most $2^{-b(m_i+i r_0)}$. To choose a coordinate with the largest such upper bound, let $i_{\min}$ be the smallest index minimizing $m_i+i r_0$. The different spacings give the exponents $m_i+i r_0$ distinct slopes in $r_0$, so any two can remain within a given distance of one another for only a bounded number of bit positions.

In the union \eqref{eq:conditional-interval-union} of Lemma~\ref{lem:box}, take $j=i_{\min}$. Since some $m_i=0$ and $i_{\min}$ minimizes $m_i+i r_0$, we have $m_{i_{\min}}+i_{\min} r_0\le d r_0\le dL$. In particular, $m_{i_{\min}}<4d(L+2)$, so $\min M_{i_{\min}}=2^{-b(m_{i_{\min}}+1)}>0$, as required by the lemma. For each $i\ne i_{\min}$, take
\begin{equation}\label{eq:conditional-prefix-intervals}
 I_i=\sum_{r<r_0}a_r\,2^{-bir}
      +[-3\cdot 2^{-bi r_0},\,3\cdot 2^{-bi r_0}].
\end{equation}
To see why these intervals contain the required coordinates, write $\tilde{t}(x)=\evImBox(x)$ as in Lemma~\ref{lem:box}. In \eqref{eq:target}, the sum of the terms of $t_i$ starting at $r_0$ is at most $2\cdot 2^{-bi r_0}$, by summing the geometric series. Also, $|\tilde{t}_i(x)-t_i|\le\tau\le 2^{-bi r_0}$. Adding these two bounds gives $\tilde{t}_i(x)\in I_i$.

Thus $(x,\eta)\in\mathcal N_{i_{\min}}$, and since $|\tilde{t}_{i_{\min}}(x)-t_{i_{\min}}|\le\tau$, the union in \eqref{eq:conditional-interval-union} contains $t_{i_{\min}}$. For each connected component $C$ of the union \eqref{eq:conditional-interval-union}, write $e_C=\min C$ for its left endpoint. Let $C_{\min}$ denote the component containing $t_{i_{\min}}$.

\subsubsection*{Computing an endpoint approximation}
The next lemma shows that, for each connected component $C$ of the union \eqref{eq:conditional-interval-union}, two integer indices, a \emph{polynomial index} and a \emph{root index}, suffice to specify a dyadic approximation to its left endpoint $e_C$.

We fix two conventions. For a set $A\subseteq\mathbb Z_{\ge 0}$ and a deterministic oracle machine $M$, write $M^A$ for $M$ run with the membership oracle for $A$. When $M^A$ enters its query state with the binary representation of $r\in\mathbb Z_{\ge 0}$ on its query tape, it receives in one step the bit $\mathbf{1}_A(r)$, equal to $1$ if $r\in A$ and $0$ otherwise. The space used by the query tape counts toward the work-space bound.
To request a bit of a dyadic number $e$, we specify either the sign bit, which is $1$ exactly when $e<0$, or an integer $k$. In the latter case, the requested bit is the digit of place value $2^{-k}$ in the terminating binary expansion of $|e|$, with missing digits taken to be zero.

\begin{lemma}\label{lem:conditional-endpoint}
Form the union \eqref{eq:conditional-interval-union} with $j=i_{\min}$ and the intervals $I_i$ from \eqref{eq:conditional-prefix-intervals}. For each connected component $C$ of this union, there exist a polynomial index and a root index, each of bit length $\operatorname{poly}(n+\log L)$, specifying a dyadic approximation $e'_C$ to its left endpoint $e_C$ with $|e'_C-e_C|\le 2^{-bdL-5}$.

Represent the prefix $a_1,\ldots,a_{r_0-1}$ by the set $A_{r_0}=\{r\in\mathbb Z_{\ge 0}:1\le r<r_0,\ a_r=1\}$. There is a single deterministic oracle machine $\mathsf{EndpointBit}$ with the following property. Given the balanced triple, the sign vector, the choice of domain, $L,r_0,m_1,\ldots,m_d$, the polynomial index, and the root index, together with a request for a bit of $e'_C$, $\mathsf{EndpointBit}^{A_{r_0}}$ outputs the requested bit using $\operatorname{poly}(n+\log L)$ work space.
\end{lemma}
\begin{proof}
Fix a connected component $C$ of the union in \eqref{eq:conditional-interval-union}. Towards obtaining a polynomial that vanishes at its left endpoint $e_C$, we first express membership in the union by polynomial conditions of bounded degree. By the proof of Lemma~\ref{lem:box}, $y\in\mathbb R$ belongs to \eqref{eq:conditional-interval-union} precisely when the following formula holds:
\[
 \Phi(y)\colon\quad
 \exists\,x,\xi,\eta\quad
 \bigl[\text{$(x,\xi,\eta)$ satisfies \ref{cond:geometry-domain}--\ref{cond:geometry-derivative} with $j=i_{\min}$}
 \quad\text{and}\quad y=\tilde t_{i_{\min}}(x)+\tau \xi_{i_{\min}}\bigr].
\]

To encode the arithmetic in \ref{cond:geometry-domain}--\ref{cond:geometry-derivative} and in the equality defining $y$, we use the standard encoding of a sequence of arithmetic operations by quadratic equations~\cite[Sections~2.6--2.7]{BCSS98}. For each operation with operands $z_1,z_2$, introduce a real variable $z$ for its result and impose $z=z_1+z_2$, $z=z_1-z_2$, $z=z_1z_2$, or $z_2z=z_1$, according to the operation. For a quotient $z_1/z_2$, the last equation uniquely determines $z$ because every divisor is positive, hence nonzero, on the chosen domain. We impose each equality or inequality in $\Phi(y)$ on the resulting values. For fixed $y$, each triple $(x,\xi,\eta)$ satisfying the conditions in $\Phi(y)$ therefore extends uniquely to a solution of the enlarged system: the arithmetic equations determine the auxiliary variables in order. Conversely, every solution gives such a triple. The formulas in Section~\ref{sec:conditional-tubes} for $\tilde t(x)$ and its derivative, together with the remaining expressions in \ref{cond:geometry-domain}--\ref{cond:geometry-derivative}, use only $\operatorname{poly}(n)$ arithmetic operations. Thus the resulting formula has one free variable $y$, one block of $\operatorname{poly}(n)$ existentially quantified real variables, and $\operatorname{poly}(n)$ polynomial conditions of degree at most two.

Recall that $\tau=2^{-4bd(L+2)}$. Let $c$ be the midpoint or half-length of one of the intervals $I_i$, an endpoint of one of the intervals $M_i$, or $\tau$ itself. By \eqref{eq:conditional-prefix-intervals}, the midpoint and half-length of $I_i$ are integer multiples of $2^{-bir_0}$, where $bir_0\le bdL$. By \eqref{eq:conditional-normal-intervals}, each nonzero endpoint of $M_i$ has the form $2^{-bh}$ for an integer $0\le h\le 4d(L+2)$. Thus in every case $c$ is a dyadic number whose denominator divides $1/\tau$. We may therefore specify $z_c=c$ by the linear equation $(1/\tau)z_c=c/\tau$, whose coefficients are integers of $O(bdL)$ bits.

We show how to compute a requested bit of either integer $1/\tau$ or $c/\tau$ in this equation. Count positions from $0$ at the units bit. The integer $1/\tau$ has a single $1$, in position $4bd(L+2)$. If $c$ is the midpoint of $I_i$, dividing the midpoint formula in \eqref{eq:conditional-prefix-intervals} by $\tau$ and using $a_r=\mathbf 1_{A_{r_0}}(r)$ for $1\le r<r_0$ gives
\begin{equation*}\tag{\ref*{lem:conditional-endpoint}a}\label{eq:conditional-midpoint-bit}
 \frac{c}{\tau}=\sum_{r=1}^{r_0-1}\mathbf 1_{A_{r_0}}(r)\,2^{4bd(L+2)-bir}.
\end{equation*}
The exponents in \eqref{eq:conditional-midpoint-bit} are distinct nonnegative integers, and the coefficients are zero or one, so the sum produces no carries. To compute the requested bit, subtract its position from $4bd(L+2)$ and divide the difference by $bi$. If the remainder is zero and the quotient $r$ satisfies $1\le r<r_0$, then \eqref{eq:conditional-midpoint-bit} gives the bit as $\mathbf 1_{A_{r_0}}(r)$, which we obtain with one query to $A_{r_0}$. Otherwise the bit is zero.

For a nonzero endpoint $c=2^{-bh}$ of $M_i$ in \eqref{eq:conditional-normal-intervals}, the only $1$ in $c/\tau$ is in position $4bd(L+2)-bh$. For the half-length of $I_i$, \eqref{eq:conditional-prefix-intervals} gives $c/\tau=3\cdot 2^{4bd(L+2)-bir_0}$, so the only $1$s are in position $4bd(L+2)-bir_0$ and the next higher position. Finally, $c=0$ gives $c/\tau=0$, and $c=\tau$ gives $c/\tau=1$. Since $i\le d$, $r_0\le L$, and $b,d$ are polynomial in $n$, the positions, quotient, and remainder each have $O(\log(bdL))=O(\log n+\log L)$ bits. These tests use a constant number of such integers, including the query address. Thus any requested bit of $1/\tau$ or $c/\tau$ can be computed in $O(\log n+\log L)$ work space with at most one query to $A_{r_0}$.

Applying Renegar's quantifier-elimination algorithm~\cite[Theorem~1.1]{R92c} to $\Phi(y)$ gives a membership test for the union in \eqref{eq:conditional-interval-union}. The algorithm returns polynomials $P_1,\ldots,P_N\in\mathbb Z[y]$, which we index in output order, and a formula built from the tests $P_\nu(y)<0$, $P_\nu(y)=0$, and $P_\nu(y)>0$ using \emph{and}, \emph{or}, and \emph{not}. For each $y\in\mathbb R$, this formula is true precisely when $y$ belongs to the union. Since $\Phi(y)$ has one block of quantified variables and one free variable, Renegar's bounds~\cite[Theorem~1.2]{R92a} allow us to fix a positive integer $a_{\mathrm{Ren}}$, independent of all inputs, such that the following choices suffice:
\begin{equation*}\tag{\ref*{lem:conditional-endpoint}b}\label{eq:conditional-elimination-bounds}
 D=2^{n^{a_{\mathrm{Ren}}}},\qquad H=L\,2^{n^{a_{\mathrm{Ren}}}}.
\end{equation*}
There are at most $D$ output polynomials, each of degree at most $D$, and every coefficient has bit length at most $H$. The factor $L$ in $H$ comes from the $O(bdL)$-bit input coefficients, since $b$ and $d$ are polynomially bounded in $n$. The Boolean formula combining the input conditions has size $\operatorname{poly}(n)$. We use Boolean circuits with two-input AND and OR gates and one-input NOT gates.

We apply Renegar's parallel bit-model bounds~\cite[\S1.1, Theorem~1.2]{R92a} in the model of a parallel random-access machine with concurrent reads and exclusive writes. For a sufficiently large fixed integer $c$, pad the input to length $M=2^{(n+\log L)^c}$. In terms of $M$, Renegar's algorithm takes $(\log M)^{O(1)}$ parallel time and uses $M^{O(1)}$ processors. The simulation of Greenlaw, Hoover, and Ruzzo~\cite[Lemma~2.4.2]{GHR95} therefore gives a Boolean circuit of depth $(\log M)^{O(1)}$ and size $M^{O(1)}$ whose description a deterministic machine can generate in $O(\log M)$ work space. Given a gate address, the machine scans this description until it reaches the gate and reads off its type and input addresses. Since $\log M=(n+\log L)^c$, this uses $\operatorname{poly}(n+\log L)$ work space; the padding is represented by its length.

Since $e_C\in C$, the formula $\Phi(e_C)$ is true. If no nonzero $P_\nu$ vanished at $e_C$, continuity would give an open interval about $e_C$ on which all finitely many $P_\nu$ retain their signs. Thus $\Phi$ would be true throughout that interval. As a connected subset of the union \eqref{eq:conditional-interval-union} containing $e_C$, the interval would lie in $C$, contradicting $e_C=\min C$. Choose a nonzero $P_\nu$ vanishing at $e_C$ and take $\nu$ as the polynomial index.

Apply Neff's real-root approximation algorithm~\cite[Algorithm~3.1]{N94} to $P_\nu$ with requested accuracy $2^{-\mu}$, where
\[
 \mu=\max\{bdL+6,\;4D(D+H)\}.
\]
Since $b$ and $d$ are fixed by $n$, equation~\eqref{eq:conditional-elimination-bounds} allows $\mathsf{EndpointBit}$ to compute from $n,L$ the same precision $\mu$ used to select the root index. Neff's algorithm first replaces $P_\nu$ by its square-free part, which has the same distinct roots as $P_\nu$, degree at most $D$, and coefficients of absolute value less than $2^{H+D}$~\cite[Algorithm~3.1, Step~3.1.1]{N94}. Applying Neff's root-separation bound~\cite[Corollary~4.4]{N94} to this polynomial gives $|z-z'|\ge 8\cdot 2^{-\mu}$ for every pair of distinct complex roots $z,z'$ of $P_\nu$, as required by~\cite[(2.8)]{N94}.

The algorithm returns one approximation to each distinct real root of $P_\nu$. These approximations are dyadic: each is a coefficient, up to sign, of a linear polynomial computed to a fixed number of binary fractional places~\cite[\S3 and (4.11.2)]{N94}. In the output order of the algorithm, take as the root index the position of the approximation to $e_C$, and denote that approximation by $e'_C$. Then
\[
 |e'_C-e_C|\le 2^{-\mu}<2^{-bdL-5}.
\]
There are at most $N$ choices for the polynomial index and at most $\deg P_\nu\le D$ choices for the root index. By \eqref{eq:conditional-elimination-bounds}, each index takes $\operatorname{poly}(n)$ bits.

Neff's root-approximation algorithm has Boolean circuits of depth and logarithm of size bounded by $\operatorname{polylog}(D+H+\mu+2)$, including the working precision used to distinguish distinct roots~\cite[discussion following (2.8) and \S\S3--4]{N94}. Yu and Ko use Neff's algorithm in the logspace-uniform circuit model~\cite[\S2 and \S4, Step~4]{YK13}. In this model a deterministic machine generates the circuit description in space logarithmic in the explicit input length. With $D+1$ coefficient slots of $H$ bits each and $\mu$ given in unary, that length is $O((D+1)(H+1)+\mu)$. Thus \eqref{eq:conditional-elimination-bounds} and the choice of $\mu$ bound the space needed to generate the circuit, its depth, and the logarithm of its size by $\operatorname{poly}(n+\log L)$. Represent each dyadic output by its sign and the binary digits of its magnitude, with the binary point fixed by the working precision.

Given the inputs in the lemma statement, $\mathsf{EndpointBit}^{A_{r_0}}$ evaluates the requested bit of the output selected by the root index. For a sign request it reads the sign bit; for an integer $k$ it reads the magnitude digit of place value $2^{-k}$, returning zero outside the represented positions. Since both circuit descriptions can be generated in $\operatorname{poly}(n+\log L)$ work space, Borodin's circuit-evaluation theorem~\cite[Lemma~1 and Theorem~4]{B77} allows $\mathsf{EndpointBit}$ to evaluate any specified output bit of either circuit within the same space bound, with input bits supplied on request. Whenever Neff's computation requests a coefficient bit of $P_\nu$, the machine saves its state and evaluates that bit of Renegar's output, using the polynomial index $\nu$ to locate $P_\nu$. It supplies Renegar's input coefficients by the computation following \eqref{eq:conditional-midpoint-bit}, with oracle access to $A_{r_0}$, and then resumes the saved computation. The two evaluations together use $\operatorname{poly}(n+\log L)$ work space.
\end{proof}

\subsubsection*{Recovering a table bit in polynomial space}
Applying Lemma~\ref{lem:conditional-endpoint} to $C_{\min}$, we can specify an approximation $e'_{C_{\min}}$ to its left endpoint and compute any requested bit of that approximation. Since $t_{i_{\min}}$ lies in $C_{\min}$, the length of $C_{\min}$ bounds the distance from $t_{i_{\min}}$ to the left endpoint. We now use the width bound \eqref{eq:width} to give a sufficient condition for recovering a block of consecutive bits of the original string, beginning at $a_{r_0}$; to recover each bit, we multiply $e'_{C_{\min}}$ by the corresponding power of two and take the parity of the nearest integer.

Define the gap between the two smallest exponents $m_i+i r_0$ and the block length at $r_0$ by
\begin{equation}\label{eq:conditional-block-length}
 \begin{aligned}
 \operatorname{gap}(r_0)&=\min_{i\ne i_{\min}}(m_i+i r_0)-(m_{i_{\min}}+i_{\min} r_0),\\
 \operatorname{blocklen}(r_0)&=\min\!\left\{L-r_0+1,\,
 \left\lfloor\frac{\operatorname{gap}(r_0)}{2d}\right\rfloor\right\}.
 \end{aligned}
\end{equation}

By \eqref{eq:width}, $C_{\min}$ has length at most
\begin{equation}\label{eq:gap}
 \begin{aligned}
 &2^{n^{k_{\mathrm{width}}}}\,2^{b(m_{i_{\min}}+1)}
 \left(\tau+3\sum_{i\ne i_{\min}}2^{-b(m_i+i r_0)}\right)\\
 &\qquad\le
 2^{-b\left(\min\{4d(L+2)-m_{i_{\min}},\,i_{\min} r_0+\operatorname{gap}(r_0)\}-2\right)}.
 \end{aligned}
\end{equation}
The first line substitutes $\min M_{i_{\min}}$ and the lengths of the $I_i$ into \eqref{eq:width}, using $\max M_i=2^{-bm_i}$. For the second line, $\tau=2^{-4bd(L+2)}$, every $i\ne i_{\min}$ satisfies $m_i+i r_0\ge m_{i_{\min}}+i_{\min} r_0+\operatorname{gap}(r_0)$, and $3(d+1)2^{n^{k_{\mathrm{width}}}}\le 2^b$ by \eqref{eq:conditional-spacing-width}.

\begin{lemma}\label{lem:conditional-rounding}
Fix $1\le r_0\le L$ with $\operatorname{gap}(r_0)\ge4d$. Let $C_{\min}$ be the component of \eqref{eq:conditional-interval-union} containing $t_{i_{\min}}$, with left endpoint $e_{C_{\min}}$. If $|e'_{C_{\min}}-e_{C_{\min}}|\le 2^{-bdL-5}$, then for every integer $r$ with $r_0\le r<r_0+\operatorname{blocklen}(r_0)$,
\begin{equation}\label{eq:conditional-rounding}
 a_r\equiv\operatorname{round}\!\left(2^{bi_{\min}r}e'_{C_{\min}}\right)\pmod 2,
\end{equation}
where $\operatorname{round}(x)$ denotes the nearest integer to $x$.
\end{lemma}
\begin{proof}
By \eqref{eq:target}, multiplying $t_{i_{\min}}$ by $2^{bi_{\min}r}$ moves the bit $a_r$ into the units position. By \eqref{eq:conditional-block-length} and $i_{\min}\le d$, we have $i_{\min}r\le i_{\min} r_0+\operatorname{gap}(r_0)/2$. Since $\operatorname{gap}(r_0)/2\ge2d\ge4$, this gives $i_{\min} r_0+\operatorname{gap}(r_0)\ge i_{\min}r+4$. Also, both $m_{i_{\min}}$ and $i_{\min}r$ are at most $dL$, so $4d(L+2)-m_{i_{\min}}\ge i_{\min}r+4$. Thus \eqref{eq:gap} bounds the length of $C_{\min}$ by $2^{-b(i_{\min}r+2)}$, and $0\le t_{i_{\min}}-e_{C_{\min}}\le 2^{-b(i_{\min}r+2)}$.

In the expansion of $2^{bi_{\min}r}t_{i_{\min}}$ from \eqref{eq:target}, the terms with indices less than $r$ sum to an even integer, the term at $r$ equals $a_r$, and the remaining terms sum to at most $1/(2^{bi_{\min}}-1)$. Replacing $t_{i_{\min}}$ by $e'_{C_{\min}}$ changes the scaled value by at most
\[
 2^{bi_{\min}r}|t_{i_{\min}}-e_{C_{\min}}|+2^{bi_{\min}r}|e_{C_{\min}}-e'_{C_{\min}}|\le 2^{-2b}+\tfrac1{32},
\]
where the second term uses $i_{\min}r\le dL$. Adding the bound $1/(2^{bi_{\min}}-1)$ for the terms with indices greater than $r$, we obtain
\[
 \left|2^{bi_{\min}r}e'_{C_{\min}}-\sum_{q=1}^{r}a_q\,2^{bi_{\min}(r-q)}\right|
 \le 2^{-2b}+\tfrac1{32}+\frac{1}{2^{bi_{\min}}-1}<\tfrac12,
\]
where the strict inequality follows from \eqref{eq:conditional-spacing-box}. Rounding therefore gives the displayed sum, whose parity is $a_r$, proving \eqref{eq:conditional-rounding}.
\end{proof}

We will use the following estimate to bound the length of the description of $a_1\cdots a_L$.

\begin{lemma}\label{lem:conditional-sequence-count}
Let $d,L\ge2$ be integers, and let $m_1,\ldots,m_d\in\mathbb R$. Suppose that $1\le s_1<\cdots<s_N\le L$ are integers such that, for every $2\le k\le N$,
\begin{equation}\label{eq:conditional-sequence-advance}
 s_k-s_{k-1}\ \ge\ \frac{1}{4d}
 \min_{1\le i<j\le d}
 \left|(m_i+i s_{k-1})-(m_j+j s_{k-1})\right|.
\end{equation}
Then $N=O(d^3\log(L+2))$.
\end{lemma}
\begin{proof}
Fix a power of two $R$ with $1\le R\le L$. We count the indices $k$ for which $R\le s_k-s_{k-1}<2R$. For each such $k$, choose a pair $i<j$ attaining the minimum in \eqref{eq:conditional-sequence-advance}. Then
\[
 \left|(m_j-m_i)+(j-i)s_{k-1}\right|<8dR.
\]
For a fixed pair $i<j$, this confines $s_{k-1}$ to an interval of length $16dR/(j-i)\le16dR$. Any two of the terms $s_{k-1}$ being counted are at least $R$ apart, since the immediate successor of the earlier term is already at least $R$ larger. Thus at most $16d+1$ indices are counted for each pair and each $R$.

There are $\binom d2$ pairs and $1+\lfloor\log L\rfloor$ choices of $R$. Each of the $N-1$ successive differences is counted for exactly one $R$, giving the stated bound.
\end{proof}

We now use Lemmas~\ref{lem:conditional-endpoint}, \ref{lem:conditional-rounding}, and~\ref{lem:conditional-sequence-count} to give a binary description of the string $a_1\cdots a_L$ encoded in $t$. Given this description and the $\log L$-bit binary expansion of $r-1$, we can recover $a_r$ for any $1\le r\le L$.

\begin{lemma}\label{lem:conditional-table-bit}
There exists a deterministic program $\mathsf{TableBit}$ whose inputs are a rank in unary, a binary description, and a binary address. Fix $n\ge2$, a power of two $L\ge2$, and bits $a_1,\ldots,a_L$. Suppose that, for some balanced triple of rank $n$, the point $t$ defined from these bits by \eqref{eq:target} lies in $\operatorname{ExcVal}_\tau+[-\tau,\tau]^d$. Then there is a binary description $\mathsf{desc}$ of length $\operatorname{poly}(n+\log L)$ such that, for every $1\le r\le L$, the program returns $a_r$ on input $1^n$, $\mathsf{desc}$, and the $\log L$-bit binary expansion of $r-1$, using $\operatorname{poly}(n+\log L)$ bits of workspace.
\end{lemma}
\begin{proof}
Fix a balanced triple $(u,v;w)$ for which $t\in\operatorname{ExcVal}_\tau+[-\tau,\tau]^d$. As in the construction preceding \eqref{eq:conditional-normal-intervals}, choose a sign vector, a domain, a point $x$ in that domain, and an admissible normal $\eta$ at $x$ such that $\|\tilde t(x)-t\|_\infty\le\tau$. Choose $m_1,\ldots,m_d$ so that $|\eta_i|\in M_i$ in \eqref{eq:conditional-normal-intervals}.

Initialize an empty ordered list $\mathsf{list}$ and set $r_0=1$.
\begin{enumerate}[label=\arabic*.,ref=\arabic*]
\item\label{step:conditional-list-gap} Let $i_{\min}$ be the smallest index minimizing $m_i+i r_0$, and compute $\operatorname{gap}(r_0)$ by \eqref{eq:conditional-block-length}.
\item\label{step:conditional-list-entry} Append one entry to $\mathsf{list}$ according to the value of $\operatorname{gap}(r_0)$.
\begin{itemize}
\item If $\operatorname{gap}(r_0)<4d$, append the bit $a_{r_0}$ and replace $r_0$ by $r_0+1$.
\item If $\operatorname{gap}(r_0)\ge4d$, form the intervals $I_i$ in \eqref{eq:conditional-prefix-intervals} from $a_1,\ldots,a_{r_0-1}$. Take $j=i_{\min}$ in the union \eqref{eq:conditional-interval-union}, using these $I_i$ and the $M_i$ from \eqref{eq:conditional-normal-intervals}. By the argument following \eqref{eq:conditional-prefix-intervals}, this union has a component $C_{\min}$ containing $t_{i_{\min}}$. Choose a polynomial index and a root index specifying an approximation to its left endpoint as in Lemma~\ref{lem:conditional-endpoint}, and append that pair. Replace $r_0$ by $r_0+\operatorname{blocklen}(r_0)$, with $\operatorname{blocklen}(r_0)$ as in \eqref{eq:conditional-block-length}.
\end{itemize}
\item If $r_0\le L$, return to Step~\ref{step:conditional-list-gap} with the updated $r_0$. If $r_0=L+1$, stop.
\end{enumerate}

Suppose one execution of Step~\ref{step:conditional-list-entry} changes the starting position from $r_0$ to some value $r_1$. In the first case, the entry records $a_{r_0}$ directly and $r_1=r_0+1$. In the second case, $r_1=r_0+\operatorname{blocklen}(r_0)$. The two indices specify an endpoint approximation for which \eqref{eq:conditional-rounding} gives $a_r$ at every position $r_0\le r<r_1$. Thus in either case the entry represents positions $r_0,\ldots,r_1-1$ in the original string. Since $1\le r_1-r_0\le L-r_0+1$, the entries partition the positions $1,\ldots,L$. Given $L,m_1,\ldots,m_d$ and the current $r_0$, formula \eqref{eq:conditional-block-length} determines both $r_1$ and which case of Step~\ref{step:conditional-list-entry} applies. Thus $\mathsf{TableBit}$ can determine whether to read one bit or two indices before reading the entry.

We use a standard self-delimiting binary encoding of nonnegative integers that can be read in one pass and uses $O(q)$ bits for an integer with $q$ binary digits. In $\mathsf{list}$, we write a single-bit entry as the bit itself. For a pair, we write the polynomial index followed by the root index, both in this standard encoding.

Let $s_1<\cdots<s_N$ be the successive values of $r_0$ at which Step~\ref{step:conditional-list-entry} appends an entry to $\mathsf{list}$. Thus $N$ is the number of entries in $\mathsf{list}$. Fix $2\le k\le N$. If Step~\ref{step:conditional-list-entry} appends a single bit at $s_{k-1}$, then $s_k-s_{k-1}=1$ and $\operatorname{gap}(s_{k-1})<4d$. If it appends a pair of indices, then $s_k\le L$, so \eqref{eq:conditional-block-length} gives
\[
 s_k-s_{k-1}
 =\left\lfloor\frac{\operatorname{gap}(s_{k-1})}{2d}\right\rfloor
 \ge\frac{\operatorname{gap}(s_{k-1})}{4d},
\]
where the inequality uses $\operatorname{gap}(s_{k-1})\ge4d$. Thus in either case $\operatorname{gap}(s_{k-1})\le4d(s_k-s_{k-1})$. By \eqref{eq:conditional-block-length}, the two smallest values of $m_i+i s_{k-1}$ differ by $\operatorname{gap}(s_{k-1})$. Since \eqref{eq:conditional-sequence-advance} takes the minimum over all pairs, we have
\[
 \min_{1\le i<j\le d}\left|(m_i+i s_{k-1})-(m_j+j s_{k-1})\right|
 \le \operatorname{gap}(s_{k-1})
 \le 4d(s_k-s_{k-1}).
\]
This verifies \eqref{eq:conditional-sequence-advance}, so Lemma~\ref{lem:conditional-sequence-count} gives $N=O(d^3\log(L+2))$.

We now form the binary description $\mathsf{desc}$. Begin with $L$, which takes $O(\log L)$ bits, followed by the three permutations in one-line notation, which together take $O(n\log n)$ bits. Next record the $n(n+1)$ signs of $\mathsf{sgn}$ in their defining order, one bit per sign. The domain is either the full box or a face $r_{a,f}=e$ with $e\in\{0,1\}$, so specifying it takes $O(\log n)$ bits. Next record $m_1,\ldots,m_d$, which together take $O(d\log(d(L+2)))$ bits since $0\le m_i\le4d(L+2)$ for every $i$. Finally, append $\mathsf{list}$ in the encoding above. The list has $N=O(d^3\log(L+2))$ entries. By Lemma~\ref{lem:conditional-endpoint}, each index has $\operatorname{poly}(n+\log L)$ binary digits, so a pair of indices takes $\operatorname{poly}(n+\log L)$ bits in our standard encoding. Since $d=2n^2$, the list takes $N\cdot\operatorname{poly}(n+\log L)=\operatorname{poly}(n+\log L)$ bits. Thus $\mathsf{desc}$ has length $\operatorname{poly}(n+\log L)$.

On input $1^n$, $\mathsf{desc}$, and the $\log L$-bit binary expansion of $r-1$, $\mathsf{TableBit}$ first locates the entry of $\mathsf{list}$ that represents position $r$. Starting at $r_0=1$, it scans the entries using the two updates in Step~\ref{step:conditional-list-entry} until it reaches that entry. For a one-bit entry, it returns the stored bit. For a pair of indices, set $k=bi_{\min}r$. Using the triple, sign vector, domain, $L$, and $m_1,\ldots,m_d$ from $\mathsf{desc}$, together with the current $r_0$ and the two indices, $\mathsf{TableBit}$ simulates two runs of $\mathsf{EndpointBit}^{A_{r_0}}$, one with digit request $k$ and one with digit request $k+1$. In both runs, $\mathsf{TableBit}$ answers the queries to $A_{r_0}$ as described in the next paragraph. It then returns the sum modulo two of the bits that $\mathsf{EndpointBit}^{A_{r_0}}$ outputs for digit requests $k$ and $k+1$.

In each run, $\mathsf{TableBit}$ supplies the membership oracle for $A_{r_0}=\{r':1\le r'<r_0,\ a_{r'}=1\}$ by recursively computing any requested prefix bit. On a query $r'$ outside $1\le r'<r_0$, answer zero. Otherwise, save the current computation and call $\mathsf{TableBit}$ on $1^n$, the same $\mathsf{desc}$, and the $\log L$-bit binary expansion of $r'-1$. Use the returned bit as the oracle answer and resume the saved computation.

We prove by induction on the entry containing $r$ that $\mathsf{TableBit}$ returns $a_r$. For a one-bit entry, $r=r_0$ and the stored bit is $a_r$. For a pair of indices, every recursive call concerns a position $r'<r_0$ in a strictly earlier entry, so it returns $a_{r'}$ by induction. At $r_0=1$, the set $A_1$ is empty and every query is answered directly. Thus both runs receive the correct oracle answers. By Lemma~\ref{lem:conditional-endpoint}, their outputs are the digits of $\lvert e'_{C_{\min}}\rvert$ at place values $2^{-k}$ and $2^{-(k+1)}$. In $2^k\lvert e'_{C_{\min}}\rvert$, these are the units digit and the first digit after the binary point. The units digit gives the parity of the integer part. The next digit is one exactly when rounding increases that integer part by one, since the strict estimate in the proof of Lemma~\ref{lem:conditional-rounding} excludes a tie. Their sum modulo two is therefore the parity of the nearest integer to $2^k\lvert e'_{C_{\min}}\rvert$. If $e'_{C_{\min}}<0$, the nearest integer to $2^k e'_{C_{\min}}$ is the negative of the nearest integer to $2^k\lvert e'_{C_{\min}}\rvert$, and an integer and its negative have the same parity. Thus for either sign of $e'_{C_{\min}}$, the returned bit is $\operatorname{round}(2^k e'_{C_{\min}})\bmod 2$, which equals $a_r$ by \eqref{eq:conditional-rounding}.

To bound the workspace of one call of $\mathsf{TableBit}$, let $r$ be the requested position in $a_1\cdots a_L$. As the program scans $\mathsf{list}$, it keeps the starting position $r_0$ represented by the current entry and the bit position at which that entry begins in $\mathsf{desc}$. The latter takes $O(\log(|\mathsf{desc}|+1))$ bits. To compute \eqref{eq:conditional-block-length} at $r_0$, the program scans $m_1,\ldots,m_d$, keeping the two smallest values of $m_i+i r_0$, counted with multiplicity, and the smallest index $i_{\min}$ attaining the minimum. Each value is at most $4d(L+2)+dL$, and the two digit requests $k=bi_{\min}r$ and $k+1$ are at most $bdL+1$. Since $b$ and $d$ are polynomial in $n$, these calculations use $O(\log n+\log L)$ bits. For an entry containing a pair of indices, Lemma~\ref{lem:conditional-endpoint} bounds both the space to store the indices and the workspace of $\mathsf{EndpointBit}$, including its query tape, by $\operatorname{poly}(n+\log L)$. The two runs of $\mathsf{EndpointBit}$ use this space successively.

When $\mathsf{TableBit}$ calls itself to answer a prefix query, it retains the state of the current call, including the suspended $\mathsf{EndpointBit}$ computation. Along a chain of nested calls, the entries containing the requested positions occur strictly earlier in $\mathsf{list}$ at each call. Thus at most $N$ calls occupy workspace at once, and the space for each call can be reused when it returns. Since $N=O(d^3\log(L+2))$ and $d=2n^2$, the total workspace is $N\cdot\operatorname{poly}(n+\log L)=\operatorname{poly}(n+\log L)$ bits.
\end{proof}

Recall from Section~\ref{sec:conditional-witness} that a membership gate for $\SpaceComplete$ outputs one exactly when the binary string on its ordered input wires belongs to $\SpaceComplete$.

\begin{proof}[Proof of Lemma~\ref{lem:conditional-index}]
On input $1^n$ and $a_1\cdots a_L$, evaluate the fixed polynomial $b(n)$ chosen in \eqref{eq:conditional-spacing-box}--\eqref{eq:conditional-spacing-width} and form $t$ by \eqref{eq:target} and $\tau=2^{-4bd(L+2)}$. Equation~\eqref{eq:conditional-target-in-box} gives $t\in B$, and $0<\tau\le1$. Given the input bits, the algorithm writes the $d+1$ dyadic numbers directly, using at most $4bd(L+2)$ fractional places per number. Since $b$ and $d$ are polynomial in $n$, this takes time polynomial in $n+L$.

Suppose that $t\in\operatorname{ExcVal}_\tau+[-\tau,\tau]^d$ for some balanced triple of rank $n$. Lemma~\ref{lem:conditional-table-bit} then gives a description from which $\mathsf{TableBit}$ computes each $a_r$.

We express the output of $\mathsf{TableBit}$ as a decision problem in $\mathrm{PSPACE}$. Let $\mathsf{desc}$ and $\mathsf{addr}$ be arbitrary binary strings serving as the description and address, respectively. Use a standard tuple encoding that can be written and parsed in polynomial time, and let $m$ be the length of the encoded input $\langle 1^n,\mathsf{desc},\mathsf{addr}\rangle$. Simulate $\mathsf{TableBit}(1^n,\mathsf{desc},\mathsf{addr})$ with a workspace limit $p_{\mathrm{space}}(m)$, where $p_{\mathrm{space}}$ is a fixed polynomial large enough for the computations in Lemma~\ref{lem:conditional-table-bit}. On a fixed input, this limit permits at most $2^{p_{\mathrm{conf}}(m)}$ configurations for some fixed polynomial $p_{\mathrm{conf}}$. Since a halting deterministic computation never repeats a configuration, we stop the simulation if it has not halted after $2^{p_{\mathrm{conf}}(m)}$ steps. Let $\TableBitOne$ be the language of encodings on which $\mathsf{TableBit}$ returns one within both limits. It lies in $\mathrm{PSPACE}$, since the simulation uses at most $p_{\mathrm{space}}(m)$ bits of simulated workspace and a step counter of $p_{\mathrm{conf}}(m)+1$ bits.

By the $\mathrm{PSPACE}$-completeness of $\SpaceComplete$, there is a fixed polynomial-time many-one reduction $f$ from $\TableBitOne$ to $\SpaceComplete$. Choose $\mathsf{desc}$ as in Lemma~\ref{lem:conditional-table-bit}. For each $1\le r\le L$, let $\mathsf{addr}$ be the $\log L$-bit binary expansion of $r-1$. By Lemma~\ref{lem:conditional-table-bit} and the defining property of $f$, respectively,
\[
\begin{aligned}
 a_r=1
 &\quad\Longleftrightarrow\quad \langle 1^n,\mathsf{desc},\mathsf{addr}\rangle\in\TableBitOne\\
 &\quad\Longleftrightarrow\quad f\bigl(\langle 1^n,\mathsf{desc},\mathsf{addr}\rangle\bigr)\in\SpaceComplete.
\end{aligned}
\]
In a Boolean circuit for $f$, fix the inputs $1^n$ and $\mathsf{desc}$, leaving only the $\log L$ address bits as inputs. Since $|\mathsf{desc}|$ is polynomial in $n+\log L$ by Lemma~\ref{lem:conditional-table-bit} and $f$ is computable in polynomial time, both the circuit size and the maximum output length are polynomial in $n+\log L$.

It remains to bound the additional circuit size needed to test whether the output of $f$ belongs to $\SpaceComplete$. The length of the string may depend on $\mathsf{addr}$, but a membership gate with $j$ input wires tests membership of a string of length exactly $j$. With $1^n$ and $\mathsf{desc}$ fixed, let $M$ be the maximum length of $f(\langle 1^n,\mathsf{desc},\mathsf{addr}\rangle)$ over all $\mathsf{addr}\in\{0,1\}^{\log L}$. By the preceding paragraph, $M\le(n+\log L)^{c_{\mathrm{out}}}$ for a fixed constant $c_{\mathrm{out}}$. Have the circuit for $f$ report the output length and pad a copy of its output on the right to $M$ bits. For each $1\le j\le M$, send the first $j$ bits of this copy to a $j$-input membership gate and use its answer when the reported length is $j$; for length zero, use the fixed bit indicating whether the empty string belongs to $\SpaceComplete$. The membership gates use a total of
\[
 \sum_{j=1}^{M}j\;\le\;M^2\;\le\;(n+\log L)^{2c_{\mathrm{out}}}
\]
input wires. Choosing the membership answer for the reported length requires only polynomially many additional gates in $M$. Thus the entire circuit has size at most $(n+\log L)^C$ for a constant $C$ independent of $n$, $L$, the triple, and the bits $a_1,\ldots,a_L$.
\end{proof}
\appendix
\section{Choosing the translates under \texorpdfstring{$\mathsf{SH}(\mathrm{NP},1)$}{SH(NP,1)}}
\label{app:conditional-shnp}

The argument under Zimand's hypothesis uses Lemma~\ref{lem:conditional-table-bit} to recover individual bits from a short description. Here the same lemma bounds the number of words whose encoded points fail separation at tolerance $\tau$. We use this bound to show that an $\mathrm{NP}$ oracle and short advice suffice to recover any word whose point fails separation at tolerance $\tau/4$.

\begin{proposition}\label{prop:conditional-selection-shnp}
Assume Korten and Santhanam's hypothesis $\mathsf{SH}(\mathrm{NP},1)$. There is a deterministic polynomial-time algorithm that, on input $1^n$ with $n\ge2$, computes a dyadic point $t\in B$ and a dyadic number $0<\tau\le1$ such that, for every sufficiently large $n$,
\[
 t\notin\operatorname{ExcVal}_\tau+[-\tau,\tau]^d
 \qquad\text{for every balanced triple of rank }n.
\]
\end{proposition}

\begin{proof}
Fix $n\ge2$ and a power of two $L\ge2$. For a word $a\in\{0,1\}^L$, let
$t(a)$ be the point of \eqref{eq:target}, and set $T_0=4bd(L+2)$ and
$\tau=2^{-T_0}$, where $b=b(n)$ and $d=2n^2$ are as in that construction.
For $\rho>0$, let $\mathcal B_\rho$ be the set of length-$L$ words $a$ for
which $t(a)\in\operatorname{ExcVal}_\rho+[-\rho,\rho]^d$ for some balanced
triple of rank $n$. Here $\operatorname{ExcVal}_\rho$ is defined separately
for each triple by \eqref{eq:conditional-exceptional}.
By Lemma~\ref{lem:conditional-table-bit}, each word of $\mathcal B_\tau$ has
a description of length polynomial in $n+\log L$ that determines all its
bits. With $n,L$ fixed, a description determines at most one such word.
Consequently $|\mathcal B_\tau|\le 2^{\operatorname{poly}(n+\log L)}$.

We construct a set $\mathcal S$ between $\mathcal B_{\tau/4}$ and
$\mathcal B_\tau$ whose membership can be certified in time polynomial in
$n+L$. Put $q=T_0+\lceil\log(32dK_0)\rceil$, where $K_0$ is the constant
in Lemma~\ref{lem:bounds}. A certificate consists of a balanced triple of
rank $n$ and a point $\omega\in\Omega$ whose coordinates are multiples of
$2^{-q}$, using representatives in $[0,1)$ for the angles. Compute the
reduced expressions for the triple as in Section~\ref{sec:discrepancy}.1
and use Lemma~\ref{lem:dyadic-evaluation} at precision $q$ to obtain
rational approximations $y$ to $\evIm(\omega)$ and $M$ to $D\evIm(\omega)$.
Accept if $\|y-t(a)\|_\infty\le\tau/2$ and either a radius of $\omega$
equals $0$ or $1$ or the least singular value of $M$ is at most $\tau/2$.
The latter test checks that $M^{\mathsf T}M-(\tau/2)^2 I$ is not positive
definite, using the signs of the leading principal minors. These signs can
be computed in polynomial time by exact rational arithmetic. The certificate
length and the running time are polynomial in $n+L$, since $q$ is
polynomial in $n+L$ and the coordinates of $t(a)$ can be computed exactly
from \eqref{eq:target}.

To prove soundness, the approximation changes the value in the maximum
norm and the least singular value by at most $2^{-q}$ each. The second
bound follows from the operator-norm error and the minimum over unit
vectors in \eqref{eq:conditional-exceptional}. Thus an accepted
certificate gives a point of $\Omega$ whose image is within $\tau$ of
$t(a)$ and for which either $\omega\in\partial\Omega$ or the least singular
value of $D\evIm(\omega)$ is at most $\tau$. To prove completeness for $\mathcal B_{\tau/4}$, take a
point witnessing membership in that set and round its coordinates down
to multiples of $2^{-q}$, keeping radial endpoints fixed and taking the
angles modulo one. In local real representatives the Euclidean displacement
is at most $\sqrt d\,2^{-q}$. By the first- and second-derivative bounds
of Lemma~\ref{lem:bounds}, the changes in $\evIm$ and $D\evIm$ are at most
$K_0\sqrt d\,2^{-q}$ in their respective norms. Including evaluation error,
each change is at most $(K_0\sqrt d+1)2^{-q}\le\tau/16$. The rounded point
therefore passes both tests, with the boundary case still detected if the
original point was on $\partial\Omega$. This proves
\begin{equation}\label{eq:shnp-cover}
\mathcal B_{\tau/4}\subseteq \mathcal S\subseteq\mathcal B_\tau.
\end{equation}

Regard each length-$L$ word as an integer in $[0,2^L)$, and fix $a\in\mathcal S$.
By Buhrman, Fortnow, and Laplante~\cite[Lemma~3.1]{BFL01}, there is a prime
$p\le 4|\mathcal S|L^2$ for which $a$ is the unique element of $\mathcal S$
with residue $a\bmod p$. Thus the pair $(p,a\bmod p)$ uses
$O(\log|\mathcal S|+\log L)$ bits.

Given $L$ and advice $(n,p,a\bmod p)$ of length at most $L$, a fixed
deterministic oracle machine recovers $a$ in time polynomial in $L$ when $n\le L$. For each
$j=1,\ldots,L$ it asks whether there is a length-$L$ word in $\mathcal S$
with the specified residue and with bit $j$ equal to one. This is one
fixed $\mathrm{NP}$ language: the query includes $n$ and $L$ in unary,
and the certificate is the candidate word and its certificate for
membership in $\mathcal S$. The language rejects malformed queries and
lengths that are not powers of two. The residue and the bit can be checked
in polynomial time. Since there is exactly one matching word, the answers
give all $L$ bits, including leading zeros. The decoder rejects advice
longer than $L$, malformed advice, and ranks outside $2\le n\le L$. By \eqref{eq:shnp-cover}
and the bound on $\mathcal B_\tau$, the advice, including its delimiters,
has length at most $(n+\log L)^C$ for a fixed constant $C$.

We use the polynomial-time case of $\mathsf{SH}(\mathrm{NP},1)$
\cite[Hypothesis~1]{KS25}. It supplies a constant $0<\epsilon<1$ such that
for every fixed positive integer $K$ there is a sequence of length-$L$
words $f_L$, computable from $L$ in time $L^K$, for which no
deterministic $\mathrm{NP}$-oracle machine running in time $L^{K\epsilon}$
with at most $L^\epsilon$ bits of advice prints $f_L$ at infinitely many
lengths. Choose an integer $D$ with $D\epsilon>C+1$ and use
$L=2^{D\lceil\log n\rceil}$ at rank $n$. For all sufficiently large $n$,
$(n+\log L)^C<L^\epsilon$. Choose $K$ so that $K\epsilon$ exceeds the
running-time exponent of the oracle machine, including the time to
write the queries and the output. If $f_L$ belonged to $\mathcal S$ for
infinitely many ranks, the same machine with the isolating advice would
print $f_L$ at infinitely many lengths, since each length is used at
only finitely many ranks. This contradicts the hypothesis. By
\eqref{eq:shnp-cover}, for every sufficiently large $n$ the target
$t(f_L)$ lies outside $\operatorname{ExcVal}_{\tau/4}
+[-\tau/4,\tau/4]^d$ for every balanced triple of rank $n$.

Since $L$ is polynomial in $n$, computing $f_L$ and the dyadic pair
$(t(f_L),\tau/4)$ takes polynomial time in $n$, without an oracle.
Equation~\eqref{eq:conditional-target-in-box} places the target in $B$.
Thus $(t(f_L),\tau/4)$ is the required pair.
\end{proof}

\section*{Acknowledgements}
We thank Igor Pak and Alexander Yong for their comments on the manuscript.

\section*{Use of AI}
We used AI tools (GPT-5.6 Sol, GPT-6 Astra, GPT-6.2 Astra, Claude Fable 5.1 and 5.2, and Claude Opus 5.5) extensively in developing the arguments in this paper. In dialogue with these models, we developed our initial proof of $\Schubert\in\cP/\mathrm{poly}$ into a sketch of the randomized $\cP$ sandwich in Theorem~\ref{thm:sandwich}. We then pursued both our own ideas and ideas suggested by the models, initially seeking to prove $\cP$ membership under the circuit hardness hypothesis of Impagliazzo and Wigderson~\cite{IW97} or under derandomization hypotheses such as $\mathsf{BPP}=\mathsf P$ or $\mathsf{PromiseBPP}=\mathsf{PromiseP}$. During this work, we encountered Vinodchandran and Zimand's use of hardness to obtain short descriptions of strings~\cite{VZ15}. This led us to ask whether the geometry of our problem could itself provide a form of compression, that is, if we encoded a string in the coordinates specifying the Schubert translates, could proximity to an exceptional value give us a short description of that string? We found that it could, and that a small circuit could use this description to recover any bit from its address. Encoding the truth table of a function hard for such circuits then rules out this proximity, yielding our proof under Zimand's hypothesis.

We also used AI tools to suggest expository edits, look for errors in the proofs, help check references and attributions, and find connections to the literature. With the assistance of GPT-6.2 Sol and Claude Opus 5.5, we formalized in Lean every mathematical statement in this paper and its proof. The proofs use only the standard axioms of Lean's classical logic, with Zimand's circuit hardness hypothesis appearing as an explicit hypothesis of Theorem~\ref{thm:conditional-zimand}~\cite{HY26}. The authors take full responsibility for all mathematical content in this manuscript.

\bibliographystyle{abbrvnat}
\bibliography{schubertsandwich}
\end{document}